\documentclass[tbtags,reqno]{amsart}

\usepackage{geometry}
\usepackage{mathrsfs}
\usepackage{amsthm,amsopn,amsfonts,amssymb}
\usepackage{tikz}
\usepackage{xcolor}
\numberwithin{equation}{section}

\DeclareMathOperator{\ch}{ch}
\DeclareMathOperator{\chv}{\mathbf{ch}}

\newtheorem{theorem}{Theorem}
\newtheorem{lemma}[theorem]{Lemma}
\newtheorem{proposition}[theorem]{Proposition}
\newtheorem{example}[theorem]{Example}

\newtheorem{corollary}[theorem]{Corollary}
\newtheorem{definition}[theorem]{Definition}

\newtheorem{remark}[theorem]{Remark}

\def\H{{\mathcal H}}
\def\A{{\mathcal A}}

\def\N{{\mathbb N}}
\def\Z{{\mathbb Z}}
\def\C{{\mathbb C}}
\def\Id{{\rm Id}}
\def\coch{\overline{\ch}}
\def\cochv{\overline{\chv}}
\def\bpi{\text{\boldmath$\pi$}}
\def\bom{\text{\boldmath$\omega$}}

\title{Orthogonal idempotents and non-symmetric Macdonald polynomials\\ in the affine $0$-Hecke algebra}

\author{L. Lapointe}
\address{Instituto de Matem\'aticas, Universidad de Talca, 2 norte 685, Talca, Chile.}
\email{llapointe@utalca.cl}



\thanks{Funding: this work was supported by the Fondo Nacional de Desarrollo Cient\'ifico y
Tecnol\'ogico de Chile (FONDECYT) Regular Grant \#1250376.}

\begin{document}

\begin{abstract}
The affine $0$-Hecke algebra $\H^{(m)}$ is generated by the Demazure operators
$\pi_1,\dots,\pi_{m-1}$ together with the multiplications by Laurent polynomials in
$x_1,\dots,x_m$.  We construct in this article three complete sets of orthogonal idempotents in
$\H^{(m)}$, all of them indexed by the symmetric group $S_m$.  The first two are built from the
charge and the cocharge statistics on permutations.  To every $\sigma \in S_m$, we associate the
element $\psi_\sigma$ obtained by flanking the longest Demazure operator $\pi_{w_0}$ with the charge
and cocharge monomials of $\sigma$.  We show that each $\psi_\sigma$ is an idempotent, and we use the acyclicity of the associated charge-cocharge graph to transform the $\psi_w$'s
into a complete set of orthogonal idempotents $\{L_w\}_{w\in S_m}$, together with a dual set
$\{R_w\}_{w\in S_m}$.  The third family is built instead from the non-symmetric Macdonald
polynomials $f_w=E_{\chv(w)}(x;1,0)$ at $q=1$ and $t=0$ indexed by the charge vector of $w$.  We introduce a ranked poset on $S_m$ whose covering relations are
realized by the operators $\pi^*_0,\pi^*_1,\dots,\pi^*_{m-1}$ acting on the $f_w$'s.  We then prove that the families $\{f_w\}$ and $\{f^\vee_w\}$, where $f^\vee_w=f_{ww_0}(x_m,\dots,x_1)$, are dual bases of $\C[x^{\pm}]$ over the ring $\Lambda$ of
symmetric Laurent polynomials, and that the operators $G_{u,v}=\pm\,f_u\,\partial_{w_0}\,f^\vee_v$
are matrix units (they identify $\H^{(m)}$ with $\mathrm{Mat}_{m!}(\Lambda)$).  The subfamily
$\{G_w := G_{w,w}\}$ is our third complete set of orthogonal idempotents, and the completeness relation $\sum_wG_w=1$ becomes a Cauchy identity for the
two Macdonald families.  We explain in an appendix
how these idempotents arose, namely from the study of Butler's rules for the $m$-symmetric Macdonald
polynomials.
\end{abstract}

\maketitle

\section{Introduction}\label{sec:intro}

The Demazure operators, also known as the isobaric divided difference operators,
$$
\pi_i=\frac{1}{x_i-x_{i+1}}\bigl(x_i-x_{i+1}\sigma_i\bigr),\qquad i=1,\dots,m-1,
$$
act on the ring $\C[x^{\pm}]=\C[x_1^{\pm1},\dots,x_m^{\pm1}]$ of Laurent polynomials, and satisfy
$\pi_i^2=\pi_i$ as well as the braid relations.  The algebra $\H^{(m)}$ that they generate, together
with the multiplications by Laurent polynomials, is the affine $0$-Hecke algebra.  It is not difficult to see that $\H^{(m)}$ possesses complete sets
of orthogonal idempotents, that is, families of $m!$ mutually orthogonal idempotents indexed by
$S_m$ and summing to the identity: the algebra acts faithfully on $\C[x^{\pm}]$, which is free of
rank $m!$ over the ring $\Lambda$ of symmetric Laurent polynomials, so that $\H^{(m)}$ is a matrix
algebra over $\Lambda$, and every pair of dual bases of $\C[x^{\pm}]$ for the pairing
$\langle h,k\rangle=\pi_{w_0}(hk)$ yields one.  What is another matter entirely is to produce a
family that is natural and explicit, and for which the dual
basis standing behind it can actually be written down.  In this article we will produce three such
families (two being essentially equivalent under the action of an involution) based on two
genuinely different approaches but which both rely on the same combinatorial object: the charge
and cocharge vectors, $\chv(\sigma)$ and $\cochv(\sigma)$, of a permutation $\sigma$.  These two vectors are attached to
$\sigma$ by reading the values $1,2,\dots,m$ in increasing order and recording at each step
whether the next value lies to the right or to the left of the previous one.  Their entries are the quantities occurring in the recursive definition of the two
statistics of Lascoux and Sch\"utzenberger \cite{LS} that compute the Kostka-Foulkes polynomials (the charge vector was
also used by Hanada \cite{Han}, who constructed bases of the Garsia--Procesi rings out of charge
monomials).

In our first construction, to every $\sigma\in S_m$ we associate the element
\begin{equation} \label{eqpsidef}
\psi_\sigma=(-1)^{\ell(\sigma w_0)}\,x^{\chv(\sigma)}\,\pi_{w_0}\,x^{\cochv(\sigma)-\delta},
\end{equation}
where $\delta=(m-1,\dots,1,0)$, that is, the longest Demazure operator flanked by two monomials depending on the charge and cocharge vectors of $\sigma$.  Each
$\psi_\sigma$ is an idempotent, and the product
$\psi_w\psi_\sigma$ vanishes if and only if $\chv(\sigma)+\cochv(w)$ has a repeated entry (Proposition~\ref{propproduct}).  It is thus
natural to consider the directed graph on $S_m$, which we call the charge-cocharge graph, with an
edge $w\to\sigma$ whenever $\psi_w\psi_\sigma\neq0$.  This is the graph shown to be acyclic in
\cite[Thm.~3.8]{GLW}, and the acyclicity is precisely what is needed to transform the
$\psi_w$'s into a complete orthogonal family.  Summing the chain products of the graph with
alternating signs, we obtain in Theorem~\ref{thmL} idempotents $L_w$ such that
$$
L_wL_\sigma=\delta_{w,\sigma}L_w,\qquad \sum_{w\in S_m}L_w=1 .
$$
The anti-automorphism $*$ of $\H^{(m)}$, which sends $\pi_i$ to $1-\pi_i$ and $x_j$ to $x_j^{-1}$, turns $\{L_w\}$ into a second such family $\{R_w\}$
(Theorem~\ref{thmR}).  We also extend the $\psi_\sigma$'s to elements $\psi_{w,u}$
indexed by pairs of permutations, which lead to two $\Lambda$-bases of
 $\H^{(m)}$ and, somewhat unexpectedly, to a simple
expansion of the Schubert polynomials (Proposition~\ref{prop2schubert}).

The charge vector also indexes a family of polynomials in our second construction.
Setting
$$
f_w=E_{\chv(w)}(x_1,\dots,x_m;1,0),
$$
the non-symmetric Macdonald polynomial at $q=1$ and $t=0$ indexed by the charge vector of $w$, we
show in Theorem~\ref{deffw} that, for each cyclic position $i\in\Z/m$, the operator $\pi^*_i=1-\pi_i$ sends $f_w$ to $f_w$, to
$0$, or to $-f_{ws_i}$, according to whether $i$ is an ascent, a small descent (a descent involving consecutive entries), or a big descent (a descent involving non-consecutive entries) of
$w$.  The big descents are the covering relations of a ranked poset on $S_m$ (Section~\ref{sec:poset}), each component of which is, up to reversing the order, the poset of circular
permutations of Abram, Chapelier-Laget and Reutenauer \cite{ACR}.  The picture below displays the component of $\Id=1234$ in $S_4$, the polynomial $f_w$ being written at the vertex $w$ and the operator realizing each cover
along the corresponding edge (with $x_1\cdots x_m=1$).

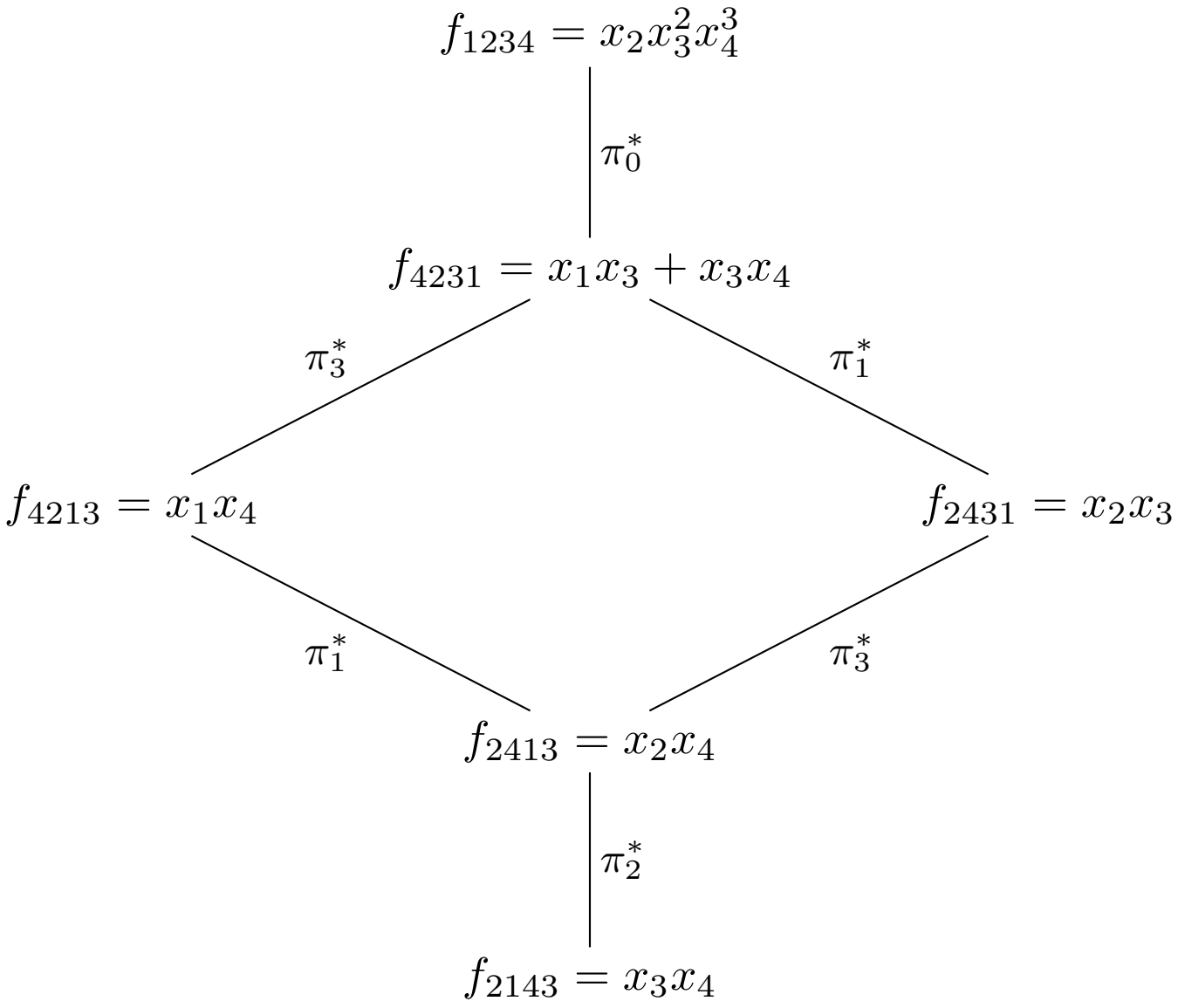
\begin{center}
\begin{tikzpicture}[scale=1.12, every node/.style={inner sep=2pt}, lab/.style={font=\small}]
  \node (a) at (0,6.4)    {$f_{1234}=x_2x_3^2x_4^3$};
  \node (b) at (0,4.8)    {$f_{4231}=x_1x_3+x_3x_4$};
  \node (c) at (-3.1,3.2) {$f_{4213}=x_1x_4$};
  \node (d) at (3.1,3.2)  {$f_{2431}=x_2x_3$};
  \node (e) at (0,1.6)    {$f_{2413}=x_2x_4$};
  \node (f) at (0,0)      {$f_{2143}=x_3x_4$};
  \draw (a)--(b) node[midway,right,lab] {$\pi^*_0$};
  \draw (b)--(c) node[midway,above left,lab] {$\pi^*_3$};
  \draw (b)--(d) node[midway,above right,lab] {$\pi^*_1$};
  \draw (c)--(e) node[midway,below left,lab] {$\pi^*_1$};
  \draw (d)--(e) node[midway,below right,lab] {$\pi^*_3$};
  \draw (e)--(f) node[midway,right,lab] {$\pi^*_2$};
\end{tikzpicture}
\end{center}

\noindent The whole family is thus obtained
from the monomial at the top by descending the covers.  The $f_w$'s that
are single monomials are counted by the Catalan number $C_{m-1}$ in each component of the poset (Proposition~\ref{propcatcount}).  We recall that $E_\mu(x;q,0)$ is the graded character of a level-one Demazure module
for $\widehat{\mathfrak{sl}}_m$ \cite{Ion,San}; setting $q=1$ only forgets the grading, and the
recursion holds in fact at generic $q$ (Remark~\ref{remgenericq}).

The family $\{f_w\}$ turns out to be self-dual.  Writing $f^\vee_w=f_{ww_0}(x_m,\dots,x_1)$, we have
$$
\partial_{w_0}\bigl(f_w\,f^\vee_u\bigr)=(-1)^{\ell(w_0w)}\,\delta_{w,u}
\qquad\text{(Theorems~\ref{thmortho}, \ref{thmlift} and \ref{thmreversed})},
$$
where $\partial_{w_0}$ is the maximal divided difference, exactly as the Schubert basis is dual to itself, up to a re-indexing, for the form $\partial_{w_0}(hk)$ \cite{MacSchub}.
Here and throughout the article, we use the word dual in a weak sense: two families are said to be
dual for a pairing when they are orthogonal to each other and pair to $\pm1$ on the diagonal.

The two halves of the article meet at this point.  The
operators
$$
G_{u,v}=(-1)^{\ell(w_0v)}\;f_u\,\partial_{w_0}\,f^\vee_v
$$
multiply like matrix units, that is, $G_{u,v}G_{w,\sigma}=\delta_{v,w}G_{u,\sigma}$, and they realize the isomorphism
$\H^{(m)}\cong\mathrm{Mat}_{m!}(\Lambda)$ in an explicit basis
(Proposition~\ref{propmatrixunits}).  Their diagonal $\{G_w:= G_{w,w}\}$ is our third complete set of
orthogonal idempotents.  This is the exact counterpart of the
description of the nilHecke algebra of Kostant and Kumar \cite{KK1,KK2} as a matrix algebra whose
matrix units $\mathfrak S_u\,\partial_{w_0}\,\mathfrak S_{w_0v}$ are built from the Schubert polynomials \cite{Lauda}.
The anti-automorphism $*$ transposes the units (Proposition~\ref{propmatrixstar}), the operators $\pi^*_i$ and $\pi_i$ act explicitly on their left and right indices for every $i\in\Z/m$ (Proposition~\ref{propmatrixpi}), and their expansion
in the Demazure basis is explicit as well (Proposition~\ref{propdemexp}).  Moreover, writing the operators $h\,\pi_{w_0}\,k$ as tensors
$h(x)\otimes k(y)$, the completeness relation $\sum_wG_w=1$ becomes the Cauchy identity
$$
\sum_{v\in S_m}(-1)^{\ell(w_0v)}\,f_v(x)\,f^\vee_v(y)\equiv
y^{\delta}\prod_{1\le i<k\le m}\Bigl(1-\frac{y_k}{x_i}\Bigr)\qquad\text{(Theorem~\ref{thmcauchy})},
$$
modulo the ideal generated by the $e_k(x)-e_k(y)$.

Proposition~\ref{propLdual} then closes the circle.  The families $\{L_w\}$ and $\{R_w\}$ of the
first half are themselves diagonal matrix units, for the pair of dual bases formed by the charge,
respectively the cocharge, monomials, the chain sum \eqref{Ldef} being exactly the passage from a
monomial to its dual basis element.  The three complete families of the article are thus
instances of a single construction, and in both cases the
charge vector is what makes the dual basis explicit.  The families nevertheless serve different purposes: the $L_w$'s absorb the symmetric group into a single
monomial, $\H^{(m)}L_w=\C[x^{\pm}]L_w$, which is what the application of Appendix~\ref{app:butler} requires, while the $G_w$'s are those on which the
anti-automorphism $*$ and the Demazure operators act simply.  At $m=2$ and $m=3$ the charge-cocharge graph has no edges, and $\psi_w=L_w=R_w=G_w$ for every $w$.

The algebra $\H^{(m)}$ also has a geometric meaning.  If $\mathcal B$ is the flag variety of $G=GL_m$, then
$\C[x^{\pm}]$ is the equivariant $K$-theory $K^G(\mathcal B)$, $\Lambda$ is the
representation ring of $G$, the pairing $\langle h,k\rangle$ is the Euler characteristic pairing \cite[Prop.~1.6]{KL}, and $\H^{(m)}$ is the
convolution algebra $K^G(\mathcal B\times\mathcal B)$.  In this language, the charge monomials are, after the reindexing $w\mapsto w_0w$,
the basis of Steinberg \cite{St}.  By
the results of Xi \cite{Xi,Xi3} and Nie \cite{Nie}, the based ring $J_0$ of the lowest two-sided cell of the affine Weyl group is isomorphic to
$K^G(\mathcal B\times\mathcal B)$, and the elements $t_d$ of Lusztig \cite{Lus} attached to the
distinguished involutions of that cell are the diagonal matrix units for the Steinberg basis and its
dual, that is, by Proposition~\ref{propLdual}, the idempotents $L_w$.  No explicit description of the dual of the Steinberg basis seems to be
available in general: the $\psi_\sigma$'s, which are up to a sign the classes used by Dawydiak \cite{Daw,Daw2}, are orthogonal only when $m\le3$ \cite[\S2.2.2]{Daw}.  The chain sum \eqref{Ldef} thus provides such a description in type $A$, and
it is natural to ask
whether the corresponding graph is again acyclic in the other types.

All the idempotents of the article lie in fact in the
subalgebra $\A^{(m)}$ of $\H^{(m)}$ generated by the transpositions $\sigma_1,\dots,\sigma_{m-1}$ together with
the Demazure operators $\pi_1,\dots,\pi_{m-1}$ (no Laurent scalar being allowed).  This algebra,
which is finite dimensional (of dimension $3$, $20$ and $254$ for $m=2,3,4$) and not semisimple, was
considered by Hivert and Thi\'ery \cite{HT}.  Its image in the
$m!$-dimensional module is their Hecke group algebra of $S_m$, whose bases, projective modules and Cartan matrix they determined, while the algebra $\A^{(m)}$ itself, which is a proper
extension of that image, is mentioned at the end of \cite{HT} as worth
investigating.  That the idempotents belong to $\A^{(m)}$ is not obvious, since $\pi_{w_0}$ is flanked
with two Laurent monomials in \eqref{eqpsidef}, and with two Macdonald polynomials in $G_w$, whereas
$\A^{(m)}$ contains no $x_j$ at all.  It will be proved in a joint work with Concha, Fishel and Vinet
\cite{Amem}.

We finally mention that the family $\{L_w\}$ arose from
a question about the positivity of the Macdonald $(q,t)$-Kostka coefficients in the $m$-symmetric world (an extension of Butler's rules \cite{Butler}), which we explain in
Appendix~\ref{app:butler}.

The outline is the following.  Sections~\ref{sec:algebra} and~\ref{sec:charge} introduce the algebra $\H^{(m)}$ and the charge and cocharge vectors.
Sections~\ref{sec:psi} to~\ref{sec:twoparam} are devoted to the first family of idempotents, and
Sections~\ref{sec:poset} to~\ref{sec:dual} to the poset, the Macdonald family and its
orthogonality.  The matrix units, their properties and the Cauchy identity are the subject of Section~\ref{sec:lift}.
Appendix~\ref{app:butler} is concerned with Butler's rules, and
Appendix~\ref{app:hhl} with the combinatorial formula of Haglund, Haiman and Loehr and the
Catalan-type permutations.

A word on the use of artificial intelligence is in order.  This article took a long time to complete, and the
families of idempotents were found before any AI tool was used.  Claude Opus and Claude Fable (Anthropic) then helped with
the writing and with the proofs.  Apart from that, they made essential contributions in realizing that
the polynomials $f_w$, which were originally defined through the recursion \eqref{frec} involving the
$\pi_i$'s, are in fact non-symmetric Macdonald polynomials, and in uncovering the Cauchy identity of
Theorem~\ref{thmcauchy}.  The connection with $K$-theory and with the lowest two-sided cell described
above is also due to them.  The author takes full responsibility for the content of the article.

\section{The affine $0$-Hecke algebra and the Demazure operators}\label{sec:algebra}

Let $\C[x^{\pm}]=\C[x_1^{\pm1},\dots,x_m^{\pm1}]$ be the ring of Laurent polynomials, on which the
symmetric group $S_m$ acts by permuting the variables, $w(x_j)=x_{w(j)}$ (in particular $\sigma_i$
interchanges $x_i$ and $x_{i+1}$).  The Demazure, or isobaric divided difference, operators
\begin{equation}\label{pidef}
\pi_i=\frac{1}{x_i-x_{i+1}}\bigl(x_i-x_{i+1}\sigma_i\bigr),\qquad i=1,\dots,m-1,
\end{equation}
map $\C[x^{\pm}]$ to itself.  We define the affine $0$-Hecke algebra $\H^{(m)}$ to be the subalgebra
of $\operatorname{End}_{\C}\bigl(\C[x^{\pm}]\bigr)$ generated by the operators $\pi_1,\dots,\pi_{m-1}$
together with the multiplications by Laurent polynomials $\C[x^{\pm}]$.  Its generators satisfy the
defining relations of the $0$-Hecke algebra $H_0(S_m)$,
\begin{equation}\label{zeroHecke}
\pi_i^2=\pi_i,\qquad
\pi_i\pi_{i+1}\pi_i=\pi_{i+1}\pi_i\pi_{i+1},\qquad
\pi_i\pi_j=\pi_j\pi_i\ \ (|i-j|>1),
\end{equation}
together with the affine cross relations that describe how they interact with the Laurent scalars,
\begin{equation}\label{affine}
\pi_i\,x_i=x_{i+1}\,\pi_i+x_i,\qquad
\pi_i\,x_{i+1}=x_i\,\pi_i-x_i,\qquad
\pi_i\,x_j=x_j\,\pi_i\ \ (j\neq i,i+1).
\end{equation}

Because the $\pi_i$'s satisfy the braid relations, for any $w\in S_m$ with reduced decomposition
$w=\sigma_{i_1}\cdots\sigma_{i_\ell}$ we may unambiguously set $\pi_w=\pi_{i_1}\cdots\pi_{i_\ell}$.
By the Bernstein presentation, $\H^{(m)}$ is then a free module over $\C[x^{\pm}]$ of rank $m!$, with
basis the Demazure operators $\{\pi_w\}_{w\in S_m}$.

The transposition $\sigma_i$ itself lies in $\H^{(m)}$.  Indeed, solving \eqref{pidef} for
$\sigma_i$ gives
\begin{equation}\label{sigmafrompi}
\sigma_i=x_{i+1}^{-1}\bigl(x_i-(x_i-x_{i+1})\,\pi_i\bigr),
\end{equation}
whose coefficients are Laurent polynomials.  Hence $\H^{(m)}$ contains the crossed product
$\C[x^{\pm}]\rtimes S_m$, and, moving scalars past permutations through $g\,w=w\,(w^{-1} g)$, every
$a\in\H^{(m)}$ has a unique normal form
\begin{equation}\label{normalform}
a=\sum_{w\in S_m} w\,a_{w},
\end{equation}
in which $a_w \in \C[x^{\pm}]$.  The action of $\H^{(m)}$ on $\C[x^{\pm}]$ is faithful.  Throughout,
$\H^{(m)}$ is regarded as a module over the Laurent polynomial ring $\C[x^{\pm}]$.
We should stress that all of the idempotents constructed in this
article lie in $\H^{(m)}$ itself, that is, they are defined over the Laurent polynomials.

Let $w_0$ be the longest permutation of $S_m$, let $\delta=(m-1,m-2,\dots,1,0)$, write
$x^{\mu}=x_1^{\mu_1}\cdots x_m^{\mu_m}$ for an integer vector $\mu$, and let
$$
a_\mu=\sum_{w\in S_m}(-1)^{\ell(w)}\,w\bigl(x^{\mu}\bigr)
$$
be the alternant, so that $a_\delta$ is the Vandermonde product $\prod_{i<j}(x_i-x_j)$.  We denote by
$$
\A=\sum_{w\in S_m}(-1)^{\ell(w)}\,w,\qquad \partial_{w_0}=\frac{1}{a_\delta}\,\A
$$
the antisymmetrization operator and the maximal divided difference respectively.  The longest
Demazure operator then has the clean closed form
\begin{equation}\label{piw0}
\pi_{w_0}=\frac{1}{a_\delta}\,\A\,x^{\delta}=\partial_{w_0}\,x^{\delta}.
\end{equation}
The operator $\partial_{w_0}=\pi_{w_0}\,x^{-\delta}$ will be fundamental
in what
follows.  Observe that $w \partial_{w_0}=\partial_{w_0}$ implies, for any integer vector $\mu$, the
key product rule
\begin{equation}\label{coreproduct}
\partial_{w_0}\;x^{\mu}\;\partial_{w_0}
=\frac{1}{a_\delta}\,\A\;x^{\mu} \, \partial_{w_0}
=\frac{a_\mu}{a_\delta}\;\partial_{w_0},
\end{equation}
since $\A\,x^\mu \, \partial_{w_0}=\bigl(\sum_v(-1)^{\ell(v)}v(x^\mu)\bigr) \, \partial_{w_0}
=a_\mu \, \partial_{w_0}$.

We will set
$$
e_m=x_1\cdots x_m .
$$
The element $e_m$ is a central  unit  in $\H^{(m)}$. It is homogeneous
of degree $m$ for the grading of $\H^{(m)}$ in which $\deg x_j=1$ and $\deg\pi_i=0$.  We thus have
that $\H^{(m)}=\bigoplus_{d\in\Z}\H^{(m)}_d$, each Demazure operator $\pi_w$ being homogeneous of
degree $0$.  Powers of $e_m$ are the only units that will occur below, and the following
lemma will allow us to dispense with them altogether, since they can always be restored by a degree
count.

\begin{lemma}\label{lemrigid}
Let $A,B\in\H^{(m)}$ be homogeneous of degrees $a$ and $b$ and suppose that they have the same image
in $\H^{(m)}/(e_m-1)\H^{(m)}$.  Then either $A=B=0$, or $m$ divides $a-b$ and
$$
A=e_m^{\,(a-b)/m}\,B .
$$
\end{lemma}

\begin{proof}
Let $C\ne0$ and let $d_l$ and $d_u$ be the lowest and the highest degrees occurring in $C$.  In
$(e_m-1)C$ the component of degree $d_l$ is $-C_{d_l}\ne0$ and that of degree $d_u+m$ is
$e_m\,C_{d_u}\ne0$.  As $m\ge1$ these degrees differ, so no nonzero element of $(e_m-1)\H^{(m)}$ is
homogeneous, and the quotient map is injective on each $\H^{(m)}_d$.

Now let $A-B=(e_m-1)C$ with $A,B$ homogeneous of degrees $a$ and $b$, where we may suppose that
$a\ge b$, and proceed by induction on $a-b$.  If $a=b$, then $A-B$ is homogeneous, hence zero by the
first part of the proof.  So let $a>b$.  If $C=0$ then $A=B$, which forces $A=B=0$ since $a\neq b$.
Otherwise, the components of lowest and of highest degree of $(e_m-1)C$ are nonzero and of distinct
degrees, so that they must be $-B$ and $A$ respectively, that is,
$$
A=e_m\,C_{d_u} \quad {\rm and} \quad B=C_{d_l},
$$
where $d_u+m=a$ and $d_l=b$.  Setting $A'=C_{d_u}$ and $D=C-C_{d_u}$, we get that
$A'-A=-(e_m-1)C_{d_u}=(e_m-1)(D-C)$.  Therefore, $A-B=(e_m-1)C$ turns into $A'-B=(e_m-1)D$, with
$A'\neq0$ and $\deg A'-\deg B=a-m-b\ge0$.  By induction, we thus have that $a-m-b=km$ and
$A'=e_m^{\,k}B$, which implies that $A=e_mA'=e_m^{\,(a-b)/m}\,B$.
\end{proof}

\section{Charge and cocharge}\label{sec:charge}

We now recall the charge and cocharge statistics.
\begin{definition}\label{defcharge}
Let $\sigma\in S_m$ and write $i_k=\sigma^{-1}(k)$ for the position of the value $k$.  The charge
vector $\chv(\sigma)=(\chv(\sigma)_1,\dots,\chv(\sigma)_m)$ and the cocharge vector
$\cochv(\sigma)=(\cochv(\sigma)_1,\dots,\cochv(\sigma)_m)$ are defined by
$$
\chv(\sigma)_{i_1}=\cochv(\sigma)_{i_1}=0,
$$
and, for $k=2,\dots,m$,
$$
\chv(\sigma)_{i_k}=
\begin{cases}
\chv(\sigma)_{i_{k-1}}+1 & \text{if } i_k>i_{k-1},\\[2pt]
\chv(\sigma)_{i_{k-1}} & \text{if } i_k<i_{k-1},
\end{cases}
\qquad {\rm and} \qquad
\cochv(\sigma)_{i_k}=
\begin{cases}
\cochv(\sigma)_{i_{k-1}} & \text{if } i_k>i_{k-1},\\[2pt]
\cochv(\sigma)_{i_{k-1}}+1 & \text{if } i_k<i_{k-1}.
\end{cases}
$$
In words, reading the values $1,2,\dots,m$ in increasing order, the charge is incremented each time
the next value lies to the right of the previous one, and the cocharge is incremented otherwise.  The
two vectors are indexed by position.
\end{definition}

For instance, if $\sigma=[4,1,5,3,2]$ then $\chv(\sigma)=(1,0,2,1,1)$ and $\cochv(\sigma)=(2,0,2,1,0)$.  In general, we also have
$$
\chv(\Id)=\delta^{\,r}=(0,1,\dots,m-1),\quad \cochv(\Id)=(0,\dots,0),\quad
\chv(w_0)=(0,\dots,0),\quad \cochv(w_0)=\delta,
$$
where $v^{\,r}=(v_m,\dots,v_1)$ denotes the reversal of a vector $v$.

We stress that nothing is new in Definition~\ref{defcharge} except the decision to keep the vectors.  The sums
$\ch(\sigma)=\sum_j\chv(\sigma)_j$ and $\coch(\sigma)=\sum_j\cochv(\sigma)_j$ are the charge and the
cocharge of $\sigma$ in the usual sense, the statistics of Lascoux and Sch\"utzenberger \cite{LS} that
give the combinatorial interpretation
$$
K_{\lambda\mu}(q)=\sum_{T} q^{\,\mathrm{charge}(T)}
$$
of the Kostka-Foulkes polynomials, the sum being over the semistandard tableaux of shape $\lambda$
and content $\mu$, the charge being computed on the reading word of $T$ (see \cite[III.6]{MacSF}).
Moreover the entries of our two vectors are exactly the
quantities produced by the recursive definition of those statistics, since one reads the values
$1,2,\dots,m$ in increasing order and increments by one at each step, the running values being
recorded at the position of the value just read rather than added up at the end.  What we do here is
simply to keep the vector instead of its sum, and the point of this article is that the vector, and
not only the number, carries information.  The charge monomials $x^{\chv(\sigma)}$ are, up to a reindexing of
$S_m$, the descent monomials of Garsia and Stanton \cite[Prop.~2.8]{GLW} (see also Hanada
\cite[Lemma~3.1]{Han}). In particular, they form a
basis of $\C[x^{\pm}]$ over the symmetric Laurent polynomials, a fact that will reappear in
Proposition~\ref{propLdual}.

The charge and cocharge vectors satisfy the following elementary properties.

\begin{lemma}\label{lemmacharge}
For every $\sigma\in S_m$ we have
\begin{enumerate}
\item $\chv(\sigma)+\cochv(\sigma)=\bigl(\sigma(1)-1,\dots,\sigma(m)-1\bigr)$;
\item $\chv(\sigma w_0)=\cochv(\sigma)^{\,r}$;
\item $\cochv(\sigma w_0)=\chv(\sigma)^{\,r}$;
\item $\cochv(w_0\sigma)+\chv(\sigma)=d^m$, where $d$ is the entry of $\chv(\sigma)$ in the position of
the value $m$, that is, $d=\chv(\sigma)_{i_m}$;
\item $\chv(w_0\sigma)+\cochv(\sigma)=(m-1-d)^m$, with $d$ as in $(4)$,
\end{enumerate}
where $c^m$ stands for the constant vector $(c,\dots,c)$.
\end{lemma}

\begin{proof}
Identity~(1) is \cite[Lemma~2.5]{GLW}, and (2) and (3) are \cite[Eq.~(2.1)]{GLW}, since
right multiplication by $w_0$ reverses the one-line notation.  Since $w_0\sigma$ is the complement of
$\sigma$, and since the largest entry of $\chv(\sigma)$ is the charge $d$ of the value $m$, (4) is
\cite[Eq.~(2.2)]{GLW}.  Finally, (5) follows from (4) and from (1) applied to $w_0\sigma$.
\end{proof}

\section{The idempotents $\psi_\sigma$}\label{sec:psi}

We attach to every $\sigma\in S_m$ the element
\begin{equation}\label{psidef}
\psi_\sigma=(-1)^{\ell(\sigma w_0)}\,x^{\chv(\sigma)}\,\partial_{w_0}\,x^{\cochv(\sigma)}
=(-1)^{\ell(\sigma w_0)}\,x^{\chv(\sigma)}\,\pi_{w_0}\,x^{\,\cochv(\sigma)-\delta},
\end{equation}
the second equality coming from $\partial_{w_0}=\pi_{w_0}x^{-\delta}$.
At $\sigma=w_0$, where
$\chv(w_0)=0$ and $\cochv(w_0)=\delta$, one recovers $\psi_{w_0}=\partial_{w_0}x^{\delta}=\pi_{w_0}$,
the longest Demazure operator itself.  The
symmetrical middle expression in \eqref{psidef}, with the maximal divided difference
$\partial_{w_0}$ flanked by the charge and cocharge monomials of $\sigma$ itself, is the form that we
shall use in computations.  We will see below that the $\psi_\sigma$'s form a basis of $\H^{(m)}$.
Each of them is an idempotent, and arbitrary products are easy to evaluate.

\begin{proposition}\label{propproduct}
For all $w,\sigma\in S_m$,
\begin{align}
\psi_w\psi_\sigma
&=(-1)^{\ell(\sigma w_0)}\,\frac{a_{\chv(\sigma)+\cochv(w)}}{a_\delta}\;
\psi_w\;x^{\,\cochv(\sigma)-\cochv(w)}\label{eq1}\\
&=(-1)^{\ell(ww_0)}\,\frac{a_{\chv(\sigma)+\cochv(w)}}{a_\delta}\;
x^{\,\chv(w)-\chv(\sigma)}\;\psi_\sigma.\label{eq2}
\end{align}
In particular, taking $\sigma=w$ gives
$$
\psi_w\,\psi_w=\psi_w.
$$
The quotient $a_{\chv(\sigma)+\cochv(w)}/a_\delta$ is a symmetric function (up to sign a Schur
function).  As such it commutes with the operators, and it may be placed on either side in
\eqref{eq1} and \eqref{eq2}.
\end{proposition}

\begin{proof}
Abbreviating $\partial=\partial_{w_0}$ and using \eqref{psidef}, we have that
\begin{align*}
\psi_{w}\psi_{\sigma}
&=(-1)^{\ell(w\sigma)}\Bigl(x^{\chv(w)}\,\partial\,x^{\cochv(w)}\Bigr)
\Bigl(x^{\chv(\sigma)}\,\partial\,x^{\cochv(\sigma)}\Bigr)\\
&=(-1)^{\ell(w\sigma)}\,x^{\chv(w)}\,\partial\;x^{\chv(\sigma)+\cochv(w)}\;\partial\,x^{\cochv(\sigma)},
\end{align*}
where the two copies of $(-1)^{\ell(w_0)}$ have cancelled.  Applying the product rule
\eqref{coreproduct} with $\mu=\chv(\sigma)+\cochv(w)$, we obtain
\begin{equation}\label{middlestep}
\psi_{w}\psi_{\sigma}
=(-1)^{\ell(w\sigma)}\,\frac{a_{\chv(\sigma)+\cochv(w)}}{a_\delta}\;
x^{\chv(w)}\,\partial\,x^{\cochv(\sigma)}.
\end{equation}
Since $x^{\chv(w)}\,\partial=(-1)^{\ell(ww_0)}\psi_w\,x^{-\cochv(w)}$, multiplying
\eqref{middlestep} on the right recovers $\psi_w$ and yields \eqref{eq1}.  Recovering $\psi_\sigma$
on the left in the same way gives \eqref{eq2}.

For the idempotency, set $\sigma=w$ in \eqref{middlestep}.  From Lemma~\ref{lemmacharge}(1), we have
that $\chv(w)+\cochv(w)=w-1^m$, so that
$$
\delta=w_0-1^m=(w-1^m)\,w^{-1}w_0=\bigl(\chv(w)+\cochv(w)\bigr)\,w^{-1}w_0,
$$
whence
$$
\frac{a_{\chv(w)+\cochv(w)}}{a_\delta}=(-1)^{\ell(w^{-1})+\ell(w_0)}=(-1)^{\ell(ww_0)}.
$$
Substituting into \eqref{eq1} (with $\sigma=w$, so that the trailing monomial is $x^0=1$) gives
$\psi_w\psi_w=\psi_w$, as wanted.
\end{proof}

\section{The $*$ anti-automorphism}\label{sec:star}

The affine $0$-Hecke algebra carries an involutive anti-automorphism $*:\H^{(m)}\to\H^{(m)}$, defined
on the Demazure generators and the Laurent scalars by
\begin{equation}\label{stardef}
\pi_i^*=1-\pi_i\ \ (i=1,\dots,m-1),\qquad
x_j^*=x_j^{-1}\ \ (j=1,\dots,m).
\end{equation}
In terms of the generators of $\C[x^{\pm}]\rtimes S_m$, it is the anti-automorphism such that $\sigma_i^*=-\sigma_i$
and $x_j^*=x_j^{-1}$.  On $S_m$ it therefore acts by $w^*=(-1)^{\ell(w)}w^{-1}$.

\begin{proposition}\label{propstar}
For all $\sigma\in S_m$, we have that
$$
\psi_\sigma^*=\psi_{w_0\sigma}.
$$
\end{proposition}

\begin{proof}
Both $\psi_\sigma^*$ and $\psi_{w_0\sigma}$ are homogeneous of degree $0$.  Indeed, summing the
entries in Lemma~\ref{lemmacharge}(1) gives $\coch(\sigma)+\ch(\sigma)=|\delta|$ for the two total
statistics, while
$\partial_{w_0}$ lowers degrees by $|\delta|$, so that $\psi_\sigma$ preserves degrees, and so does
$\psi_\sigma^*$.  By Lemma~\ref{lemrigid} it therefore suffices to prove the identity modulo
$e_m=1$, and in that computation all monomials $x^{c^m}=e_m^{\,c}$ with constant exponent vector may
simply be dropped.

Under $x_j\mapsto x_j^{-1}$ the Vandermonde transforms as
$a_\delta^*=(-1)^{\ell(w_0)}e_m^{-(m-1)}a_\delta$, so that $\partial_{w_0}=\frac{1}{a_\delta}\A$
satisfies
$$
\partial_{w_0}^*= \A^* \frac{1}{a_\delta^*}=(-1)^{\ell(w_0)}e_m^{\,m-1}\,\frac{1}{a_\delta}\,\A
=(-1)^{\ell(w_0)}\,e_m^{\,m-1}\,\partial_{w_0},
$$
that is, $\partial_{w_0}^*=(-1)^{\ell(w_0)}\partial_{w_0}$ once the power of $e_m$ is dropped.
Applying $*$ to \eqref{psidef} and reversing the order of the factors, we thus get
$$
\psi_\sigma^*
=(-1)^{\ell(\sigma w_0)}\,\bigl(x^{\cochv(\sigma)}\bigr)^*\,\partial_{w_0}^*\,\bigl(x^{\chv(\sigma)}\bigr)^*
=(-1)^{\ell(\sigma)}\,x^{-\cochv(\sigma)}\,\partial_{w_0}\,x^{-\chv(\sigma)} .
$$
Now Lemma~\ref{lemmacharge}(4) and (5) say precisely that $-\cochv(\sigma)$ and $\chv(w_0\sigma)$,
respectively $-\chv(\sigma)$ and $\cochv(w_0\sigma)$, differ by a constant vector.  The corresponding
monomials are powers of $e_m$ and may thus be dropped.  Using
$(-1)^{\ell(w_0\sigma w_0)}=(-1)^{\ell(\sigma)}$, we finally obtain
$$
\psi_\sigma^*
=(-1)^{\ell(\sigma)}\,x^{\chv(w_0\sigma)}\,\partial_{w_0}\,x^{\cochv(w_0\sigma)}
=\psi_{w_0\sigma},
$$
which proves the proposition.
\end{proof}

\section{The charge-cocharge graph and the idempotents $L_w$}\label{sec:LR}

By the factor $a_{\chv(\sigma)+\cochv(w)}$ in \eqref{eq1} and \eqref{eq2}, and since $a_\mu\neq 0$ if
and only if $\mu$ has pairwise distinct entries, we have that
\begin{equation}\label{vanishing}
\psi_w\psi_\sigma=0\quad\Longleftrightarrow\quad
\chv(\sigma)+\cochv(w)\ \text{has a repeated entry}.
\end{equation}
It is therefore natural to define a directed graph on $S_m$, which we call the charge-cocharge
graph, with an edge $w\to\sigma$ whenever $\sigma\neq w$ and $\chv(\sigma)+\cochv(w)$ has no repeated
entry, that is, whenever $\psi_w\psi_\sigma\neq 0$.

\begin{remark}
This is the arrow relation of \cite[Definition~3.1]{GLW}, except that the relation of \cite{GLW} also contains the loops $\sigma\to\sigma$.  It is
shown in \cite[Thm.~3.8]{GLW} that the charge-cocharge graph is acyclic, that is, that there is no chain
\begin{equation}\label{nochain}
\sigma\to w^{(1)}\to w^{(2)}\to\cdots\to w^{(l)}\to\sigma .
\end{equation}
\end{remark}

The acyclicity \eqref{nochain} implies, via \eqref{vanishing}, that no product
$\psi_\sigma\psi_{w^{(1)}}\cdots\psi_{w^{(l)}}\psi_\sigma$ with some $w^{(i)}\neq\sigma$ can be
nonzero.  Using this, we will now build a complete set of orthogonal idempotents.

Let $C_\sigma$ be the set of chains of the charge-cocharge graph originating at $\sigma$, that is,
the sequences
$$
\sigma\to w^{(1)}\to w^{(2)}\to\cdots\to w^{(l)},
$$
which are said to have length $l$ (we regard $\sigma\in C_\sigma$ as the chain of length $0$).  By
acyclicity the chains have bounded length, so that $C_\sigma$ is finite.  We then define
\begin{equation}\label{Ldef}
L_\sigma=\sum_{C_\sigma}(-1)^l\,\psi_\sigma\,\psi_{w^{(1)}}\cdots\psi_{w^{(l)}},
\end{equation}
the sum being over all chains in $C_\sigma$.

\begin{lemma}\label{lemmaimportant}
For all $w,\sigma\in S_m$, we have that
$$
\psi_w L_w=L_w,\qquad L_w\psi_w=\psi_w,\qquad L_w\psi_\sigma=0\ \ (w\neq\sigma).
$$
In particular $L_w\neq 0$ for all $w\in S_m$.
\end{lemma}

\begin{proof}
The relation $\psi_wL_w=L_w$ is immediate from \eqref{Ldef} and the idempotency $\psi_w^2=\psi_w$.

For $L_w\psi_w$, observe that in
$L_w\psi_w=\bigl(\sum(-1)^l\psi_w\psi_{w^{(1)}}\cdots\psi_{w^{(l)}}\bigr)\psi_w$ every term with
$l\ge 1$ vanishes, since a nonzero $\psi_w\psi_{w^{(1)}}\cdots\psi_{w^{(l)}}\psi_w$ would produce a
chain \eqref{nochain}.  Only the length-$0$ term survives, giving
$L_w\psi_w=\psi_w\psi_w=\psi_w$.

Now let $w\neq\sigma$ and consider
$L_w\psi_\sigma=\sum(-1)^l\psi_w\psi_{w^{(1)}}\cdots\psi_{w^{(l)}}\psi_\sigma$.  Suppose that a
summand $\psi_w\psi_{w^{(1)}}\cdots\psi_{w^{(l)}}\psi_\sigma$ is nonzero.  If $w^{(l)}\neq\sigma$,
then $w\to w^{(1)}\to\cdots\to w^{(l)}\to\sigma$ is again a chain in $C_w$, and the two terms
$$
(-1)^l\bigl(\psi_w\psi_{w^{(1)}}\cdots\psi_{w^{(l)}}\bigr)\psi_\sigma
+(-1)^{l+1}\bigl(\psi_w\psi_{w^{(1)}}\cdots\psi_{w^{(l)}}\psi_\sigma\bigr)\psi_\sigma=0
$$
cancel, using $\psi_\sigma^2=\psi_\sigma$.  If instead $w^{(l)}=\sigma$, then
$w\to w^{(1)}\to\cdots\to w^{(l-1)}$ is a chain in $C_w$, and
$$
(-1)^l\bigl(\psi_w\psi_{w^{(1)}}\cdots\psi_{w^{(l-1)}}\psi_\sigma\bigr)\psi_\sigma
+(-1)^{l-1}\bigl(\psi_w\psi_{w^{(1)}}\cdots\psi_{w^{(l-1)}}\bigr)\psi_\sigma=0.
$$
The nonzero summands thus cancel in pairs, so that $L_w\psi_\sigma=0$.  Finally,
$L_w\psi_w=\psi_w\neq0$ forces $L_w\neq0$.
\end{proof}

The form of $\psi_w$ yields a one-line absorption principle that drives everything below.

\begin{lemma}\label{lemabsorb}
For every
$w\in S_m$,
$$
\H^{(m)}\,\psi_w=\C[x^{\pm}]\,\psi_w,\qquad \psi_w\,\H^{(m)}=\psi_w\,\C[x^{\pm}].
$$
\end{lemma}

\begin{proof}
From the idempotency of the $\pi_i$'s, it follows that $\pi_v\pi_{w_0}=\pi_{w_0}=\pi_{w_0}\pi_v$ for all
$v\in S_m$.  Expanding $h\in\H^{(m)}$ in the Demazure basis $\{\pi_v\}$ therefore gives
$h\,\pi_{w_0}\in\C[x^{\pm}]\pi_{w_0}$ and $\pi_{w_0}\,h\in\pi_{w_0}\C[x^{\pm}]$, that is,
$\H^{(m)}\pi_{w_0}=\C[x^{\pm}]\pi_{w_0}$ and $\pi_{w_0}\H^{(m)}=\pi_{w_0}\C[x^{\pm}]$.  Finally, we
have that $\psi_w=\pm\,x^{\chv(w)}\,\pi_{w_0}\,x^{\cochv(w)-\delta}$ by \eqref{psidef} and
\eqref{piw0}, and the monomials $x^{\chv(w)}$ and $x^{\cochv(w)-\delta}$ are units of $\C[x^{\pm}]$.
The two displayed identities follow.
\end{proof}

\begin{theorem}\label{thmL}
The elements $\{L_w\}_{w\in S_m}$ form a complete set of orthogonal idempotents: for all
$w,\sigma\in S_m$,
$$
L_w L_w=L_w,\qquad L_w L_\sigma=0\ \ (w\neq\sigma),\qquad \sum_{w\in S_m}L_w=1.
$$
Moreover they form a basis of $\H^{(m)}$ as a left $\C[x^{\pm}]$-module, that is, every
$a\in\H^{(m)}$ can be written uniquely as $a=\sum_w c_w\,L_w$ with $c_w\in\C[x^{\pm}]$.
\end{theorem}

\begin{proof}
From Lemma~\ref{lemmaimportant}, we have that
$$
L_wL_w=L_w(\psi_wL_w)=(L_w\psi_w)L_w=\psi_wL_w=L_w,
$$
and for $w\neq\sigma$, writing $L_\sigma=\psi_\sigma L_\sigma$, we get
$L_wL_\sigma=(L_w\psi_\sigma)L_\sigma=0$.

We now prove the independence.  If $\sum_w c_wL_w=0$ with $c_w\in\C[x^{\pm}]$, then multiplying on
the right by $\psi_\sigma$ and using $L_w\psi_\sigma=\delta_{w,\sigma}\psi_\sigma$
(Lemma~\ref{lemmaimportant}) leaves $c_\sigma\psi_\sigma=0$.  Since $\C[x^{\pm}]$ is a domain and
$\psi_\sigma\neq0$, this forces $c_\sigma=0$.

For the completeness, we first observe that the $\{\psi_w\}$ are $\C[x^{\pm}]$-independent.  Indeed,
from $\sum_w\psi_wc_w=0$, left-multiplication by $L_\sigma$ and Lemma~\ref{lemmaimportant} give
$\psi_\sigma c_\sigma=0$, so that $c_\sigma=0$.  Pass now to the fraction field and set
$\H^{(m)}_{\C(x)}=\H^{(m)}\otimes_{\C[x^{\pm}]}\C(x)$.  This independence holds a fortiori over
$\C(x)$, and, as there are $m!$ of the $\psi_w$'s and
$\dim_{\C(x)}\H^{(m)}_{\C(x)}=m!$, they form a $\C(x)$-basis.  Hence
$1=\sum_\sigma\psi_\sigma b_\sigma$ for some $b_\sigma\in\C(x)$.  The element $y:=1-\sum_wL_w$
satisfies, for every $\sigma$,
$$
y\,\psi_\sigma=\psi_\sigma-\Bigl(\sum_wL_w\Bigr)\psi_\sigma=\psi_\sigma-\psi_\sigma=0
$$
by Lemma~\ref{lemmaimportant}.  We thus get that
$y=y\cdot 1=\sum_\sigma (y\psi_\sigma)\,b_\sigma=0$, that is, $\sum_wL_w=1$.

It only remains to prove the spanning.  For $a\in\H^{(m)}$, completeness gives $a=\sum_w aL_w$.
Using $L_w=\psi_wL_w$ and Lemma~\ref{lemabsorb}, we obtain
$$
aL_w=(a\psi_w)L_w\in\bigl(\C[x^{\pm}]\psi_w\bigr)L_w=\C[x^{\pm}]\,\psi_wL_w=\C[x^{\pm}]\,L_w,
$$
so that $a=\sum_w c_wL_w$ with $c_w\in\C[x^{\pm}]$.
\end{proof}

\begin{remark}
The sidedness in Theorem~\ref{thmL} is essential.  By Lemma~\ref{lemabsorb}, every chain product in
\eqref{Ldef} lies in $\psi_w\H^{(m)}=\psi_w\C[x^{\pm}]$, so that $L_w=\psi_w\,u_w$ for a single
$u_w\in\C[x^{\pm}]$.  But $u_w$ need not be a unit.  For instance, at $m=4$ one finds
$u_{2143}=1-x_1x_2/(x_3x_4)$.  The transition matrix from the right $\C[x^{\pm}]$-basis
$\{\psi_w\}$ to $\{L_w\}$ is thus $\operatorname{diag}(u_w)$, whose determinant $\prod_w u_w$ is not
a unit for $m\ge 4$.  Hence $\{L_w\}$ is not a right $\C[x^{\pm}]$-basis, even though it is a left
one.  For $m\le 3$ the charge-cocharge graph has no edges, in which case $L_w=\psi_w$ and the
distinction disappears.
\end{remark}

\begin{example}\label{exLm4}
For $m=2$ and $m=3$ the charge-cocharge graph has no edges, so that all the chains in \eqref{Ldef}
have length $0$ and the two families coincide,
$$
L_w=\psi_w\qquad (w\in S_m,\ m\le 3).
$$
The first corrections occur at $m=4$, where the graph has exactly eight edges \cite[(3.1) and
Prop.~3.12]{GLW}.  Each of the eight
sources has a single outgoing edge, and no target of an edge is itself a source, so that every chain
has length at most one and \eqref{Ldef} reduces to
$$
L_w=\psi_w-\psi_w\psi_\sigma=\psi_w\,u_w
$$
at those eight permutations, and to $L_w=\psi_w$ at the sixteen others.  Writing $w\to\sigma$ for
the edge, the eight corrections are
$$
\begin{array}{llll}
2143\to 4231, & u_w=1-\dfrac{x_1x_2}{x_3x_4}, &\qquad
4321\to 3142, & u_w=1-\dfrac{x_3x_4}{x_1x_2},\\[10pt]
1432\to 2314, & u_w=1-\dfrac{x_1x_4}{x_2x_3}, &\qquad
3214\to 1423, & u_w=1-\dfrac{x_2x_3}{x_1x_4},\\[10pt]
4132\to 2341, & u_w=1+\dfrac{x_2}{x_1}, &\qquad
2413\to 1234, & u_w=1+\dfrac{x_3}{x_2},\\[10pt]
3241\to 4123, & u_w=1+\dfrac{x_4}{x_3}, &\qquad
1324\to 3412, & u_w=1+\dfrac{x_1}{x_4}.
\end{array}
$$
The four scalars in the last two lines are units of $\C[x^{\pm}]$, whereas the four in the first two
are not, which is the failure of the right basis property in the remark above.  \end{example}

\begin{corollary}\label{coropsi}
The elements $\{\psi_w\}_{w\in S_m}$ form a two-sided basis of $\H^{(m)}$ over $\C[x^{\pm}]$.
\end{corollary}

\begin{proof}
We show that $\{\psi_w\}$ is a right $\C[x^{\pm}]$-basis, the left case then following formally.  For
the independence, if $\sum_w\psi_w c_w=0$ with $c_w\in\C[x^{\pm}]$, multiplying on the left by
$L_\sigma$ and using $L_\sigma\psi_w=\delta_{\sigma,w}\psi_\sigma$ (Lemma~\ref{lemmaimportant}) gives
$\psi_\sigma c_\sigma=0$, whence $c_\sigma=0$.  For the spanning, Theorem~\ref{thmL} gives, for any
$a\in\H^{(m)}$, that $a=\sum_wL_wa=\sum_w\psi_w\,(L_wa)$ (using $L_w=\psi_wL_w$), and
$\psi_w(L_wa)\in\psi_w\H^{(m)}=\psi_w\C[x^{\pm}]$ by Lemma~\ref{lemabsorb}.  Hence
$a\in\sum_w\psi_w\C[x^{\pm}]$.  Finally, the anti-automorphism $*$ maps $\C[x^{\pm}]$ onto itself and
permutes $\{\psi_w\}$ among themselves (Proposition~\ref{propstar}), so that it sends the right basis
just obtained to a left basis.  The family $\{\psi_w\}$ is thus a basis on both sides.
\end{proof}

\section{A dual family}\label{sec:dualfam}

Applying the anti-automorphism $*$ and Proposition~\ref{propstar} (which gives
$\psi_\sigma^*=\psi_{w_0\sigma}$) produces a second family of idempotents,
$$
R_w:=(L_{w_0 w})^*=\sum_{C^*_{w}}(-1)^l\,\psi_{w^{(l)}}\cdots\psi_{w^{(1)}}\psi_w,
$$
where $C^*_{w}$ is the set of chains of the reversed charge-cocharge graph originating at $w$.  An
edge $w\to\sigma$ in this reversed graph means that $\psi_\sigma\psi_w\neq0$, or equivalently that
$\chv(w)+\cochv(\sigma)$ has distinct entries.  Applying $*$ to Theorem~\ref{thmL} and
Lemma~\ref{lemmaimportant} then gives the following.

\begin{theorem}\label{thmR}
The elements $\{R_w\}_{w\in S_m}$ form a complete set of orthogonal idempotents: for all
$w,\sigma\in S_m$,
$$
R_w R_w=R_w,\qquad R_w R_\sigma=0\ \ (w\neq\sigma),\qquad \sum_{w\in S_m}R_w=1.
$$
Moreover, for all $w,\sigma\in S_m$,
$$
R_w\psi_w=R_w,\qquad \psi_w R_w=\psi_w,\qquad \psi_\sigma R_w=0\ \ (w\neq\sigma),
$$
and $\{R_w\}$ is a basis of $\H^{(m)}$ as a right $\C[x^{\pm}]$-module, that is, every
$a\in\H^{(m)}$ is uniquely $a=\sum_w R_w\,c_w$ with $c_w\in\C[x^{\pm}]$.  Dually to the remark
following Theorem~\ref{thmL}, it is not a left basis for $m\ge 4$.
\end{theorem}

\section{Two bases over the symmetric Laurent polynomials, and Schubert polynomials}\label{sec:twoparam}

We now extend the idempotents $\psi_\sigma$ of Section~\ref{sec:psi} to a family indexed by pairs
of permutations, the two monomials flanking $\partial_{w_0}$ being allowed to come from two
different permutations.  We will show below that the $(m!)^2$ elements obtained in this way form a
basis of $\H^{(m)}$ over the ring $\Lambda$ of symmetric Laurent polynomials.
For $w,u\in S_m$, we set
\begin{equation}\label{psi2def}
\psi_{w,u}=(-1)^{\ell(wuw_0)}\,x^{\chv(w)}\,\partial_{w_0}\,x^{\cochv(u)}.
\end{equation}
On the diagonal these recover the idempotents of Section~\ref{sec:psi} up to sign.  Indeed, comparing
\eqref{psi2def} with \eqref{psidef} gives $\psi_{w,w}=(-1)^{\ell(w)}\psi_w$.  We first generalize
Proposition~\ref{propproduct}.

\begin{proposition}\label{prop2product}
For all $w,u,v,\sigma\in S_m$, we have that
$$
\psi_{w,u}\,\psi_{v,\sigma}=(-1)^{\ell(uvw_0)}\,\frac{a_{\chv(v)+\cochv(u)}}{a_\delta}\,\psi_{w,\sigma}.
$$
In particular,
$$
\psi_w\,\psi_{w,\sigma}=\psi_{w,\sigma}\qquad\text{and}\qquad \psi_{w,\sigma}\,\psi_\sigma=\psi_{w,\sigma}.
$$
\end{proposition}

\begin{proof}
This is the computation of Proposition~\ref{propproduct} with the outer monomials left untouched.
Expanding the two factors with \eqref{psi2def}, the two copies of $(-1)^{\ell(w_0)}$ cancel and the
two inner monomials meet as $x^{\chv(v)+\cochv(u)}$, so that the product rule \eqref{coreproduct}
applied with $\mu=\chv(v)+\cochv(u)$ leaves
$x^{\chv(w)}\partial_{w_0}x^{\cochv(\sigma)}=(-1)^{\ell(w\sigma w_0)}\psi_{w,\sigma}$.
The two special cases
follow by taking $u=v=w$ and $u=v=\sigma$ respectively, together with
$a_{\chv(w)+\cochv(w)}/a_\delta=(-1)^{\ell(ww_0)}$ from the proof of
Proposition~\ref{propproduct}.
\end{proof}

The anti-automorphism $*$ of Section~\ref{sec:star} acts on the extended family as the transpose,
composed with the complement on both indices.

\begin{proposition}\label{propstar2}
For all $w,u\in S_m$ we have that
$$
\psi_{w,u}^{\,*}=(-1)^{\ell(w_0)}\,e_m^{\,c(w,u)}\;\psi_{w_0u,\,w_0w},
$$
where the exponent $c(w,u)\in\Z$ is determined by the degrees through Lemma~\ref{lemrigid}, and
$c(w,w)=0$.  In the convention $e_m=1$ of Section~\ref{sec:fw} the formula reads
$\psi_{w,u}^{\,*}=(-1)^{\ell(w_0)}\psi_{w_0u,w_0w}$.
\end{proposition}

\begin{proof}
As in the proof of Proposition~\ref{propstar}, the Vandermonde satisfies
$a_\delta^*=(-1)^{\ell(w_0)}e_m^{-(m-1)}a_\delta$, so that
$\partial_{w_0}^*=(-1)^{\ell(w_0)}\partial_{w_0}$ modulo powers of $e_m$.  Applying $*$ to
\eqref{psi2def} and reversing the order of the factors gives
$$
\psi_{w,u}^{\,*}=(-1)^{\ell(wuw_0)+\ell(w_0)}\,x^{-\cochv(u)}\,\partial_{w_0}\,x^{-\chv(w)}  = (-1)^{\ell(wu)}\,x^{-\cochv(u)}\,\partial_{w_0}\,x^{-\chv(w)} .
$$
By Lemma~\ref{lemmacharge}(4) and (5), the vectors $-\cochv(u)$ and $\chv(w_0u)$, respectively
$-\chv(w)$ and $\cochv(w_0w)$, differ by constant vectors, whose monomials are powers of $e_m$.
Hence $\psi_{w,u}^{\,*}$ and $\psi_{w_0u,w_0w}$ agree up to a sign and a power of $e_m$, and
comparing the two signs, $(-1)^{\ell(wu)}$ against
$(-1)^{\ell(w_0u\,w_0w\,w_0)}$, the ratio is
$(-1)^{\ell(w_0)}$.  The power of $e_m$ is then unique by Lemma~\ref{lemrigid}.  On the diagonal
$\psi_{w,w}$ is homogeneous of degree $0$, so that $c(w,w)=0$ and the formula reduces to
Proposition~\ref{propstar}, as it must.
\end{proof}

Exactly as in Lemma~\ref{lemmaimportant} and its dual, we have
the following absorption rules.
\begin{proposition}\label{prop2LR}
For all $w,u,\sigma\in S_m$ with $\sigma\neq w$, we have that
$$
L_w\,\psi_{w,u}=\psi_{w,u},\qquad L_w\,\psi_{\sigma,u}=0,
\qquad
\psi_{u,w}\,R_w=\psi_{u,w},\qquad \psi_{u,\sigma}\,R_w=0.
$$
\end{proposition}

We now write $\Lambda=\C[x^{\pm}]^{S_m}$ for the ring of symmetric Laurent polynomials.  Each element
of $\Lambda$ commutes with every $x_j$ and with every $\pi_i$, and hence lies in the center of
$\H^{(m)}$.  Since $\H^{(m)}$ is free of rank $m!$ over $\C[x^{\pm}]$, which is in turn free of rank
$m!$ over $\Lambda$, it is free of rank $(m!)^2$ over $\Lambda$.

\begin{lemma}\label{lemcollapse}
For all $w,u\in S_m$ and $k\in\C[x^{\pm}]$, we have that
$$
\psi_w\,k\,\psi_u=(-1)^{\ell(w_0)}\,\partial_{w_0}\!\bigl(x^{\chv(u)+\cochv(w)}k\bigr)\,\psi_{w,u},
$$
with $\partial_{w_0}\bigl(x^{\chv(u)+\cochv(w)}k\bigr)\in\Lambda$.  Moreover
$\partial_{w_0}\colon\C[x^{\pm}]\to\Lambda$ is surjective, and consequently
$$
\psi_w\,\H^{(m)}\,\psi_u=\Lambda\,\psi_{w,u}.
$$
\end{lemma}

\begin{proof}
Expanding both factors with \eqref{psidef} (the two signs $(-1)^{\ell(w_0)}$ cancelling each other), and using
the operator identity $\partial_{w_0}\,q\,\partial_{w_0}=(\partial_{w_0}q)\,\partial_{w_0}$ with
$q=x^{\chv(u)+\cochv(w)}k$, we get
$$
\psi_w\,k\,\psi_u
=(-1)^{\ell(wu)}x^{\chv(w)}\partial_{w_0}\,x^{\chv(u)+\cochv(w)}k\,\partial_{w_0}\,x^{\cochv(u)}
=(-1)^{\ell(w_0)}c_{w,u}\,\psi_{w,u},
$$
where $c_{w,u}=\partial_{w_0}\bigl(x^{\chv(u)+\cochv(w)}k\bigr)$ is symmetric, hence in $\Lambda$, and
where the last equality uses \eqref{psi2def}.  As for the surjectivity, we have that
$\partial_{w_0}(x^\delta)=1$ by \eqref{piw0}, so that for any $p\in\Lambda$ we get
$\partial_{w_0}(p\,x^\delta)=p\,\partial_{w_0}(x^\delta)=p$.  Finally,
$\psi_w\H^{(m)}=\psi_w\C[x^{\pm}]$ by Lemma~\ref{lemabsorb}, which gives that $\psi_w\H^{(m)}\psi_u$ is the
$\Lambda$-span of the elements $\psi_w\,k\,\psi_u$ with $k\in\C[x^{\pm}]$.  Since
$x^{\chv(u)+\cochv(w)}$ is a unit and $\partial_{w_0}$ is onto $\Lambda$ as we have seen, the last identity follows.
\end{proof}

\begin{proposition}\label{prop2basis}
Every $a\in\H^{(m)}$ has a unique expansion
$$
a=\sum_{u,v}c_{u,v}\,\psi_{u,v},\qquad c_{u,v}\in\Lambda .
$$
\end{proposition}

\begin{proof}
We first prove the spanning.  By Theorems~\ref{thmL} and~\ref{thmR}, we have that
$1=\sum_wL_w=\sum_uR_u$, so that
$$
a=\Bigl(\sum_wL_w\Bigr)a\Bigl(\sum_uR_u\Bigr)=\sum_{w,u}L_w\,a\,R_u .
$$
Using $L_w=\psi_wL_w$ and $R_u=R_u\psi_u$ (Lemma~\ref{lemmaimportant} and Theorem~\ref{thmR}), each
summand satisfies
$$
L_w\,a\,R_u=\psi_w\,(L_w a R_u)\,\psi_u\in\psi_w\,\H^{(m)}\,\psi_u=\Lambda\,\psi_{w,u}
$$
by Lemma~\ref{lemcollapse}.  Hence $a=\sum_{w,u}c_{w,u}\psi_{w,u}$ with $c_{w,u}\in\Lambda$.

For the uniqueness, suppose that $\sum_{u,v}c_{u,v}\psi_{u,v}=0$ with $c_{u,v}\in\Lambda$.  As the
$c_{u,v}$'s are central, multiplying on the left by $L_w$ and on the right by $R_\sigma$, and using
Proposition~\ref{prop2LR}, gives
$$
0=L_w\Bigl(\sum_{u,v}c_{u,v}\psi_{u,v}\Bigr)R_\sigma=c_{w,\sigma}\,\psi_{w,\sigma}.
$$
Since $\Lambda$ is an integral domain and $\psi_{w,\sigma}\neq0$, this forces $c_{w,\sigma}=0$ for all
$w,\sigma$.
\end{proof}

A second $\Lambda$-basis is obtained by conjugating with the two families of idempotents.  It is
this one, rather than $\{\psi_{u,v}\}$ itself, that will produce the expansion of the Schubert
polynomials at the end of the section.
We set
\begin{equation}\label{psiprimedef}
\psi'_{u,v}=R_u\,\psi_{u,v}\,L_v .
\end{equation}

\begin{proposition}\label{prop2basisprime}
Every $a\in\H^{(m)}$ has a unique expansion
$$
a=\sum_{u,v}c_{u,v}\,\psi'_{u,v},\qquad c_{u,v}\in\Lambda .
$$
\end{proposition}

\begin{proof}
The argument is that of Proposition~\ref{prop2basis} with the roles of the two families of
idempotents exchanged at both steps.  For the spanning, one inserts $1=\sum_wR_w$ on the left and
$1=\sum_uL_u$ on the right, rather than the other way around, and $R_w=R_w\psi_w$, $L_u=\psi_uL_u$
give
$$
R_w\,a\,L_u=R_w\,(\psi_w a\psi_u)\,L_u\in R_w\,(\Lambda\,\psi_{w,u})\,L_u=\Lambda\,\psi'_{w,u}
$$
by Lemma~\ref{lemcollapse} and the centrality of $\Lambda$.  For the uniqueness, one multiplies on
the left by $\psi_w$ and on the right by $\psi_\sigma$ instead of by $L_w$ and $R_\sigma$: since
$\psi_wR_u=\delta_{w,u}\psi_w$ and $L_v\psi_\sigma=\delta_{v,\sigma}\psi_\sigma$
(Theorem~\ref{thmR} and Lemma~\ref{lemmaimportant}), and since
$\psi_w\psi_{w,\sigma}\psi_\sigma=\psi_{w,\sigma}$ by Proposition~\ref{prop2product}, only the term
$u=w$ and $v=\sigma$ survives in $\psi_w\bigl(\sum_{u,v}c_{u,v}\psi'_{u,v}\bigr)\psi_\sigma$, leaving
$c_{w,\sigma}\,\psi_{w,\sigma}=0$.
\end{proof}

The expansion in the basis $\{\psi'_{u,v}\}$ behaves particularly well with ordinary polynomials.

\begin{lemma}\label{lem2sympoly}
If $h\in\C[x_1,\dots,x_m]$, then the coefficients $h_{u,v}$ in its expansion
$$
h=\sum_{u,v}h_{u,v}\psi'_{u,v}
$$
lie in $\C[x_1,\dots,x_m]^{S_m}$, that is, they are symmetric
polynomials rather than symmetric Laurent polynomials.
\end{lemma}

\begin{proof}
Extracting the coefficient exactly as in the uniqueness part of Proposition~\ref{prop2basisprime}
gives $\psi_u\,h\,\psi_v=h_{u,v}\,\psi_{u,v}$.  On the other hand, Lemma~\ref{lemcollapse} gives
$\psi_u\,h\,\psi_v=(-1)^{\ell(w_0)}c_{u,v}\,\psi_{u,v}$ with
$c_{u,v}=\partial_{w_0}\bigl(x^{\chv(v)+\cochv(u)}h\bigr)$.  Comparing the two, we get
$h_{u,v}=(-1)^{\ell(w_0)}c_{u,v}$.  When $h$ is a polynomial, $x^{\chv(v)+\cochv(u)}h$ is a polynomial
(the entries of $\cochv(u)$ and $\chv(v)$ being nonnegative), and $\partial_{w_0}$ carries polynomials
to symmetric polynomials.  Hence $h_{u,v}\in\C[x_1,\dots,x_m]^{S_m}$.
\end{proof}

Let $\langle e_1,\dots,e_m\rangle$ be the ideal of $\C[x_1,\dots,x_m]$ generated by the elementary
symmetric polynomials.  By Lemma~\ref{lem2sympoly}, for $h\in\C[x_1,\dots,x_m]$ it makes sense to
reduce the expansion of $h$ in the basis $\{\psi'_{u,v}\}$ modulo this ideal.  We write
$h\equiv k\pmod{\langle e_1,\dots,e_m\rangle}$ when
$h-k=\sum_{u,v}d_{u,v}\psi'_{u,v}$ with all $d_{u,v}\in\langle e_1,\dots,e_m\rangle$.  Since every
symmetric polynomial of positive degree lies in $\langle e_1,\dots,e_m\rangle$, a symmetric
coefficient is congruent to its constant term.  We conclude this section with the expansion of the
Schubert polynomials $\mathfrak{S}_w$.

\begin{proposition}\label{prop2schubert}
For any $w\in S_m$, we have that
$$
\mathfrak{S}_w\equiv\sum_{u,v}d^{\,w}_{u,v}\,\psi'_{u,v}\pmod{\langle e_1,\dots,e_m\rangle},
\qquad
d^{\,w}_{u,v}=(-1)^{\ell(w_0)}\,\partial_{w_0w}\bigl(x^{\chv(v)+\cochv(u)}\bigr)\big|_0,
$$
where $k|_0$ denotes the constant term of a polynomial $k$.
\end{proposition}

\begin{proof}
As in the proof of Lemma~\ref{lem2sympoly}, with $h=\mathfrak{S}_w$, we have that
$\psi_u\,\mathfrak{S}_w\,\psi_v=(-1)^{\ell(w_0)}c_{u,v}\,\psi_{u,v}$ with
$c_{u,v}=\partial_{w_0}\bigl(x^{\chv(v)+\cochv(u)}\mathfrak{S}_w\bigr)$, so that
$d^{\,w}_{u,v}=(-1)^{\ell(w_0)}c_{u,v}|_0$.  To evaluate $c_{u,v}|_0$, we recall the
divided-difference facts
$$
\partial_{w_0}\bigl(\mathfrak{S}_v\mathfrak{S}_w\bigr)\big|_0=\delta_{v,\,w_0w},
\qquad
\partial_v\bigl(\mathfrak{S}_u\bigr)\big|_0=\delta_{u,v},
$$
for which we refer to Macdonald's notes \cite{MacSchub}.
Since the Schubert polynomials form a basis of $\C[x_1,\dots,x_m]$ over
$\C[x_1,\dots,x_m]^{S_m}$ \cite{MacSchub}, writing $h=\sum_u h_u\mathfrak{S}_u$ gives
$$
\partial_{w_0}\bigl(h\,\mathfrak{S}_w\bigr)\big|_0
=\sum_u h_u\,\partial_{w_0}\bigl(\mathfrak{S}_u\mathfrak{S}_w\bigr)\big|_0
=h_{w_0w}\big|_0
=\sum_u h_u\,\partial_{w_0w}\bigl(\mathfrak{S}_u\bigr)\big|_0
=\partial_{w_0w}(h)\big|_0 .
$$
Taking $h=x^{\chv(v)+\cochv(u)}$ yields
$c_{u,v}|_0=\partial_{w_0w}\bigl(x^{\chv(v)+\cochv(u)}\bigr)|_0$, which is the asserted formula.
\end{proof}

\section{A ranked poset on $S_m$}\label{sec:poset}

Before introducing the two Macdonald families, we describe the combinatorial poset that will organize
them.  It is not a new object.  As we explain after Definition~\ref{defposet}, each of its connected
components is, up to reversing the order, the poset of circular permutations of Abram, Chapelier-Laget and Reutenauer \cite{ACR},
which is isomorphic to an interval of the  affine symmetric group
$\widetilde S_m$ for the left weak order.  What is new here is the family $\{f_w\}$ of
Section~\ref{sec:fw} living on it, together with the operators realizing its covers.  We first recall
the order in the form in which we shall use it, and we then record what \cite{ACR} and \cite{GLW} provide.

For $w\in S_m$, let $s_i$ $(1\le i\le m-1)$ be the simple transposition, so that $ws_i$ interchanges
the entries in positions $i$ and $i+1$, and let $s_0$ interchange the entries in positions $1$ and
$m$.  Positions are read cyclically.  We call $1,\dots,m-1$ the finite
positions and $0$ the affine position, the latter referring to the adjacency between the positions
$m$ and $1$.  For $i\in\Z/m$ we call $i$ an ascent of $w$ if $w(i)<w(i+1)$,
a small descent if $w(i)=w(i+1)+1$, and a big descent if $w(i)>w(i+1)+1$, the indices being
taken mod $m$, so that for $i=0$ the three conditions read $w(m)<w(1)$, $w(m)=w(1)+1$ and
$w(m)>w(1)+1$.  We also write $\bar r(w)=[w(m),w(1),\dots,w(m-1)]$ for the cyclic rotation (using  the
one-line notation).

\begin{definition}[\cite{ACR}]\label{defposet}
Let $\preceq$ be the partial order on $S_m$ whose covering relations are
$$
w\ \gtrdot\ ws_i\qquad\text{whenever $i\in\Z/m$ is a big descent of $w$.}
$$
\end{definition}

Thus $w$ lies above the elements that it produces using a big descent, and the covering
moves out of $w$ are indexed by the transpositions $s_0,s_1,\dots,s_{m-1}$.
\begin{figure}[!ht]
\centering
\begin{tikzpicture}[scale=1.05, every node/.style={inner sep=1.5pt}, lab/.style={font=\small}]
  \node (a) at (0,6.4)  {$1234$};
  \node (b) at (0,4.8)  {$4231$};
  \node (c) at (-1.7,3.2) {$4213$};
  \node (d) at (1.7,3.2)  {$2431$};
  \node (e) at (0,1.6)  {$2413$};
  \node (f) at (0,0)    {$2143$};
  \draw (a)--(b) node[midway,right,lab] {$s_0$};
  \draw (b)--(c) node[midway,above left,lab] {$s_3$};
  \draw (b)--(d) node[midway,above right,lab] {$s_1$};
  \draw (c)--(e) node[midway,below left,lab] {$s_1$};
  \draw (d)--(e) node[midway,below right,lab] {$s_3$};
  \draw (e)--(f) node[midway,right,lab] {$s_2$};
  \node[gray,lab] at (-3.4,6.4) {rank $0$};
  \node[gray,lab] at (-3.4,4.8) {rank $1$};
  \node[gray,lab] at (-3.4,3.2) {rank $2$};
  \node[gray,lab] at (-3.4,1.6) {rank $3$};
  \node[gray,lab] at (-3.4,0)   {rank $4$};
\end{tikzpicture}
\caption{The component of $\Id=1234$ in $(S_4,\preceq)$. Its maximal element is $\Id$, of rank $0$.
The rank counts covering steps below $\Id$, and is computed by a layered cyclic
cocharge \cite[Prop.~6.5]{GLW}.}
\label{fig:poset}
\end{figure}
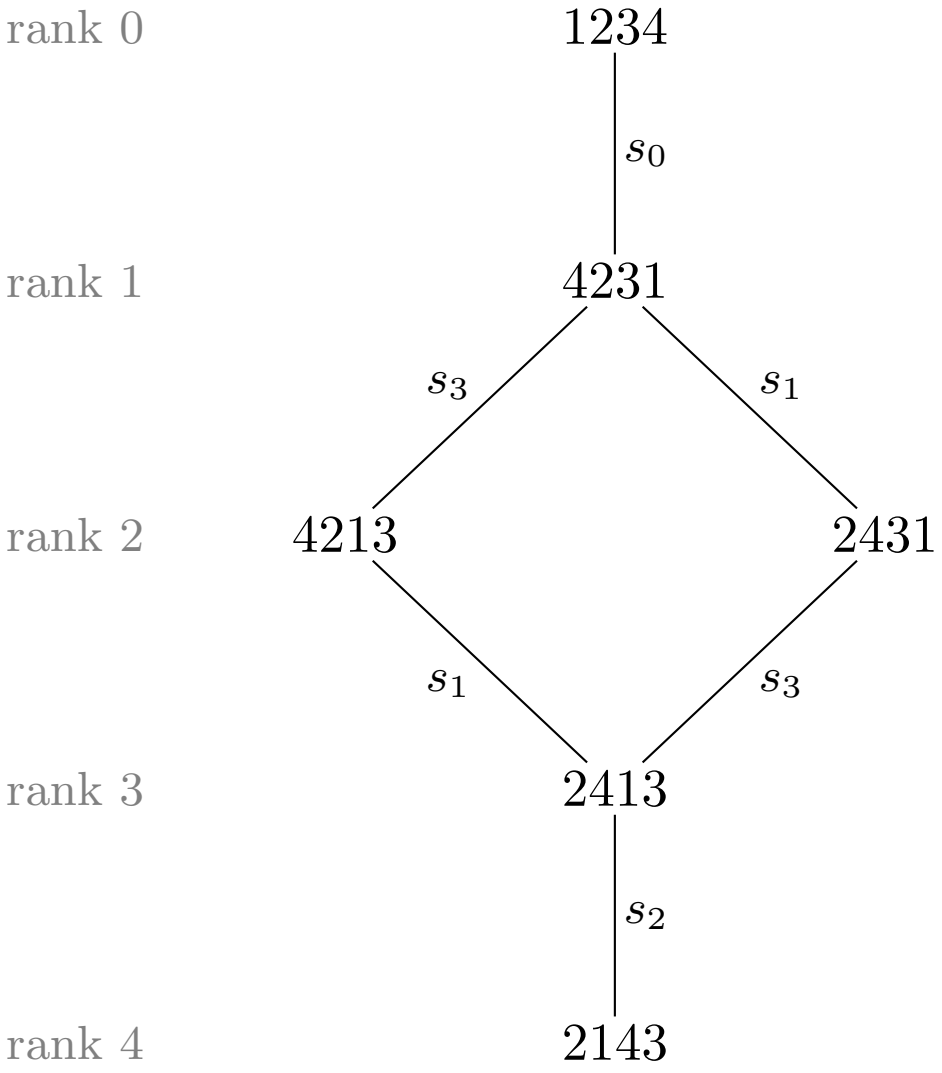

Reading the one-line notation of $w$ cyclically identifies the $(m-1)!$ elements of a connected
component of $(S_m,\preceq)$ with the $(m-1)!$ $m$-cycles of $S_m$, and our big descents, a terminology that we take from \cite{GLW}, are
precisely the large circular descents of \cite{ACR}.
 Through
this identification, our rank corresponds to the length in the affine symmetric group.

We will see in Theorem~\ref{deffw} that the whole poset is realized by
$\pi_0^*,\pi_1^*,\dots,\pi_{m-1}^*$ acting on the family $\{f_w\}$.  The same poset is realized in
the opposite direction by the dual family $\{g_w\}$ of Section~\ref{sec:dual}.

\begin{proposition}\label{propposet}
The poset $(S_m,\preceq)$ is ranked and has exactly $m$ connected components, namely the permutations
whose total charge $\ch(w)=\sum_j\chv(w)_j$ is congruent to a fixed $\kappa\in\{0,1,\dots,m-1\}$
modulo $m$, that is, the residue classes $S_m^{(\kappa)}$ of \cite{GLW}.  Each
component has cardinality $(m-1)!$ and possesses a unique minimal and a unique maximal element.  The
rotation $\bar r$ carries the component of residue $\kappa$ isomorphically onto the component of
residue $\kappa-1$, and $\bar r^{\,m}=\Id$.
\end{proposition}

The proposition is proved in \cite[\S\S5--6]{GLW}. The covers generate a partial order
\cite[Lemma~6.3]{GLW}, its components are the residue classes of the total charge modulo $m$, each with
a unique maximum (a rotation of the identity) and a unique minimum (a rotation of $w_0$)
\cite[Prop.~6.4]{GLW}. Moreover,  these classes have $(m-1)!$ elements \cite[Prop.~5.4]{GLW}, and the rotation
shifts the total charge by one modulo $m$ \cite[Lemma~3.9]{GLW}.  The poset is ranked, with rank
$\binom m3$ at the minimum \cite[Prop.~6.5]{GLW}.  In this article we only need the following
description of the minimal elements.

\begin{lemma}\label{lemmin}
  For $v\in S_m$ the following are equivalent:
  \begin{enumerate}
  \item      $v$ is minimal in $(S_m,\preceq)$;
\item    $v$ has no big descent at
  any position $i\in\Z/m$;
\item   $v=\bar r^{\,k}(w_0)$ for some $0\le k\le m-1$.
\end{enumerate}
  In particular, each of the $m$ components of the poset contains exactly one minimal element.
\end{lemma}

\begin{proof}
By Definition~\ref{defposet}, the covers out of $v$ are indexed by its big descents, so that
(1) and (2) are equivalent.  The equivalence with (3), and the fact that the $m$ rotations of $w_0$ lie
in distinct components, are \cite[Prop.~6.4 and Lemma~3.9]{GLW}.
\end{proof}

The rank of $w$ is given by a layered cyclic cocharge \cite[Prop.~6.5]{GLW}, which coincides
with the signed inversion number of \cite[Eq.~(1)]{ACR}.  We should stress that the rank is not the
total cocharge.

The poset is also connected to the charge-cocharge graph of Section~\ref{sec:LR}.  Consider the arrows $w\to\sigma$ of that graph
for which the entries of $\chv(\sigma)+\cochv(w)$ are, in addition, $m$
consecutive integers, that is, the refined arrows $w\twoheadrightarrow\sigma$ of
\cite[Definition~4.1]{GLW}.  It is shown in \cite[Prop.~6.8]{GLW} that $w\twoheadrightarrow\sigma$
implies $w\preceq_S\sigma$, where $\preceq_S$ is a Bruhat-type refinement of $\preceq$, and that the rank strictly decreases along these arrows.

\section{The rotation operator and the canonical family $f_w$}\label{sec:fw}

We will use the rotation operator $\omega$ acting on $\C[x^{\pm}]$ by
\begin{equation}\label{omegadef}
\omega f(x_1,\dots,x_m)=x_m\,f(x_m,x_1,\dots,x_{m-1}),\qquad
\omega^{-1}f(x_1,\dots,x_m)=x_1^{-1}\,f(x_2,\dots,x_m,x_1).
\end{equation}
It conjugates the Demazure operators cyclically, $\omega\,\pi_{i+1}\,\omega^{-1}=\pi_i$
$(1\le i\le m-2)$, and hence $\omega\,\pi_{i+1}^*\,\omega^{-1}=\pi_i^*$.  We set
$\pi_0=\omega\,\pi_1\,\omega^{-1}$ and $\pi_0^*=\omega\,\pi_1^*\,\omega^{-1}$, so that
$\pi_0^*,\dots,\pi_{m-1}^*$ will realize the covers of Definition~\ref{defposet}.  Throughout,
$\delta=(m-1,\dots,1,0)$ and $\delta^{\,r}=(0,1,\dots,m-1)$.

We will see that the poset introduced in the previous section can be realized by the action of the
operators $\pi_0^*,\pi_1^*,\dots,\pi_{m-1}^*$ on the family
$$\{f_w(x_1,\dots,x_m) := E_{\chv(w)}(x_1,\dots,x_m;1,0) \}_{w \in S_m}$$
of non-symmetric Macdonald polynomials at $q=1$ and $t=0$.  We first fix the conventions and record
the properties of the $E_\mu$'s that will be used, and we then translate them through the charge
statistic.

\subsection*{The convention $e_m=1$}

From here to the end of Section~\ref{sec:dual}, we work modulo the relation
$$
e_m=x_1\cdots x_m=1,
$$
that is, in the quotients $\C[x^\pm]/(e_m-1)$ and $\H^{(m)}/(e_m-1)\H^{(m)}$.  Nothing is lost given that every
occurring object is homogeneous: $f_w$ has degree $\ch(w)$, the operators $\pi_i$ and
$\pi_{w_0}$ preserve degrees, and both $\omega^{-1}$ and the operator $\bom$ of Section~\ref{sec:dual} lower them by one.  By
Lemma~\ref{lemrigid}, each of the identities established below therefore lifts to a unique identity
in $\C[x^{\pm}]$, the power of $e_m$ being read off from the degrees.  Section~\ref{sec:lift} carries
out the lift in the two places where it matters, and recovers there the normalizing exponent
$\rho(w)$ of the dual family.

In practice the convention says that constant vectors may be dropped from exponents,
$$
x^{\mu+c^m}=x^{\mu}\qquad(c\in\Z),
$$
so that $E_\mu=E_{\mu+(1^m)}$ and $f_w$ depends only on $\chv(w)$ modulo constant vectors.  By
Lemma~\ref{lemmacharge}(4) and (5), this also turns the charge and the cocharge of $w_0\sigma$ into
$\chv(w_0\sigma)=-\cochv(\sigma)$ and $\cochv(w_0\sigma)=-\chv(\sigma)$.  Observe finally that
$\omega^m$ is multiplication by $e_m$, so that in the present convention the rotation $\omega$ has
order $m$.

\subsection*{The Hecke operators}

We use the convention in which the parameters $q,t$ of \cite{Mac,Che} are replaced by $q^{-1},t^{-1}$,
so that the $0$-Hecke degeneration sits at $t=0$.  For $1\le i\le m-1$, we put
\begin{equation}\label{Tdef}
T_i \;=\; t+\frac{t\,x_i-x_{i+1}}{x_i-x_{i+1}}\,(\sigma_i-1).
\end{equation}
Using $\sigma_i-1=-(x_i-x_{i+1})\partial_i$ with $\partial_i=(1-\sigma_i)/(x_i-x_{i+1})$, and
$\pi_i=\partial_ix_i$, one has the equivalent form
\begin{equation}\label{Tconv}
T_i=t\,\sigma_i+(1-t)\,(\pi_i-1),
\end{equation}
which interpolates between the symmetric group and the $0$-Hecke algebra.  Indeed,
$T_i|_{t=1}=\sigma_i$ while
\begin{equation}\label{Tzero}
T_i\big|_{t=0}=\pi_i-1=-\pi^*_i .
\end{equation}
The $T_i$'s satisfy the braid relations together with the quadratic relation
\begin{equation}\label{quadratic}
(T_i-t)(T_i+1)=0 ,
\end{equation}
so that they generate a copy of the Hecke algebra $H_m(t)$ acting on $\C[x^{\pm}]$.  Since every
specialization used below is taken at $q=1$, the inversion of $q$ plays no role, and only the
convention for $t$ matters.

\subsection*{The polynomials $E_\mu$}

For a parameter $q$, two rotations occur, and they have to be kept apart.  The degree-raising one is
\begin{equation}\label{omegaq}
\omega_q f(x_1,\dots,x_m)=x_m\,f(q\,x_m,x_1,\dots,x_{m-1}),
\end{equation}
so that $\omega_1=\omega$ is the operator \eqref{omegadef}; it is the Knop-Sahi raising operator of
\eqref{P4}.  The degree-preserving one is
\begin{equation}\label{tauq}
\tau_q f(x_1,\dots,x_m)=f(q\,x_m,x_1,\dots,x_{m-1}),
\end{equation}
so that $\omega_q=x_m\,\tau_q$, and it is the one entering the Cherednik operators.  Let
$Y_1,\dots,Y_m$ be the commuting Cherednik operators \cite{Che,Mac}.  With the $T_i$'s of
\eqref{Tdef} and $\tau_q$ as in \eqref{tauq}, we have
\begin{equation}\label{Ydef}
Y_i=t^{\,i-m}\;T_iT_{i+1}\cdots T_{m-1}\;\tau_q\;T_1^{-1}\cdots T_{i-1}^{-1}
\qquad(1\le i\le m),
\end{equation}
the normalizing power of $t$ being fixed by the requirement that the eigenvalues be the
$\bar y_i(\mu)$ of \eqref{rhodef}.  For $\mu\in\Z^m$, we set
\begin{equation}\label{elldef}
\ell_i(\mu)=\#\{j<i:\ \mu_j\ge\mu_i\}+\#\{j>i:\ \mu_j>\mu_i\},
\end{equation}
that is, $\ell_i(\mu)$ is the number of positions preceding $i$ when $1,\dots,m$ are ranked by
decreasing $\mu$-entry, ties being broken by increasing index.  The map $i\mapsto\ell_i(\mu)$ is thus
a bijection onto $\{0,1,\dots,m-1\}$.

\begin{definition}\label{defE}
For $\mu\in\Z_{\ge0}^m$, the non-symmetric Macdonald polynomial
$E_\mu=E_\mu(x_1,\dots,x_m;q,t)$ is the unique simultaneous eigenfunction of $Y_1,\dots,Y_m$ of the
form $E_\mu=x^\mu+(\text{lower terms})$.  Its spectrum is recorded by the ratios
\begin{equation}\label{rhodef}
\rho_i(\mu)=\frac{\bar y_{i}(\mu)}{\bar y_{i+1}(\mu)}=q^{\,\mu_i-\mu_{i+1}}\,t^{\,b_i(\mu)},
\qquad b_i(\mu)=\ell_{i+1}(\mu)-\ell_i(\mu),
\end{equation}
where $\bar y_i(\mu)=q^{\mu_i} t^{-\ell_i(\mu)}$ denotes the $Y_i$-eigenvalue.
\end{definition}

Observe that $b_i(\mu)\ge1$ if $\mu_i\ge\mu_{i+1}$, while $b_i(\mu)\le-1$ if $\mu_i<\mu_{i+1}$.

\begin{proposition}\label{macdrel}
Let $\mu\in\Z^m_{\geq 0}$, $1\le i\le m-1$, and use $\rho=\rho_i(\mu)$. Then
\begin{align}
& T_iE_\mu=t\,E_\mu   & if~\mu_i=\mu_{i+1}  \label{P1}\\
& T_iE_\mu=\frac{(t-1)\rho}{\rho-1}\,E_\mu+t\,E_{s_i\mu}  & if~\mu_i<\mu_{i+1} \label{P2}\\
& T_iE_\mu=\frac{(t-1)\rho}{\rho-1}\,E_\mu+\frac{(\rho-t)(t\rho-1)}{t\,(\rho-1)^2}\,E_{s_i\mu}  & if~\mu_i>\mu_{i+1}.
\label{P3}
\end{align}
Moreover, with $\Phi\mu=(\mu_2,\dots,\mu_m,\mu_1+1)$, we have that
\begin{equation}\label{P4}
E_{\Phi\mu}=q^{-\mu_1}\,\omega_q\,E_\mu .
\end{equation}
\end{proposition}

The relations \eqref{P2} and \eqref{P3} are the Knop-Sahi intertwiner relations in the present
normalization, while \eqref{P4} is the Knop-Sahi raising operator.  The specialization $t=0$ is known
to be well defined.

\begin{lemma}\label{regular}
  For every $\mu$, the polynomial $E_\mu(x;q,t)$ is well-defined at $t=0$.
\end{lemma}

This is the specialization studied by Ion and by Sanderson \cite{Ion,San}, at which the $E_\mu$'s
become affine Demazure characters, as recalled in the introduction.  Within the family used
below, it also follows by induction, since $\omega_q$ does not depend on $t$ and the coefficient of
$E_{s_i\mu}$ in \eqref{P3} is invertible at $t=0$ whenever $b_i(\mu)\ge2$, which is
Lemma~\ref{large}.  It is also a consequence of the combinatorial formula of Haglund, Haiman and
Loehr, which is recalled in Appendix~\ref{app:hhl} and used there to prove the monomial evaluation of
Proposition~\ref{propdom}.

\subsection*{The charge dictionary}

Recall that $i_k=\sigma^{-1}(k)$ stands for the position of the letter $k$ in $\sigma$.  Hence
$\chv(w)_{i_k}$ corresponds to the charge associated to the letter $k$ in $w$.

\begin{lemma}\label{dict}
Let $w\in S_m$, $\mu=\chv(w)$ and $1\le i\le m-1$. Then
\[
w(i)<w(i+1)\iff \mu_i<\mu_{i+1},\qquad
w(i)=w(i+1)+1\iff \mu_i=\mu_{i+1},\qquad
w(i)>w(i+1)+1\iff \mu_i>\mu_{i+1} .
\]
Moreover, if $i$ is a big descent of $w$ then $\chv(ws_i)=s_i\,\chv(w)$.
\end{lemma}

\begin{proof}
Write $a=w(i)$ and $b=w(i+1)$, so that $\mu_i=\chv(w)_{i}=\chv(w)_{i_a}$ and
$\mu_{i+1}=\chv(w)_{i+1}=\chv(w)_{i_b}$.  As the three alternatives on each side are mutually exclusive
and exhaustive, it suffices to prove the forward implications $(\implies)$.

If $a<b$ then $\chv(w)_{i_b}-\chv(w)_{i_a}=\mu_{i+1}-\mu_i=\#\{a<j\le b:\ i_j> i_{j-1}\}$.  If the
difference were equal to $0$, then the positions of the letters $a,a+1,\dots,b$ in $w$ would be
strictly decreasing, leading to the contradiction $i+1=i_b <i_a=i$.  Hence $\mu_{i+1}>\mu_i$.

If $a=b+1$, then positions $i$ and $i+1$ are occupied by the consecutive letters $a$ and $b$ (with
$a$ the larger of the two letters).  Hence $\mu_i=\chv(w)_{i_a}=\chv(w)_{i_b}=\mu_{i+1}$.

If $a>b+1$, then $\chv(w)_{i_a}-\chv(w)_{i_b}=\mu_i-\mu_{i+1}=\#\{b<j\le a:\ i_j> i_{j-1}\}$.  If the
difference were equal to $0$, then the positions of the letters $b,b+1,\dots,a$ in $w$ would form a
strictly decreasing sequence of length at least 3.  But this is impossible if $b$ is in position
$i+1$ and $a$ is in position $i$.  Hence $\mu_{i+1}<\mu_i$.

For the last assertion, let $a>b+1$ and consider $w'=ws_i$, in which $s_i$ only exchanges the
positions of the letters $a$ and $b$.  Observe that $a$ and $b$ are not consecutive letters, which
implies that changing their order (they are next to each other) will not change the relative order of
the letters $a-1$ and $a+1$ with respect to $a$ (and similarly for the order of the letters $b-1$ and
$b+1$ with respect to $b$).  Therefore the charge associated to each letter $c$ is the same in $w$ and in $w'$, and it is then
immediate that $\chv(ws_i)=s_i\,\chv(w)$.
\end{proof}

\begin{lemma}\label{large}
If $i$ is a big descent of $w$ and $\mu=\chv(w)$, then $b_i(\mu)\ge2$.
\end{lemma}

\begin{proof} Since $w(i) > w(i+1)+1$ ($i$ being a big descent), we have from the previous lemma
  that $\mu_i > \mu_{i+1}$.  This implies from \eqref{elldef} that $j=i$ is a contribution to
  $b_i(\mu)=\ell_{i+1}(\mu)-\ell_{i}(\mu)$.  It thus suffices to find another such contribution.  Let
  $c=w(i)$ and $a=w(i+1)$, and consider the letter $b=a+1$ (it is smaller than $c$ given that $a$ and
  $c$ are not consecutive).  We will now see that $j=i_b$ provides the desired extra contribution.

  The letter $b$ can either occur to the left or to the right of the letters $a$ and $c$ in $w$ (the
  letters $a$ and $c$ being next to each other).  Suppose that it occurs to the left.  In this case,
  $\chv(w)_{i_a}=\chv(w)_{i_b} <\chv(w)_{i_c}$, or, equivalently, $\mu_{i_a}=\mu_{i_b}<\mu_{i_c}$ with
  $i_b <i$.  Hence $j=i_b$ contributes to $b_{i}(\mu)$.  Suppose otherwise that the letter $b$
  occurs to the right of the letters $a$ and $c$ in $w$.  In this case,
  $\chv(w)_{i_a}<\chv(w)_{i_b} \leq \chv(w)_{i_c}$, or, equivalently, $\mu_{i_a}<\mu_{i_b}\leq
  \mu_{i_c}$ with $i_b >i+1$.  We have again that $j=i_b$ contributes to $b_{i}(\mu)$, and the lemma
  follows.
\end{proof}

\begin{lemma}\label{rot}
For every $w\in S_m$, we have that
\[
\chv\bigl(\bar r(w)\bigr)=
\begin{cases}
\Phi^{-1}\chv(w), & w(m)\ne1,\\[2pt]
\Phi^{-1}\chv(w)+(1^m), & w(m)=1,
\end{cases}
\]
where $\Phi^{-1}\nu=(\nu_m-1,\nu_1,\dots,\nu_{m-1})$.
\end{lemma}

Since $\bar r(w)\circ\varrho=w$, this is the formula for $\chv(\bar r(w) \circ\varrho)$, with $\varrho=2\,3\cdots m\,1$, displayed in the
proof of \cite[Lemma~3.9]{GLW}.

\begin{theorem}\label{deffw}
  The polynomials $f_w(x_1,\dots,x_m) = E_{\chv(w)}(x_1,\dots,x_m;1,0)$ satisfy, for
  $i=0,1,\dots,m-1$, the relations
\begin{equation}\label{frec}
\pi_i^*(f_w)=
\begin{cases}
f_w, & \text{if $i$ is an ascent of $w$},\\[1pt]
0, & \text{if $i$ is a small descent of $w$},\\[1pt]
-f_{ws_i}, & \text{if $i$ is a big descent of $w$},
\end{cases}
\end{equation}
and
\begin{equation}\label{fomega}
\omega^{-1}f_w=f_{\bar r(w)} .
\end{equation}
Here the relations \eqref{frec} are read cyclically.  For $i=0$ the cases refer to the cyclic
adjacency between positions $m$ and $1$, so that $0$ is an ascent, a small descent, or a big
descent of $w$ according as $w(m)<w(1)$, $w(m)=w(1)+1$, or $w(m)>w(1)+1$, and $s_0$ denotes the
transposition of the positions $1$ and $m$.
\end{theorem}

\begin{proof}
  Let $\mu=\chv(w)$, and observe that $f_w=E_\mu(x;1,0)$ is well defined by Lemma~\ref{regular}.

\smallskip
\noindent\emph{Case $1\le i\le m-1$.} We specialize Proposition~\ref{macdrel} at $q=1$, $t=0$, with
$\rho=\rho_i(\mu)=q^{\mu_i-\mu_{i+1}}t^{b_i(\mu)}$.

If $i$ is a small descent of $w$, then $\mu_i=\mu_{i+1}$ by Lemma~\ref{dict}, and \eqref{P1}
gives $T_i|_{t=0}f_w=0$, that is, $\pi_i^*(f_w)=0$.

If $i$ is an ascent of $w$, then $\mu_i<\mu_{i+1}$ by Lemma~\ref{dict}, so that $b_i(\mu)\le-1$ and
$\rho=t^{-|b_i(\mu)|}\to\infty$ as $t\to 0$ and $q\to 1$.  Hence $\frac{(t-1)\rho}{\rho-1}\to-1$,
while $t\,E_{s_i\mu}\to0$ by Lemma~\ref{regular}.  So \eqref{P2} gives $T_i|_{t=0}f_w=-f_w$, that is,
$\pi_i^*(f_w)=f_w$.

If $i$ is a big descent of $w$, then $\mu_i>\mu_{i+1}$ and $b:=b_i(\mu)\ge2$ by Lemmas~\ref{dict}
and \ref{large}.  With $a=\mu_i-\mu_{i+1}>0$ we have $\rho=q^{a}t^{b}\to0$, so that
\[
\lim_{t \to 0} \frac{(t-1)\rho}{\rho-1} = 0,
\qquad
\lim_{t \to 0} \frac{(\rho-t)(t\rho-1)}{t(\rho-1)^2}
=\lim_{t \to 0} \frac{(q^{a}t^{\,b-1}-1)(q^{a}t^{\,b+1}-1)}{(q^{a}t^{\,b}-1)^2}
= 1 ,
\]
given that $b\ge2$.  By Lemma~\ref{dict}, we have $s_i\mu=\chv(ws_i)$, so that \eqref{P3} gives
$T_i|_{t=0}f_w=f_{ws_i}$, that is, $\pi_i^*(f_w)=-f_{ws_i}$.

\smallskip
\noindent\emph{The rotation \eqref{fomega}.} At $q=1$ we have $\omega_1=\omega$, so that \eqref{P4}
reads $\omega E_\nu=E_{\Phi\nu}$, that is, $\omega^{-1}E_\mu=E_{\Phi^{-1}\mu}$ for every
$\mu\in\Z^m$.  If $w(m)\ne1$ then $\mu_m\ge1$, $\Phi^{-1}\mu\in \mathbb Z_{\geq 0}^m$, and
Lemma~\ref{rot} gives $\omega^{-1}f_w=E_{\Phi^{-1}\mu}=f_{\bar r(w)}$.  If $w(m)=1$, then
$\Phi^{-1}\mu+(1^m)\in\Z_{\ge0}^m$ and, since $E_\mu=E_{\mu+(1^m)}$ in the present convention,
Lemma~\ref{rot} gives $\omega^{-1}E_\mu=E_{\Phi^{-1}\mu+(1^m)}=f_{\bar r(w)}$ again.

\smallskip
\noindent\emph{The case $i=0$.} By \eqref{fomega} and $\pi_0^*=\omega\pi_1^*\omega^{-1}$, we have
that
$$
\pi_0^*(f_w)=\omega\,\pi_1^*\bigl(f_{\bar r(w)}\bigr).
$$
Now $\bar r(w)(1)=w(m)$ and $\bar r(w)(2)=w(1)$, which implies that $\bar r(w)s_1=\bar r(ws_0)$.  The
position $1$ of $\bar r(w)$ thus carries exactly the affine position of $w$.  Applying the case $i=1$ to
$\bar r(w)$, the polynomial $\pi_1^*\bigl(f_{\bar r(w)}\bigr)$ equals $f_{\bar r(w)}$, $0$ and
$-f_{\bar r(ws_0)}$ according as $w(m)<w(1)$, $w(m)=w(1)+1$ or $w(m)>w(1)+1$.  Applying $\omega$ and
using $\omega f_{\bar r(v)}=f_v$, which is \eqref{fomega}, gives $f_w$, $0$ and $-f_{ws_0}$
respectively.
\end{proof}

\begin{remark}\label{remgenericq}
The specialization $q=1$ plays no role at the finite positions.  Indeed, if we set
$f_w(x;q)=E_{\chv(w)}(x;q,0)$, the three limits computed in the proof of Theorem~\ref{deffw} do not
depend on $q$, so that the relations \eqref{frec} hold verbatim for the polynomials $f_w(x;q)$ when
$1\le i\le m-1$.  Only the rotation acquires a power of $q$.  To be more precise, \eqref{P4} and
$x^{c^m}E_\mu=E_{\mu+c^m}$ give that the relation \eqref{fomega} becomes, in $\C[x^{\pm}]$,
$$
\omega_q^{-1}f_w(x;q)=q^{\,1-\chv(w)_m}\,e_m^{-\epsilon}\,f_{\bar r(w)}(x;q),
$$
where $\epsilon=1$ if $w(m)=1$ and $\epsilon=0$ otherwise.  The relation \eqref{frec} at the affine
position, with $\pi_0^*=\omega_q\,\pi_1^*\,\omega_q^{-1}$ this time, thus also holds up to a power of $q$ and of
$e_m$.
\end{remark}

\begin{proposition}\label{propdom}
  We say that $w$ is of Catalan-type if $\chv(w)_{1} \leq \chv(w)_m$ and if
  $\chv(w)_{i+1} \leq \chv(w)_i+1$ for all $1 \leq i \leq m-1$.  Then, $f_w$ is a monomial if and only if
  $w$ is of Catalan-type, in which case $f_w=x^{\chv(w)}$.
  \end{proposition}

\begin{proof}
Suppose first that $w$ is of Catalan-type.  Then the vector $\mu=\chv(w)$ satisfies $\mu_1\le\mu_m$
and $\mu_{i+1}\le\mu_i+1$ for all $i$, which implies that Proposition~\ref{appdom} of Appendix~\ref{app:hhl}
gives $E_\mu(x;q,0)=x^{\mu}$.  In particular $f_w=E_{\chv(w)}(x;1,0)=x^{\chv(w)}$.

Conversely, suppose that $f_w$ is a monomial, and put $\mu=\chv(w)$.  By Definition~\ref{defE} we have
$f_w=x^{\mu}+(\text{lower terms})$, which gives $f_w=x^{\mu}$.

Let $1\le i\le m-1$, $a=\mu_i$ and $b=\mu_{i+1}$, and write $x^{\mu}=M\,x_i^{a}x_{i+1}^{b}$ with
$M$ a monomial in the variables other than $x_i,x_{i+1}$.  If $a<b$ then
\[
  \partial_i\bigl(x_i^{a}x_{i+1}^{b}\bigr)
  =\frac{x_i^{a}x_{i+1}^{b}-x_i^{b}x_{i+1}^{a}}{x_i-x_{i+1}}
  =-\,x_i^{a}x_{i+1}^{a}\,h_{b-a-1}(x_i,x_{i+1}),
\]
where $h_k$ denotes the complete homogeneous symmetric polynomial, so that
$\pi^*_i=-x_{i+1}\partial_i$ gives
\begin{equation}\label{eqascentmono}
  \pi^*_i\bigl(x^{\mu}\bigr)=M\,x_i^{a}x_{i+1}^{a+1}\,h_{b-a-1}(x_i,x_{i+1}),
\end{equation}
a sum of exactly $b-a$ distinct monomials.

Suppose that $\mu_{i+1}\ge\mu_i+2$ for some $1\le i\le m-1$.  Then $\mu_i<\mu_{i+1}$, which implies that $i$ is
an ascent of $w$ by Lemma~\ref{dict}. Theorem~\ref{deffw} thus gives $\pi^*_i(f_w)=f_w=x^{\mu}$.  But
the right-hand side of \eqref{eqascentmono} has $b-a\ge2$ terms, which is a contradiction.  Hence
$\mu_{i+1}\le\mu_i+1$ for every $1\le i\le m-1$.

It remains to prove that $\mu_1 \leq \mu_m$. Observe that $\omega^{-1}$ takes monomials to monomials, which gives that
$f_{\bar r(w)}=\omega^{-1}f_w$ is a monomial by \eqref{fomega}.  By Lemma~\ref{rot}, the vector
$\chv(\bar r(w))$ equals $\mu'=\Phi^{-1}\mu$ up to a constant vector. Using $\mu_1'=\mu_m-1$  and
$\mu_2'=\mu_1$ in $\mu_{2}'\le\mu_1'+1$ (the inequality that we just proved at $i=1$ in the case of $\mu'$), we get that $\mu_1\le(\mu_m-1)+1=\mu_m$.  Thus $w$ is of Catalan-type.
\end{proof}

The Catalan-type condition is therefore a cyclic one, and it distributes the monomial members of the
family evenly among the components of the poset of Section~\ref{sec:poset}.

\begin{corollary}\label{lemcatrot}
A permutation $w$ is of Catalan-type if and only if $\bar r(w)$ is.
\end{corollary}

\begin{proof}
By \eqref{omegadef}, both $\omega$ and $\omega^{-1}$ take monomials to monomials, and
$f_{\bar r(w)}=\omega^{-1}f_w$ by \eqref{fomega}.  Hence $f_w$ is a monomial if and only if
$f_{\bar r(w)}$ is, and the corollary holds.
\end{proof}

\begin{proposition}\label{propcatcount}
The number of Catalan-type permutations of $S_m$ is $\binom{2m-2}{m-1}$, and each of the $m$
components of $(S_m,\preceq)$ contains exactly $C_{m-1}$ of them, where
\[
  C_{n}=\frac1{n+1}\binom{2n}{n}
\]
is the $n$-th Catalan number.
\end{proposition}

\begin{proof}
By definition, the Catalan-type permutations of $S_m$ are the elements of the set $G_m$ of
\cite[Prop.~3.11]{GLW}, where it is shown that $G_m$ has $\binom{2m-2}{m-1}$ elements, exactly
$C_{m-1}$ of them lying in each residue class of the total charge modulo $m$.  Since these residue
classes are the components of $(S_m,\preceq)$ by Proposition~\ref{propposet}, the proposition
follows.
\end{proof}

\section{The dual family $g_w$ and orthogonality}\label{sec:dual}

Recall that $\partial_i=(x_i-x_{i+1})^{-1}(1-\sigma_i)$, which gives $\pi_i=\partial_ix_i$ and
$\pi_i^*=1-\pi_i=-x_{i+1}\partial_i$.  Throughout this section, a bar will denote the inversion of the
variables
\begin{equation}\label{bardef}
\bar h(x_1,\dots,x_m)=h(x_1^{-1},\dots,x_m^{-1})\qquad (h\in\C[x^{\pm}]),
\end{equation}
which is a ring automorphism of $\C[x^{\pm}]$.  It is the restriction to the commutative
subring $\C[x^{\pm}]\subset\H^{(m)}$ of the anti-automorphism $*$ of Section~\ref{sec:star}.  We write
it with a bar rather than with a star in order to keep it visibly distinct from $*$, the point being
that the bar is applied only to Laurent polynomials and preserves products, whereas $*$ acts on all of
$\H^{(m)}$ and reverses them.  Observe in particular that $\overline{\sigma_i(h)}=\sigma_i(\bar h)$, since
inverting the variables commutes with permuting them.
We also write $\partial_i(h)$,
$\pi_i(h)$ and $\pi_i^*(h)$, with parentheses, for the result of applying an operator to a
polynomial.

With this notation, we put
$$
\Psi(h)=\bar h\,x^{-\delta},\qquad \delta=(m-1,\dots,1,0),
$$
a $\C$-linear bijection of $\C[x^{\pm}]$ onto itself.  It converts the $\pi_i^*$-recursion
\eqref{frec} into a recursion for the Demazure operators, at every position $i\in\Z/m$.

The rotation is transported through $\Psi$ as well.  If one sets
\begin{equation}\label{Omdef}
\bom=x_m^{\,m-2}\,e_m^{-1}\;\omega
\end{equation}
(so that $\bom=x_m^{\,m-2}\omega$ in the present convention, the factor $e_m^{-1}$ being kept in the
definition because it is what makes $\bom$ lower degrees by one), it is then easy to check that
\begin{equation} \label{Omomega}
\bom\bigl(\Psi(h)\bigr)=\Psi\bigl(\omega(h)\bigr).
\end{equation}
In other words, $\bom=\Psi\,\omega\,\Psi^{-1}$.  The following notation will also be used in the
remainder of the article:
$$
\bpi_i=\Psi\,\pi^*_i\,\Psi^{-1}\qquad(i\in\Z/m).
$$

\begin{lemma}\label{lemintertwine}
We have that
$$
\bpi_i=\pi_i\quad(1\le i\le m-1)\qquad\text{and}\qquad \bpi_0=\bom\,\pi_1\,\bom^{-1} .
$$
\end{lemma}

\begin{proof}
Let first $1\le i\le m-1$.  By definition of $\bpi_i$, we have to show that $\pi_i\,\Psi=\Psi\,\pi^*_i$, that is,
that $\pi_i\bigl(\bar h\,x^{-\delta}\bigr)=\overline{\pi_i^*(h)}\,x^{-\delta}$ for all $h\in\C[x^{\pm}]$.  It is easy to see that
$$
\sigma_i\bigl(x^{-\delta}\bigr)=\frac{x_i}{x_{i+1}}\;x^{-\delta}.
$$
We then get, using $\sigma_i(x^{-\delta}\bar h)=\sigma_i(x^{-\delta})\,\sigma_i(\bar h)$, that for
$\bar h \in\C[x^{\pm}]$,
$$
\pi_i\bigl(x^{-\delta} \bar h\bigr)
=\frac{x_i\,x^{-\delta}\bar h-x_{i+1}\,\sigma_i\bigl(x^{-\delta}\bar h\bigr)}{x_i-x_{i+1}}
=x^{-\delta}\,x_i\,\partial_i(\bar h) .
$$
The claim will thus follow if we can show that $\overline{\pi_i^*(h)} = x_i\,\partial_i(\bar h)$,
which we can easily check:
$$
\overline{\pi_i^*(h)} = -\overline{ x_{i+1}\partial_i(h)}=-\frac{1}{x_{i+1}}\left(\frac{\bar h-\sigma_i(\bar h)}{x_i^{-1}-x_{i+1}^{-1}} \right)
=-\frac{x_i\bigl(\bar h-\sigma_i(\bar h)\bigr)}{x_{i+1}-x_i}=x_i \,\partial_i(\bar h).
$$
For the affine position, we use $\pi_0^*=\omega\,\pi_1^*\,\omega^{-1}$ and $\bom=\Psi\,\omega\,\Psi^{-1}$
to get
$$
\bpi_0=\Psi\,\omega\,\pi_1^*\,\omega^{-1}\,\Psi^{-1}
=\bigl(\Psi\,\omega\,\Psi^{-1}\bigr)\bigl(\Psi\,\pi_1^*\,\Psi^{-1}\bigr)\bigl(\Psi\,\omega^{-1}\,\Psi^{-1}\bigr)
=\bom\,\bpi_1\,\bom^{-1}=\bom\,\pi_1\,\bom^{-1}.
$$
\end{proof}

\begin{definition}\label{defg}
For $w\in S_m$, we set
$$
g_w=\Psi(f_{w_0w})=\overline{f_{w_0w}}\;x^{-\delta} .
$$
\end{definition}
For instance, at $m=4$ and in the convention $e_m=1$, reading $f_{2143}=x_3x_4$ off the picture in
the introduction
and complementing $3412=w_0\cdot 2143$, we get
$$
g_{3412}=\overline{f_{2143}}\;x^{-\delta}=x_3^{-1}x_4^{-1}\,x_1^{-3}x_2^{-2}x_3^{-1}
=x_2x_3x_4^2 ,
$$
the last equality being multiplication by $e_m^{3}=1$.  Taking instead $w=w_0$, so that $w_0w=\Id$ and
$f_{\Id}=x^{\delta^{\,r}}$ by Proposition~\ref{propdom}, gives
$g_{w_0}=x^{-\delta^{\,r}}x^{-\delta}=e_m^{-(m-1)}=1$, which is Lemma~\ref{lemeval} below.

The next statement is the exact mirror of Theorem~\ref{deffw}, in which ascents and descents are
interchanged, $\pi_i^*$ is replaced by $\bpi_i$, $\omega^{-1}$ by $\bom^{-1}$, and $\pi^*_0$ by
$\bpi_0$.

\begin{proposition}\label{propgrec}
The polynomials $g_w$ satisfy, for $i=0,1,\dots,m-1$, the relations
\begin{equation}\label{grec}
\bpi_i(g_w)=
\begin{cases}
g_w, & \text{if $i$ is a descent of $w$},\\
0, & \text{if $i$ is a small ascent of $w$},\\
-g_{ws_i}, & \text{if $i$ is a big ascent of $w$},
\end{cases}
\end{equation}
where $\bpi_i=\pi_i$ for $1\le i\le m-1$, and
\begin{equation}\label{gomega}
\bom^{-1}\,g_w=g_{\bar r(w)} .
\end{equation}
\end{proposition}

\begin{proof}
Put $u=w_0w$, so that $u(j)=m+1-w(j)$ for every $j$.  Complementing the values reverses every
comparison, so that for each position $i\in\Z/m$
$$
i\ \text{descent of}\ w\iff i\ \text{ascent of}\ u,\qquad
i\ \text{small ascent of}\ w\iff i\ \text{small descent of}\ u,
$$
and $i$ is a big ascent of $w$ if and only if $i$ is a big descent of $u$.  Moreover
$w_0(ws_i)=us_i$ for every $i\in\Z/m$ (including $i=0$).

By Definition~\ref{defg} and the definition of $\bpi_i$, we have that
$\bpi_i(g_w)=\Psi\bigl(\pi_i^*(f_u)\bigr)$ at every position $i\in\Z/m$, the affine one included.
Applying \eqref{frec} to $u$ at the position $i$, the quantity $\pi_i^*(f_u)$ equals $f_u$, $0$ and
$-f_{us_i}$ in the three cases respectively.  Applying $\Psi$ and using $us_i=w_0(ws_i)$ then gives
$g_w$, $0$ and $-g_{ws_i}$, which is \eqref{grec}.

As for the rotation \eqref{gomega}, we have by \eqref{Omomega}, \eqref{fomega} and
$\bar r(u)=w_0\,\bar r(w)$ that
$$
\bom^{-1}(g_w)=\Psi\bigl(\omega^{-1}(f_u)\bigr)=\Psi\bigl(f_{\bar r(u)}\bigr)=g_{\bar r(w)} .
$$
\end{proof}

The two families are thus mirror images of one another.  The family $\{f_w\}$ descends under
$\pi_i^*$ along the big descents of $w$, while $\{g_w\}$ climbs under $\bpi_i$ along the
big ascents, the poset of Section~\ref{sec:poset} governing both, read through $w\mapsto w_0w$.

We finally set $\langle h,k\rangle=\pi_{w_0}(hk)$.

\begin{lemma}\label{lempair}
For all $h,k\in\C[x^{\pm}]$ and $1\le i\le m-1$, we have that
\begin{gather}
\langle\pi_ih,\,k\rangle=\langle h,\,\pi_ik\rangle=\langle \pi_ih,\,\pi_ik\rangle,\label{prop1}\\[2pt]
\bigl\langle\,\omega^{-1}h,\;\bom^{-1}k\,\bigr\rangle=(-1)^{m-1}\,\langle h,\,k\rangle.\label{prop2}
\end{gather}
Moreover, if $k=\overline{k'}\,x^{-\delta}$ with $k'\in\C[x^{\pm}]$, then
\begin{equation}\label{reduce}
\langle h,k\rangle=\partial_{w_0}\bigl(h\,\overline{k'}\bigr).
\end{equation}
\end{lemma}

\begin{proof}
The identity $\pi_{w_0}\pi_i=\pi_{w_0}$  gives
$\langle\pi_ih,\pi_ik\rangle=\pi_{w_0}\bigl(\pi_i(h\,\pi_ik)\bigr)=\pi_{w_0}\bigl(h\,\pi_ik\bigr)
=\langle h,\pi_ik\rangle$, using that $\pi_i$ is a projection and that
$\pi_ik$ is symmetric in $x_i$ and $x_{i+1}$.  The same computation with the roles of $h$ and $k$ exchanged gives the
first equality, and \eqref{prop1} follows.

For \eqref{prop2}, recall that $\tau_1$ is the rotation \eqref{tauq} at $q=1$, so that
$\tau_1^{-1}(f)=f(x_2,\dots,x_m,x_1)$.  Then $\omega^{-1}(h)=x_1^{-1}\,\tau_1^{-1}(h)$ by
\eqref{omegadef} and $\bom^{-1}(k)=x_1^{1-m}e_m\,\tau_1^{-1}(k)$ by \eqref{Omdef}, so that,
$\tau_1^{-1}$ being a ring homomorphism and $e_m$ being symmetric,
$$
\omega^{-1}(h)\;\bom^{-1}(k)=x_1^{-m}\,\tau_1^{-1}\bigl(e_m\,hk\bigr),\qquad\text{while}\qquad
x^{\delta}x_1^{-m}\,\tau_1^{-1}(f)=\tau_1^{-1}\bigl(e_m^{-1}x^{\delta}f\bigr)
$$
because $\tau_1\bigl(x^{\delta}x_1^{-m}\bigr)=e_m^{-1}x^{\delta}$.  Applying
$\pi_{w_0}=\frac{1}{a_\delta}\,\A\,x^{\delta}$ of \eqref{piw0} at $f=e_m\,hk$, and using
$\A\,\tau_1^{-1}=(-1)^{m-1}\A$ (the permutation $\tau_1^{-1}$ being a cycle of length $m$)
together with the symmetry of $e_m$, the two powers of $e_m$ cancel and \eqref{prop2} follows.

For
\eqref{reduce}, we have $\pi_{w_0}=\partial_{w_0}x^{\delta}$ by \eqref{piw0}, so that
$\pi_{w_0}\bigl(h\overline{k'}\,x^{-\delta}\bigr)
=\partial_{w_0}\bigl(x^{\delta}h\overline{k'}\,x^{-\delta}\bigr)
=\partial_{w_0}(h\overline{k'})$.
\end{proof}

The pairing is in fact adjoint at every position, the affine one included.

\begin{lemma}\label{lemadj}
For all $h,k\in\C[x^{\pm}]$ and every $i\in\Z/m$, we have that
$$
\langle\pi_ih,\;k\rangle=\langle h,\;\bpi_ik\rangle,
$$
where $\pi_i$ is the Demazure operator for $1\le i\le m-1$ and $\pi_0=\omega\pi_1\omega^{-1}$, while
we recall that $\bpi_i=\pi_i$ for $1\le i\le m-1$ and $\bpi_0=\bom\,\pi_1\bom^{-1}$.
\end{lemma}

\begin{proof}
For $1\le i\le m-1$ this is \eqref{prop1}.  For $i=0$, we apply \eqref{prop2} to the pair
$(\pi_0h,k)$, then \eqref{prop1} at the position $1$, and then \eqref{prop2} again to get
\begin{align*}
(-1)^{m-1}\langle\pi_0h,k\rangle&=\bigl\langle\omega^{-1}\pi_0h,\;\bom^{-1}k\bigr\rangle
=\bigl\langle\pi_1\omega^{-1}h,\;\bom^{-1}k\bigr\rangle
=\bigl\langle\omega^{-1}h,\;\pi_1\bom^{-1}k\bigr\rangle\\
&=\bigl\langle\omega^{-1}h,\;\bom^{-1}\bpi_0k\bigr\rangle=(-1)^{m-1}\langle h,\bpi_0k\rangle,
\end{align*}
where we used $\omega^{-1}\pi_0=\pi_1\omega^{-1}$ and $\pi_1\bom^{-1}=\bom^{-1}\bpi_0$.
\end{proof}

Since $\pi_i=1-\pi_i^*$, and since
$\pi_0^*=\omega\pi_1^*\omega^{-1}=\omega(1-\pi_1)\omega^{-1}=1-\pi_0$, the recursion \eqref{frec} of
Theorem~\ref{deffw} may be rewritten with $\pi_i$ instead of $\pi_i^*$.

\begin{lemma}\label{lempiform}
For every $w\in S_m$ and every $i\in\Z/m$, we have that
$$
\pi_i(f_w)=
\begin{cases}
0, & \text{if $i$ is an ascent of $w$},\\
f_w, & \text{if $i$ is a small descent of $w$},\\
f_w+f_{ws_i}, & \text{if $i$ is a big descent of $w$}.
\end{cases}
$$
\end{lemma}

The induction below starts at $w_0$, where both $f_{w_0}$ and $g_{w_0}$ are equal to 1.

\begin{lemma}\label{lemeval}
$f_{w_0}=1$ and $g_{w_0}=1$.
\end{lemma}

\begin{proof}
Since $\chv(w_0)=(0^m)$, we have that $f_{w_0}=E_{(0^m)}(x;1,0)=1$.  The identity is of Catalan-type,
which implies that $f_{\Id}=x^{\chv(\Id)}=x^{\delta^{\,r}}$ by Proposition~\ref{propdom}. Hence,
Definition~\ref{defg} gives
$$
g_{w_0}=\overline{x^{\delta^{\,r}}}\;x^{-\delta}=x^{-\delta^{\,r}-\delta}=e_m^{-(m-1)}=1,
$$
since $\delta+\delta^{\,r}=(m-1)^m$. \qedhere
\end{proof}

Recall from Lemma~\ref{lemmin} that the minimal elements of the poset of Section~\ref{sec:poset}, at
which the induction starts, are exactly the rotations of $w_0$.

Finally, \eqref{prop2} makes the pairing equivariant for the rotation.

\begin{lemma}\label{lemroteq}
For all $w,u\in S_m$, we have that
$$
\bigl\langle f_{\bar r(w)},\,g_{\bar r(u)}\bigr\rangle=(-1)^{m-1}\langle f_w,g_u\rangle .
$$
\end{lemma}

\begin{proof}
Insert $\omega^{-1}f_w=f_{\bar r(w)}$ from \eqref{fomega} and $\bom^{-1}g_u=g_{\bar r(u)}$ from
\eqref{gomega} into \eqref{prop2}.
\end{proof}

\begin{theorem}\label{thmortho}
For all $w,u\in S_m$, $\quad\langle f_w,\,g_u\rangle=(-1)^{\ell(w_0w)}\,\delta_{w,u}.$
\end{theorem}

Write $M_{w,u}=\langle f_w,g_u\rangle$.  Both families are governed by the poset of
Section~\ref{sec:poset}, but in opposite directions.  By \eqref{frec} the family $\{f_w\}$ descends,
each $f_{ws_i}$ being computed from the $f$ of the element $w$ above it, whereas by \eqref{grec} the
family $\{g_w\}$ ascends, each $g_{u s_i}$ being computed from the $g$ of the element $u$ below it.
Since $w_0$ is a minimal element (Lemma~\ref{lemmin}), an induction anchored at $w_0$ must climb, and
it is therefore run on the second index.  For $u\in S_m$, we let
$$
h(u)=\text{the number of covering steps from the minimal element of the component of $u$ up to $u$,}
$$
which is well defined because the poset is ranked with a unique minimum in each component
(Proposition~\ref{propposet}).  Thus $h(u)=0$ exactly for the permutations of Lemma~\ref{lemmin}, and
$h(us_i)=h(u)-1$ whenever $i$ is a big descent of $u$.  We will prove by induction on $h(u)$ the claim
$$
\mathcal C(u):\qquad M_{w,u}=(-1)^{\ell(w_0w)}\,\delta_{w,u}\quad\text{for all }w\in S_m.
$$

\begin{proof}[Proof of Theorem~\ref{thmortho}]
We start with the base case $h(u)=0$.  Let first $u=w_0$.  By Lemma~\ref{lemeval}, $M_{w,w_0}=\langle f_w,1\rangle=\pi_{w_0}(f_w)$.  If
$w=w_0$ then $f_{w_0}=1$ and $M_{w_0,w_0}=\pi_{w_0}(1)=1=(-1)^{\ell(w_0w_0)}$.  If $w\ne w_0$ then
$w$ is not strictly decreasing, which implies that it has an ascent at a finite position, that is, there is an $i$ with
$1\le i\le m-1$ such that $w(i)<w(i+1)$.  Thus, $\pi_i(f_w)=0$ by Lemma~\ref{lempiform}.  That position
$i$ is a small descent, hence a descent, of $w_0$, which means that
$\bpi_i(g_{w_0})=g_{w_0}$ by \eqref{grec}.  Lemma~\ref{lemadj} then gives
$$
M_{w,w_0}=\bigl\langle f_w,\;\bpi_i(g_{w_0})\bigr\rangle=\bigl\langle \pi_i(f_w),\;g_{w_0}\bigr\rangle=0 ,
$$
from which we conclude that $\mathcal C(w_0)$ holds.

Let now $\bar r^{\,k}(w_0)$ be an arbitrary minimal element (Lemma~\ref{lemmin}).  Applying
Lemma~\ref{lemroteq} gives, for every $w\in S_m$,
$$
M_{\bar r^{\,k}(w),\, \bar r^{\,k}(w_0)}=(-1)^{k(m-1)}M_{w,w_0} = (-1)^{k(m-1)} \delta_{w,w_0}.
$$
We thus have that $M_{\bar r^{\,k}(w),\, \bar r^{\,k}(w_0)}=0$ if $w \neq w_0$, while
$M_{\bar r^{\,k}(w_0),\, \bar r^{\,k}(w_0)}=(-1)^{k(m-1)}$.  It thus only remains to show that
$(-1)^{k(m-1)}=(-1)^{\ell(w_0 \bar r^{\,k}(w_0))}$.  We have
$\ell(\bar r(v))\equiv\ell(v)+(m-1) \mod 2$.  Therefore
$(-1)^{\ell(w_0 \bar r^{\,k}(w_0))} = (-1)^{\ell(w_0) +\ell(w_0) +k(m-1)}=(-1)^{k(m-1)}$, as claimed.
Hence $\mathcal C( \bar r^{\,k}(w_0) )$ holds.

We now prove the inductive step.
Let $v\in S_m$ with $h(v)=h\ge1$ and assume $\mathcal C(u')$ for every $u'$ with $h(u')<h$.  Since $v$
is not minimal, Lemma~\ref{lemmin} provides a position $i\in\Z/m$ which is a big descent of $v$.  Put
$u'=vs_i$, which gives $v\gtrdot u'$ and $h(u')=h-1$. Thus, $i$ is a big ascent of $u'$, and we get
that $\bpi_i(g_{u'})=-g_v$ by \eqref{grec}.  Lemma~\ref{lemadj} then gives, for every
$w\in S_m$,
\begin{equation}\label{stepid}
M_{w,v}=-\bigl\langle f_w,\;\bpi_i(g_{u'})\bigr\rangle
=-\bigl\langle \pi_i(f_w),\;g_{u'}\bigr\rangle .
\end{equation}
The right-hand side is known by the induction hypothesis.  We
evaluate it according to the type of the position $i$ for $w$ (Lemma~\ref{lempiform}), bearing in mind
that $i$ is a big descent of $v$ and a big ascent of $u'$.

\smallskip
\noindent\emph{(a) $i$ is an ascent of $w$.} Then $\pi_i(f_w)=0$ and \eqref{stepid} gives
$M_{w,v}=0$, which is the required value since $w\ne v$, the position $i$ being a descent of $v$.

\smallskip
\noindent\emph{(b) $i$ is a small descent of $w$.} Then $\pi_i(f_w)=f_w$ and, by the induction
hypothesis, $M_{w,v}=-M_{w,u'}=-(-1)^{\ell(w_0w)}\delta_{w,u'}$.  Here $w\ne u'$, since $i$ is an
ascent of $u'$ and a descent of $w$, which gives  $M_{w,v}=0$.  This is again the required value since
$w\ne v$, the position $i$ being a big descent of $v$ and a small descent of $w$.

\smallskip
\noindent\emph{(c) $i$ is a big descent of $w$.} Then $\pi_i(f_w)=f_w+f_{ws_i}$, and
\eqref{stepid} together with the induction hypothesis gives
$$
M_{w,v}=-\Bigl[(-1)^{\ell(w_0w)}\delta_{w,u'}+(-1)^{\ell(w_0ws_i)}\delta_{ws_i,u'}\Bigr].
$$
Again $w\ne u'$, from which we get that the first term drops.  The second is nonzero exactly when $ws_i=u'$, that
is, when $w=u's_i=v$.  Hence $M_{w,v}=0$ for every $w\ne v$ in this case as well, while
$$
M_{v,v}=-(-1)^{\ell(w_0vs_i)} = (-1)^{\ell(w_0v)}.
$$
This completes the proof.
\end{proof}
\section{Matrix units from the two Macdonald families, and a Cauchy identity}\label{sec:lift}

This section contains the main results on the two Macdonald families.  We first undo the convention
$e_m=1$ of Section~\ref{sec:fw}.  By
Lemma~\ref{lemrigid}, each identity established above lifts to a unique identity in $\C[x^{\pm}]$, the
power of $e_m$ being determined by the degrees.  We first record the degrees, and we then carry out
the lift for the pairing.  The normalizing exponent of the dual family appears in the process.

Every $E_\mu$ is homogeneous of degree $|\mu|$, so that
$$
\deg f_w=\ch(w),\qquad \deg\bigl(\overline{f_{w_0w}}\,x^{-\delta}\bigr)=-\ch(w_0w)-|\delta| ,
$$
the bar reversing degrees.  Moreover $\pi_i$ and $\pi_{w_0}=\partial_{w_0}x^{\delta}$ preserve
degrees, and both $\omega^{-1}$ and $\bom$ lower them by one.  We set
$$
\rho(w)=\max\{\cochv(w)_i\mid i=1,\dots,m\} .
$$

\begin{lemma}\label{lemrho}
For every $w\in S_m$ one has $\rho(w)=\cochv(w)_{\,i_m}=\max\{\chv(w_0w)_i\mid i=1,\dots,m\}$, where
$i_m$ is the position of the letter $m$ in $w$, and
$$
\chv(w_0w)=\rho(w)^m-\cochv(w),\qquad \ch(w_0w)=m\,\rho(w)-\coch(w) .
$$
Equivalently, $\rho(w)$ is the number of $k\in\{2,\dots,m\}$ such that $k$ lies to the left of $k-1$
in $w$, that is, the number of descents of $w^{-1}$.
\end{lemma}

\begin{proof}
By Definition~\ref{defcharge}, the sequence $k\mapsto\cochv(w)_{\,i_k}$ starts at $0$, is
non-decreasing, and increases by one exactly when $i_k<i_{k-1}$.  Its maximum is therefore its last
value $\cochv(w)_{\,i_m}$, and it counts the $k$'s with $i_k<i_{k-1}$, that is, the descents of
$w^{-1}$.  Lemma~\ref{lemmacharge}(5) reads $\chv(w_0w)=(m-1-d)^m-\cochv(w)$ with
$d=\chv(w)_{\,i_m}$, and Lemma~\ref{lemmacharge}(1) at the position $i_m$ gives
$d+\cochv(w)_{\,i_m}=w(i_m)-1=m-1$, so that $m-1-d=\cochv(w)_{\,i_m}=\rho(w)$,
which implies the first identity.
Summing the entries gives the second
identity.
\end{proof}

\begin{theorem}\label{thmlift}
Regard $f_w$ and $g_w=\overline{f_{w_0w}}\,x^{-\delta}$ as elements of $\C[x^{\pm}]$.  Then, in
$\C[x^{\pm}]$,
$$
\langle f_w,\,g_u\rangle=(-1)^{\ell(w_0w)}\,e_m^{-\rho(w)}\,\delta_{w,u}\qquad(w,u\in S_m),
$$
and consequently the renormalized family
$$
\widehat g_w=e_m^{\rho(w)}\,g_w=(x_1\cdots x_m)^{\rho(w)}\,\overline{f_{w_0w}}\;x^{-\delta}
$$
satisfies $\langle f_w,\widehat g_u\rangle=(-1)^{\ell(w_0w)}\delta_{w,u}$.
\end{theorem}

\begin{proof}
By Theorem~\ref{thmortho}, the image of $\langle f_w,g_u\rangle=\pi_{w_0}(f_wg_u)$ in
$\C[x^{\pm}]/(e_m-1)$ is $(-1)^{\ell(w_0w)}\delta_{w,u}$.  Since $\langle f_w,g_u\rangle$ is homogeneous,
it thus vanishes when $w\neq u$ by Lemma~\ref{lemrigid}.  Moreover, we have that
$\langle f_w,g_w\rangle=\pi_{w_0}(f_wg_w)$ is homogeneous of degree
$$
\ch(w)-\ch(w_0w)-|\delta| ,
$$
since $\pi_{w_0}$ preserves degrees.  By Lemma~\ref{lemrho} and Lemma~\ref{lemmacharge}(1), we have
that
$$
\ch(w)-\ch(w_0w)-|\delta|=\ch(w)-\bigl(m\rho(w)-\coch(w)\bigr)-|\delta|=-m\,\rho(w),
$$
because $\ch(w)+\coch(w)=|\delta|$.  By Lemma~\ref{lemrigid} again, this implies that
$\langle f_w,\,g_u\rangle=(-1)^{\ell(w_0w)}\,e_m^{-\rho(w)}\,\delta_{w,u}$, as wanted.
\end{proof}

\subsection*{The dual family}

The dual family admits a second description, in which the inversion of the variables of
Definition~\ref{defg} is replaced by their reversal.  We write
$$
h^{\,r}(x_1,\dots,x_m)=h(x_m,\dots,x_1)\qquad\bigl(h\in\C[x^{\pm}]\bigr)
$$
for the reversal of the variables, an algebra automorphism of $\C[x^{\pm}]$ of order two, which
commutes with the bar of \eqref{bardef}.  It is the action of $w_0$ on $\C[x^{\pm}]$, and on
monomials it is the reversal of the exponent vector, $\bigl(x^{\mu}\bigr)^{r}=x^{\mu^{r}}$, which is
why we write it with the same superscript.  Inverting the variables and reversing them at the same
time permutes the family $\{f_w\}$ among itself.  This is a property of the non-symmetric Macdonald polynomials, valid for all $q$ and $t$,
and not of the specialization $q=1$, $t=0$: it is \cite[Lemma 4.3]{Mar}, which in the conventions of
the present article reads
\begin{equation}\label{marshall}
E_\mu\bigl(x^{-1};q,t\bigr)=E_{-\mu^{r}}\bigl(x^{r};q,t\bigr)\qquad(\mu\in\Z^m),
\end{equation}
the polynomials being extended to Laurent indices by $x^{c}E_\mu=E_{\mu+c^m}$
\cite[Lemma 4.1]{Mar}, where $c^m$ is the constant vector.  We first translate \eqref{marshall}
through the charge dictionary, and we then read off the dual family.

\begin{lemma}\label{lemsymf}
Write $c(v)=\max_i\chv(v)_i$.  Then, for every $v\in S_m$,
\begin{equation}\label{fsymmetry}
c(v)=\rho(vw_0),\qquad \chv(w_0vw_0)=c(v)^m-\chv(v)^{r},\qquad
\overline{f_v^{\,r}}=e_m^{-\rho(vw_0)}\,f_{w_0vw_0} ,
\end{equation}
that is, the substitution $x_j\mapsto x_{m+1-j}^{-1}$ permutes the family $\{f_w\}$ among itself
according to the diagram involution $v\mapsto w_0vw_0$, up to a power of $e_m$.
\end{lemma}

\begin{proof}
Lemma~\ref{lemmacharge}(3) applied to $v$ gives
$$
\cochv(vw_0)=\chv(v)^{\,r},
$$
which implies that the cocharge vector of $vw_0$ has the same entries as the charge vector of $v$, read in the
opposite order.  Taking maxima on both sides, and recalling that $\rho$ is by definition the largest
entry of a cocharge vector, we obtain $\rho(vw_0)=\max_i\chv(v)_i=c(v)$, which is the first identity
of \eqref{fsymmetry}.

The second identity is Lemma~\ref{lemrho} read at $vw_0$ instead of $v$:
$$
\chv(w_0vw_0)=\rho(vw_0)^m-\cochv(vw_0)=c(v)^m-\chv(v)^{\,r},
$$
by the two facts just established.

For the last identity, put $\mu=\chv(v)$ in \eqref{marshall} at $q=1$, $t=0$ and substitute
$x\mapsto x^{r}$.  Since $\bigl(x^{r}\bigr)^{-1}=\bigl(x^{-1}\bigr)^{r}$, the left-hand side becomes
$\overline{f_v^{\,r}}$, while the right-hand side becomes
$E_{-\mu^{r}}=e_m^{-c(v)}E_{c(v)^m-\mu^{r}}=e_m^{-c(v)}f_{w_0vw_0}$, by the extension to Laurent
indices and by the second identity just proved.
\end{proof}

\begin{theorem}\label{thmreversed}
In $\C[x^{\pm}]$ we have that
$$
\widehat g_w=f_{ww_0}^{\,r}\,x^{-\delta}\qquad(w\in S_m).
$$
\end{theorem}

\begin{proof}
Applying the reversal to \eqref{fsymmetry} and using $\bigl(h^{\,r}\bigr)^{r}=h$ together with the
symmetry of $e_m$, we get $\overline{f_v}=e_m^{-\rho(vw_0)}f_{w_0vw_0}^{\,r}$.  Taking $v=w_0w$, so that
$w_0vw_0=ww_0$, this reads
$$
\overline{f_{w_0w}}=e_m^{-\rho(w_0ww_0)}\,f_{ww_0}^{\,r}
=e_m^{-\rho(w)}\,f_{ww_0}^{\,r},
$$
the exponent being $\rho(w)$ because $\rho(w_0ww_0)=c(w_0w)=\max_i\chv(w_0w)_i=\rho(w)$ by
Lemma~\ref{lemsymf} and Lemma~\ref{lemrho}.  Substituting into
$\widehat g_w=e_m^{\rho(w)}\,\overline{f_{w_0w}}\,x^{-\delta}$ of Theorem~\ref{thmlift}, the two
powers of $e_m$ cancel and the theorem follows.
\end{proof}

\begin{corollary}\label{cororthrev}
For all $w,u\in S_m$, we have that
$$
\partial_{w_0}\bigl(f_w\,f_u^{\,r}\bigr)=(-1)^{\ell(w_0w)}\,\delta_{u,\,ww_0} .
$$
\end{corollary}

\begin{proof}
By \eqref{reduce}, $\partial_{w_0}\bigl(f_wf_u^{\,r}\bigr)=\pi_{w_0}\bigl(f_w\,f_u^{\,r}x^{-\delta}\bigr)
=\bigl\langle f_w,\,f_u^{\,r}x^{-\delta}\bigr\rangle$, and $f_u^{\,r}x^{-\delta}=\widehat g_{uw_0}$ by
Theorem~\ref{thmreversed}.
Applying Theorem~\ref{thmlift}, the pairing is $(-1)^{\ell(w_0w)}\delta_{w,uw_0}$, and $w=uw_0$ is equivalent to
$u=ww_0$.
\end{proof}

\begin{definition}\label{deffvee}
For $w\in S_m$ we set
$$
f^\vee_w=f^{\,r}_{ww_0}=f_{ww_0}(x_m,\dots,x_1),
$$
so that Theorem~\ref{thmreversed} reads $\widehat g_w=f^\vee_w\,x^{-\delta}$.
\end{definition}

From now on we regard $\widehat g_w=f^\vee_w\,x^{-\delta}$ as the definition of the dual family.  Since
$\pi_{w_0}\,x^{-\delta}=\partial_{w_0}$, Corollary~\ref{cororthrev} becomes
\begin{equation}\label{orthvee}
\partial_{w_0}\bigl(f_w\,f^\vee_u\bigr)=(-1)^{\ell(w_0w)}\,\delta_{w,u}\qquad(w,u\in S_m),
\end{equation}
that is, $\{f^\vee_w\}$ is, up to sign, the basis dual to $\{f_w\}$ for the form
$(h,k)\mapsto\partial_{w_0}(hk)$, exactly as $\{\mathfrak S_{w_0w}\}$ is dual to $\{\mathfrak S_w\}$
with respect to the same form (Remark~\ref{remnilhecke}).

\subsection*{Matrix units}

The renormalized family of Theorem~\ref{thmlift} turns the pairing into a set of matrix units.  We
first record one more property of $\rho$.

\begin{lemma}\label{lemrhocompl}
For all $w\in S_m$ and every finite position $i$ which is a big ascent of $w$, we have that
$$
\rho(ws_i)=\rho(w),\qquad\text{and}\qquad \rho(w)+\rho(w_0w)=m-1 .
$$
\end{lemma}

\begin{proof}
If $i$ is a big ascent of $w$ then $i$ is a big descent of $u=w_0w$, which gives
$\chv(us_i)=s_i\chv(u)$ by Lemma~\ref{dict}.  Permuting the entries does not change their maximum. Therefore,
 $\rho(ws_i)=\max_j\chv(us_i)_j=\max_j\chv(u)_j=\rho(w)$ by Lemma~\ref{lemrho}.  For the second
identity, recall from Lemma~\ref{lemrho} that $\rho(v)$ is the number of descents of $v^{-1}$.  Now
$(w_0w)^{-1}=w^{-1}w_0$ is obtained from $w^{-1}$ by reversing its one-line notation, and reversal
complements the descent set.  Hence $\rho(w_0w)=m-1-\rho(w)$.
\end{proof}

\begin{definition}\label{defmatrixunits}
For $u,v\in S_m$, we set
$$
G_{u,v}=(-1)^{\ell(w_0v)}\;f_u\,\partial_{w_0}\,f^\vee_v\ \in\ \H^{(m)},
$$
which is the operator $h\mapsto(-1)^{\ell(w_0v)}\,\partial_{w_0}\bigl(f^\vee_v\,h\bigr)\,f_u$.  We use
$G_w=G_{w,w}$ for the diagonal elements.
\end{definition}

Since $\partial_{w_0}\,f^\vee_v=\pi_{w_0}\,\widehat g_v$, we also have that
$G_{u,v}=(-1)^{\ell(w_0v)}f_u\,\pi_{w_0}\,\widehat g_v$, which is, up to the normalization, the element
$f_u\,\pi_{w_0}\,g_{v}$ built from the two families of Section~\ref{sec:dual}.  In the form of
Definition~\ref{defmatrixunits}, however, a single family occurs, on the left directly and
on the right through the involution $f\mapsto f^\vee$, and the analogy with the nilHecke units
$\mathfrak S_u\,\partial_{w_0}\,\mathfrak S_{w_0v}$ of Remark~\ref{remnilhecke} becomes more apparent.

\begin{proposition}\label{propmatrixunits}
The elements $G_{u,v}$ are matrix units: for all $u,v,w,\sigma\in S_m$,
$$
G_{u,v}\,G_{w,\sigma}=\delta_{v,w}\,G_{u,\sigma},\qquad G_{u,v}\ne0 .
$$
Consequently the diagonal elements $G_w=G_{w,w}$ form a complete set of orthogonal idempotents,
$$
G_w\,G_w=G_w,\qquad G_w\,G_v=0\ \ (w\ne v),\qquad \sum_{w\in S_m}G_w=1 .
$$
Moreover $\{G_{u,v}\}_{u,v\in S_m}$ is a $\Lambda$-basis of $\H^{(m)}$. Hence,
$$
\H^{(m)}\;\cong\;\mathrm{Mat}_{m!}(\Lambda)
$$
as $\Lambda$-algebras, the isomorphism sending $G_{u,v}$ to the elementary matrix
$\mathcal E_{u,v}$.
\end{proposition}

\begin{proof}
For $h\in\C[x^{\pm}]$ the scalar $\partial_{w_0}\bigl(f^\vee_\sigma\,h\bigr)$ lies in $\Lambda$, and hence is central. Thus,
$$
G_{u,v}G_{w,\sigma}(h)=(-1)^{\ell(w_0\sigma)}\,\partial_{w_0}\bigl(f^\vee_\sigma\,h\bigr)\;G_{u,v}\bigl(f_w\bigr)
=(-1)^{\ell(w_0\sigma)+\ell(w_0v)}\,\partial_{w_0}\bigl(f^\vee_\sigma\,h\bigr)\,\partial_{w_0}\bigl(f^\vee_v\,f_w\bigr)\;f_u .
$$
By \eqref{orthvee}, $\partial_{w_0}\bigl(f_w\,f^\vee_v\bigr)=(-1)^{\ell(w_0v)}\delta_{v,w}$. Therefore,
$$
G_{u,v}G_{w,\sigma}(h)=(-1)^{\ell(w_0\sigma)}\,\partial_{w_0}\bigl(f^\vee_\sigma\,h\bigr)\ f_u \; \delta_{v,w}= \delta_{v,w} G_{u,\sigma}(h).
$$
That $G_{u,v}\ne0$ follows
from $G_{u,v}(f_v)=f_u\ne0$.  The relations for the diagonal elements are the special cases
$v=u$ and $\sigma=w$.

For the completeness relation, both $\sum_wG_w$ and $1$ are $\Lambda$-linear operators on
$\C[x^{\pm}]$, and by \eqref{orthvee} they agree on each $f_v$:
$$
\Bigl(\sum_wG_w\Bigr)(f_v)=\sum_w(-1)^{\ell(w_0w)}\,\partial_{w_0}\bigl(f^\vee_w\,f_v\bigr)\,f_w
=f_v .
$$
We now pass to the fraction field $F$ of $\Lambda$ to conclude that $\sum_wG_w=1$.
Let $V=\C[x^{\pm}]\otimes_\Lambda F$, which is an $F$-vector space of dimension $m!$.  The $f_w$'s are
$F$-independent in $V$, since multiplying $\sum_wc_wf_w=0$ by $f^\vee_u$ and applying $\partial_{w_0}$
gives $c_u=0$ by \eqref{orthvee}. Since the family $\{f_w\}$ has cardinality $m!$, it forms an $F$-basis of $V$.  Hence
$\sum_wG_w$ and $1$ agree on $V$, and therefore on $\C[x^{\pm}]$, which embeds in $V$ because it is
free over $\Lambda$.  The action of $\H^{(m)}$ on $\C[x^{\pm}]$ being faithful, we get
$\sum_wG_w=1$.

It remains to see that $\{G_{u,v}\}$ is a $\Lambda$-basis.  Suppose that
$\sum_{u,v}c_{u,v}G_{u,v}=0$ with $c_{u,v}\in\Lambda$.  The $c_{u,v}$'s being central, multiplying
on the left by $G_{w,u}$ and on the right by $G_{v,\sigma}$ leads to $c_{u,v}G_{w,\sigma}=0$.
Using
$G_{w,\sigma}\ne0$, we conclude that $c_{u,v}=0$.  This proves the independence of the set $\{G_{u,v}\}$.

Let $a\in\H^{(m)}$.  By the completeness
relation, $a=\sum_{u,v}G_u\,a\,G_v$, and each summand is
$$
G_u\,a\,G_v=\pm\,f_u\;\partial_{w_0}\bigl(f^\vee_u\,a\,f_v\bigr)\partial_{w_0}\;f^\vee_v .
$$
Now, $\partial_{w_0}\H^{(m)}=\partial_{w_0}\C[x^{\pm}]$ by Lemma~\ref{lemabsorb}, given that
$\partial_{w_0}=\pi_{w_0}\,x^{-\delta}$. Hence,
$\partial_{w_0}\bigl(f^\vee_u\,a\,f_v\bigr)=\partial_{w_0}k$ for some $k\in\C[x^{\pm}]$, and
$\partial_{w_0}k\,\partial_{w_0}=\partial_{w_0}(k)\,\partial_{w_0}$ with $\partial_{w_0}(k)$  in $\Lambda$.
Thus $G_u\,a\,G_v\in\Lambda\,G_{u,v}$, which implies that  $a\in\sum_{u,v}\Lambda\,G_{u,v}$. Having now shown that the $G_{u,v}$'s span $\H^{(m)}$ over $\Lambda$, we conclude that they form a $\Lambda$-basis.

Finally, a free $\Lambda$-algebra
with a basis of matrix units summing to $1$ is a matrix algebra over $\Lambda$.
\end{proof}

\begin{corollary}\label{lembases}
The families $\{f_w\}_{w\in S_m}$ and $\{f^\vee_w\}_{w\in S_m}$ are $\Lambda$-bases of
$\C[x^{\pm}]$, and the form $(h,k)\mapsto\partial_{w_0}(hk)$ is perfect, that is, every $h\in\C[x^{\pm}]$
satisfies
$$
h=\sum_{w\in S_m}(-1)^{\ell(w_0w)}\,\partial_{w_0}\bigl(f_w\,h\bigr)\;f^\vee_w
=\sum_{w\in S_m}(-1)^{\ell(w_0w)}\,\partial_{w_0}\bigl(f^\vee_w\,h\bigr)\;f_w .
$$
Equivalently, the families $\{f_w\}_{w\in S_m}$ and $\{\widehat g_w\}_{w\in S_m}$ are dual $\Lambda$-bases
of $\C[x^{\pm}]$ for the pairing $\langle\,,\rangle$, which is thus also perfect.
\end{corollary}

\begin{proof}
The second expansion follows from $h=\bigl(\sum_wG_w\bigr)(h)$ and Definition~\ref{defmatrixunits}. The first expansion follows in the same way from the elements $\pm\,f^\vee_u\,\partial_{w_0}\,f_v$, which are also matrix units given that the form is symmetric.
In particular, both families span $\C[x^{\pm}]$.  Given that they are independent by \eqref{orthvee}, they are $\Lambda$-bases.  Finally, the last statement is equivalent to the first one since
$\langle h,k\rangle=\partial_{w_0}\bigl(h\,x^{\delta}k\bigr)$, where $x^\delta$ is a unit, and since
$\widehat g_w=f^\vee_w\,x^{-\delta}$.
\end{proof}

\begin{remark}\label{remnilhecke}
Idempotents of this form are familiar in the nil-Hecke world, and the analogy is close enough to be
worth spelling out.  The nilHecke algebra is generated by the multiplications $x_i$ and the divided
differences $\partial_i$, with $\partial_i^2=0$, and was studied as a ring by Kostant and Kumar
\cite{KK1,KK2}.  In that algebra, the Schubert polynomials give two dual bases of
$\C[x_1,\dots,x_m]$ over the symmetric polynomials for the form $(h,k)\mapsto\partial_{w_0}(hk)$,
namely $\{\mathfrak S_u\}$ and $\{\mathfrak S_{w_0u}\}$.  The elements
$\mathfrak S_u\,\partial_{w_0}\,\mathfrak S_{w_0v}$ are then matrix units, and they identify the
nilHecke algebra with
$\operatorname{End}_\Lambda\bigl(\C[x_1,\dots,x_m]\bigr)\cong\mathrm{Mat}_{m!}(\Lambda)$.   See \cite[\S3 and \S9]{Lauda}, where the matrix description is obtained
and where $\partial_{w_0}\mathfrak S_w=\delta_{w,w_0}$ is used exactly as Theorem~\ref{thmlift} is
used above.
\end{remark}

The same mechanism can also account for the family $\{L_w\}$ of Section~\ref{sec:LR}, with the two Macdonald
families replaced by the charge and the cocharge monomials.
\begin{proposition}\label{propLdual}
For every $w\in S_m$ there is a $k_w\in\C[x^{\pm}]$ such that
$$
L_w=x^{\chv(w)}\;\pi_{w_0}\;k_w ,
$$
and which satisfies $\bigl\langle x^{\chv(v)},k_w\bigr\rangle=\delta_{v,w}$ for all $v$.  The charge
monomials $\{x^{\chv(w)}\}_{w\in S_m}$ thus form a $\Lambda$-basis of $\C[x^{\pm}]$ with $\{k_w\}$ as its dual basis.

Similarly, for every $w\in S_m$ there is an $h_w\in\C[x^{\pm}]$ such that
$$
R_w=h_w\;\pi_{w_0}\;x^{\cochv(w)-\delta},
$$
and which satisfies $\bigl\langle h_w,x^{\cochv(v)-\delta}\bigr\rangle=\delta_{v,w}$ for all $v$.  The
cocharge monomials $\{x^{\cochv(w)-\delta}\}_{w\in S_m}$ thus form a $\Lambda$-basis of $\C[x^{\pm}]$
with $\{h_w\}$ as its dual basis.
\end{proposition}

\begin{proof}
By Lemma~\ref{lemabsorb} the idempotent $L_w=\psi_wL_w$ lies in $\psi_w\C[x^{\pm}]$, and
$\psi_w=(-1)^{\ell(ww_0)}x^{\chv(w)}\pi_{w_0}x^{\cochv(w)-\delta}$ by \eqref{psidef}. Writing $L_w=\psi_wu_w$ we may therefore take
$k_w=(-1)^{\ell(ww_0)}x^{\cochv(w)-\delta}u_w$, which is nonzero because $L_w$ is.

The duality is now forced by the orthogonality of the $L_w$'s.  Indeed, for all $v,w$ and all $\varphi\in\C[x^{\pm}]$ we have that
$$
L_wL_v(\varphi)=x^{\chv(w)}\,\pi_{w_0}\Bigl(k_w\,x^{\chv(v)}\,\pi_{w_0}(k_v\varphi)\Bigr)
=\bigl\langle x^{\chv(v)},k_w\bigr\rangle\;\bigl\langle k_v,\varphi\bigr\rangle\;x^{\chv(w)} ,
$$
the scalar $\pi_{w_0}(k_v\varphi)$ being symmetric and hence central.  Equivalently, we have that
\begin{equation}\label{LLprod}
L_wL_v=\bigl\langle x^{\chv(v)},k_w\bigr\rangle\;x^{\chv(w)}\,\pi_{w_0}\,k_v .
\end{equation}
Taking $v=w$ in the previous equation and using $L_w^2=L_w\ne0$ yields
$\bigl\langle x^{\chv(w)},k_w\bigr\rangle=1$.  Taking $v\ne w$ gives this time
$\bigl\langle x^{\chv(v)},k_w\bigr\rangle\,x^{\chv(w)}\pi_{w_0}k_v=0$ since $L_w L_v=0$ in this case.  Observe that the operator
$x^{\chv(w)}\pi_{w_0}k_v$ is nonzero since $k_v\ne0$ and since the pairing is perfect by
Corollary~\ref{lembases}. Hence, $\bigl\langle x^{\chv(v)},k_w\bigr\rangle=0$ when $v \neq w$.

Finally, the completeness $\sum_wL_w=1$ of Theorem~\ref{thmL} gives
$\varphi=\sum_w\langle k_w,\varphi\rangle\,x^{\chv(w)}$ for every $\varphi$. The
charge
monomials thus span $\C[x^{\pm}]$ over $\Lambda$. Given that they are also independent by the duality just proved, we deduce that they form
a $\Lambda$-basis, with $\{k_w\}$ as its dual basis.  The statement for $R_w$ is proved in a similar way.
\end{proof}

\begin{remark}
The proposition says that the chain sum \eqref{Ldef} is nothing but the passage from the naive
right-hand factor $x^{\cochv(w)-\delta}$, which produces $\psi_w$, to the true dual $k_w$ of the
charge monomial.
The three complete families of the article are therefore instances of
one construction, namely the diagonal matrix units attached to a pair of dual bases of $\C[x^{\pm}]$
for $\langle\,,\rangle$. That is, the charge monomials and their duals give $\{L_w\}$, the cocharge monomials
and theirs give $\{R_w\}$, and the two Macdonald families give $\{G_w\}$.
\end{remark}

The anti-automorphism $*$ transposes the family, with a sign and a power of $e_m$ that no
renormalization can remove.

\begin{proposition}\label{propmatrixstar}
For all $u,v\in S_m$, we have that
$$
G_{u,v}^*=(-1)^{\ell(uv)}\;e_m^{\,\rho(u)-\rho(v)}\;G_{w_0v,\,w_0u} .
$$
On the diagonal the extra factors disappear and we have that $G_w^*=G_{w_0w}$ for every $w$.
\end{proposition}

\begin{proof}
  Recall from the proof of Proposition~\ref{propstar} that
$\partial_{w_0}^*=(-1)^{\ell(w_0)}\,e_m^{\,m-1}\,\partial_{w_0}$.
Since $*$ reverses products and restricts to the bar on $\C[x^{\pm}]$, Definition~\ref{defmatrixunits} gives
$$
G_{u,v}^*=(-1)^{\ell(w_0v)}\,\overline{f^\vee_v}\;\partial_{w_0}^*\;\overline{f_u}
=(-1)^{\ell(v)}\,e_m^{\,m-1}\;
\overline{f^\vee_v}\;\partial_{w_0}\;\overline{f_u} .
$$
Now, we have that $f^\vee_v=\widehat g_v\,x^{\delta}=e_m^{\,\rho(v)}\,\overline{f_{w_0v}}$ by
Definition~\ref{deffvee} and Theorem~\ref{thmlift}, that is, $\overline{f^\vee_v}=e_m^{-\rho(v)}f_{w_0v}$.
The same identity at $w_0u$ instead of $v$ gives $\overline{f_u}=e_m^{-\rho(w_0u)}f^\vee_{w_0u}$.  Collecting the factors,
we obtain
$$
G_{u,v}^*=(-1)^{\ell(v)}\,e_m^{\,m-1-\rho(v)-\rho(w_0u)}\;
f_{w_0v}\,\partial_{w_0}\,f^\vee_{w_0u} .
$$
By Lemma~\ref{lemrhocompl}, $m-1-\rho(w_0u)=\rho(u)$, and
$f_{w_0v}\,\partial_{w_0}\,f^\vee_{w_0u}=(-1)^{\ell(w_0w_0u)}G_{w_0v,w_0u}=(-1)^{\ell(u)}G_{w_0v,w_0u}$.  The proposition then follows immediately.
\end{proof}

Finally, the two recursions of Sections~\ref{sec:fw} and~\ref{sec:dual} become the actions of the
Demazure operators on the two indices of $G_{u,v}$.  The left index is governed by the $f$-recursion
\eqref{frec}, while the right index is governed by the $g$-recursion \eqref{grec}.

\begin{proposition}\label{propmatrixpi}
Let $i\in\Z/m$, and let $\pi_0=\omega\pi_1\omega^{-1}$ and $\pi^*_0=1-\pi_0=\omega\pi^*_1\omega^{-1}$ be as in
Sections~\ref{sec:fw} and~\ref{sec:dual}.  Then, for all $u,v\in S_m$,
$$
\pi^*_i\,G_{u,v}=
\begin{cases}
G_{u,v}, & \text{if $i$ is an ascent of $u$},\\
0, & \text{if $i$ is a small descent of $u$},\\
-\,G_{us_i,\,v}, & \text{if $i$ is a big descent of $u$},
\end{cases}
\qquad
G_{u,v}\,\pi_i=
\begin{cases}
G_{u,v}, & \text{if $i$ is a descent of $v$},\\
0, & \text{if $i$ is a small ascent of $v$},\\
G_{u,\,vs_i}, & \text{if $i$ is a big ascent of $v$},
\end{cases}
$$
the results being read in the convention $e_m=1$. In $\C[x^{\pm}]$ they carry a power of $e_m$ only at the
affine position.
\end{proposition}

\begin{proof}
For the left action, the operators $\pi^*_i$ are $\Lambda$-linear and
$\partial_{w_0}\bigl(f^\vee_v\,h\bigr)\in\Lambda$, so that
$$
\bigl(\pi^*_iG_{u,v}\bigr)(h)=(-1)^{\ell(w_0v)}\,\partial_{w_0}\bigl(f^\vee_v\,h\bigr)\,\pi^*_i(f_u),
$$
and the three cases are \eqref{frec} of Theorem~\ref{deffw} applied to $f_u$.

For the right action, we use $G_{u,v}=(-1)^{\ell(w_0v)}f_u\,\pi_{w_0}\,\widehat g_v$ with
$\widehat g_v=f^\vee_v\,x^{-\delta}$, the recursion that we need being that of the family $\{\widehat g_w\}$.  We have that
$$
\bigl(G_{u,v}\,\pi_i\bigr)(h)=(-1)^{\ell(w_0v)}\bigl\langle \widehat g_v,\pi_i h\bigr\rangle\,f_u
=(-1)^{\ell(w_0v)}\bigl\langle \bpi_i\widehat g_v,\,h\bigr\rangle\,f_u ,
$$
where we used the symmetry of the pairing together with the adjointness of Lemma~\ref{lemadj}.  The
three cases are then \eqref{grec} of Proposition~\ref{propgrec} applied to $\widehat g_v$.  In the
third one $\bpi_i(\widehat g_v)=-\widehat g_{vs_i}$, the sign cancels since we have that $\ell(w_0vs_i)=\ell(w_0v)\pm1$ changes the
sign of the normalizing factor in Definition~\ref{defmatrixunits}.
For a
finite big ascent $i$ of $v$, one has $\rho(vs_i)=\rho(v)$ by Lemma~\ref{lemrhocompl}. Hence, the
normalizing factors $e_m^{\rho}$ match and no extra power of $e_m$ is needed.
\end{proof}

\begin{remark}\label{remomegastar}
The behaviour of the two rotations under $*$ is worth recording separately.  Writing $\omega=x_m\,\gamma$ with
$\gamma$ the cycle $[m,1,\dots,m-1]$, and using $\gamma^*=(-1)^{m-1}\gamma^{-1}$, we get
$$
\omega^*=\gamma^*\,x_m^{-1}=(-1)^{m-1}\gamma^{-1}x_m^{-1}=(-1)^{m-1}x_1^{-1}\gamma^{-1}
=(-1)^{m-1}\,\omega^{-1}.
$$
Thus $*$ inverts the rotation up to a sign, and consequently
$\pi_0^{\,*}=\bigl(\omega\pi_1\omega^{-1}\bigr)^*=\omega\,\pi^*_1\,\omega^{-1}$.
The notation of Section~\ref{sec:fw} is thus consistent since applying $*$ to $\pi_0$
gives the operator $\pi^*_0$ defined there.

The second rotation obeys the same rule.  By \eqref{Omdef},  we have that
$\bom=x_m^{\,m-2}e_m^{-1}\,\omega$, which gives
$$
\bom^*=\omega^*\;\overline{x_m^{\,m-2}e_m^{-1}}=(-1)^{m-1}\,\omega^{-1}\,x_m^{\,2-m}e_m .
$$
As such,
$$
\bom\,\bom^*=(-1)^{m-1}x_m^{\,m-2}e_m^{-1}\,x_m^{\,2-m}e_m=(-1)^{m-1},
$$
that is, $\bom^*=(-1)^{m-1}\bom^{-1}$.   Consequently,
$$
\bigl(\bpi_0\bigr)^*=\bigl(\bom\,\pi_1\bom^{-1}\bigr)^*
=(\bom^{-1})^*\,\pi^*_1\,\bom^*=\bom\,\pi^*_1\,\bom^{-1}=\bpi^*_0 .
$$
Together with $(\pi_i)^*=\pi^*_i$ at the finite positions, this
says that $*$ sends $\pi_i$ to $\pi^*_i$ and $\bpi_i$ to $\bpi^*_i=1-\bpi_i$ at every position $i\in\Z/m$.  In
particular, the right half of Proposition~\ref{propmatrixpi} can also be deduced from its left half by
applying $*$ and using Proposition~\ref{propmatrixstar}.
\end{remark}

\subsection*{The expansion of the matrix units}

The simple way in which the operators $\pi^*_i$ act on the family $\{\widehat g_w\}$, where we recall
that $\widehat g_w=f^\vee_w\,x^{-\delta}$, makes the
expansion of the matrix units in the Demazure basis $\{\pi_w\}$, with the coefficients on the left,
completely explicit.  Since the $\pi^*_i$ satisfy the relations \eqref{zeroHecke} as well, we may set
$\pi^*_w=\pi^*_{i_1}\cdots\pi^*_{i_\ell}$ for any reduced decomposition $w=s_{i_1}\cdots s_{i_\ell}$.
We also write $v\le_L w$ when $w=\sigma\,v$ with $\ell(w)=\ell(\sigma)+\ell(v)$, that is, when $v$ is smaller than $w$ in the left weak order.  Everything rests on the following commutation
rule.

\begin{lemma}\label{lemslide}
For every $k\in\C[x^{\pm}]$ and every $1\le i\le m-1$,
\begin{equation}\label{slide}
\pi_{w_0}\,k\,\pi_i=\pi_{w_0}\,\pi_i(k),\qquad\text{or equivalently,}\qquad
\pi_{w_0}\,k\,\pi^*_i=\pi_{w_0}\,\pi^*_i(k).
\end{equation}
\end{lemma}

\begin{proof}
  It is not too difficult to see that the Leibniz rule $\partial_i k=\partial_i(k) +\sigma_i(k)\,\partial_i$ implies the following Leibniz rule for $\pi_i$:
  $\pi_i\, k=\pi_i(k)-\sigma_i(k)\,\pi^*_i$.
    Multiplying on the right by $\pi_i$, we get from   $\pi^*_i\pi_i=0$ that
$\pi_i\,k\,\pi_i=\pi_i(k)\,\pi_i$.  Since $\pi_i(k)$ is $\sigma_i$-symmetric, we then have
that $\pi_i\,k\,\pi_i=\pi_i\,\pi_i(k)$.  Finally,  inserting  $\pi_{w_0}$ on the left and using
$\pi_{w_0}\pi_i=\pi_{w_0}$ (Lemma~\ref{lemabsorb}) on both sides yields the first identity.
\end{proof}

Written with $\pi^*_i$ instead of $\pi_i$, the recursion \eqref{grec} of the dual family reads as
follows at the finite positions.

\begin{lemma}\label{lemgstar}
For every $v\in S_m$ and every $1\le i\le m-1$,
\begin{equation}\label{gstarrec}
\pi^*_i(\widehat g_v)=
\begin{cases}
0, & \text{if $i$ is a descent of $v$},\\
\widehat g_v, & \text{if $i$ is a small ascent of $v$},\\
\widehat g_v+\widehat g_{vs_i}, & \text{if $i$ is a big ascent of $v$}.
\end{cases}
\end{equation}
\end{lemma}

\begin{proof}
By \eqref{grec} the polynomial $\bpi_i(g_v)=\pi_i(g_v)$ is $g_v$, $0$ or $-g_{vs_i}$ according to the
type of the position $i$ for $v$.  In the third case, $i$ is a big ascent of $v$, which gives that
$\rho(vs_i)=\rho(v)$ by Lemma~\ref{lemrhocompl}. Hence, the normalizing powers of $e_m$ in
$\widehat g_v=e_m^{\rho(v)}g_v$ are equal. The identity therefore lifts to $\C[x^{\pm}]$ with no unit
attached, and \eqref{gstarrec} follows from $\pi^*_i=1-\pi_i$.
\end{proof}

The recursion \eqref{gstarrec} can easily be iterated.  Let $\sigma\in S_m$ have reduced decomposition
$\sigma=s_{j_1}\cdots s_{j_r}$.  A $\sigma$-path from $v$ to $u$ will stand for a sequence
$v=v_r,v_{r-1},\dots,v_0=u$ of permutations such that, for every $k=r,\dots,1$, the position $j_k$ is an
ascent of $v_k$ and either $v_{k-1}=v_k$, or $j_k$ is a big ascent of $v_k$ and
$v_{k-1}=v_ks_{j_k}$.  In other words, reading the letters $j_r,\dots,j_1$ one after the other, a
path stays where it is at a small ascent, and it either stays or moves one
cover up the poset of Definition~\ref{defposet} at a big ascent.  Applying successively
$\pi^*_{j_r},\dots,\pi^*_{j_1}$ to $\widehat g_v$, we get immediately from \eqref{gstarrec} that
\begin{equation}\label{pathrule}
\pi^*_\sigma(\widehat g_v)=\sum_{u\in S_m}N^{\sigma}_{v,u}\;\widehat g_u ,
\end{equation}
where $N^{\sigma}_{v,u}$ is the number of $\sigma$-paths from $v$ to $u$.  The $\widehat g_u$'s
being linearly independent (Corollary~\ref{lembases}), the number $N^{\sigma}_{v,u}$ does not
depend on the choice of the reduced decomposition of $\sigma$.  Observe also that
$N^{\sigma}_{v,u}=0$ unless $v\preceq u$.

\begin{proposition}\label{propdemexp}
For all $u,v\in S_m$, the matrix unit of Definition~\ref{defmatrixunits} expands in the Demazure
basis as
\begin{equation}\label{demexpG}
G_{u,v}=\sum_{w\in S_m}(-1)^{\ell(v)+\ell(w)}\,
\Bigl(\,\sum_{\tau\in S_m}N^{w_0w}_{v,\tau}\;f_u\,f_{\tau w_0}\,x^{-\delta^{\,r}}\Bigr)\,\pi_w .
\end{equation}
The coefficient of $\pi_w$ is thus $(-1)^{\ell(v)+\ell(w)}$ times a non-negative combination of
products of two members of the family $\{f_w\}$.  Moreover, it vanishes unless $v\le_Lw$.
\end{proposition}

\begin{proof}
We first expand $\pi_{w_0}k$ for an arbitrary $k\in\C[x^{\pm}]$, writing
$\pi_{w_0}k=\sum_wc_w(k)\,\pi_w$.  If $i$ is a right descent of $w$ then $\pi_w=\pi_{w'}\pi_i$ for some $w'$, and we get that $\pi_w\pi^*_i=0$.  Otherwise, $\pi_w\pi_i=\pi_{ws_i}$, which  gives that $\pi_w\pi^*_i=\pi_w-\pi_{ws_i}$.  Multiplying $\pi_{w_0}k$ on the right by
$\pi^*_i$ and using \eqref{slide}, we obtain
$\pi_{w_0}\pi^*_i(k)=\sum_{\ell(ws_i)>\ell(w)}c_w(k)\bigl(\pi_w-\pi_{ws_i}\bigr)$.  Reading off the
coefficient of $\pi_{ws_i}$ gives
\begin{equation}\label{cwrec}
c_w(k)=-c_{ws_i}\bigl(\pi^*_i(k)\bigr)\qquad\text{whenever } \ell(ws_i)>\ell(w).
\end{equation}
Iterating along a reduced word $w^{-1}w_0=s_{i_1}\cdots s_{i_r}$, along which the lengths of
$w,ws_{i_1},\dots,w_0$ increase, and using $\pi^*_{i_r}\cdots\pi^*_{i_1}=\pi^*_{w_0w}$, we get
$c_w(k)=(-1)^{\ell(w_0)-\ell(w)}c_{w_0}\bigl(\pi^*_{w_0w}(k)\bigr)$.  Moreover, the Leibniz rule
$\pi_i\,h=\bigl(\pi_i(h)-\sigma_i(h)\bigr)+\sigma_i(h)\,\pi_i$ of the proof of Lemma~\ref{lemslide},
applied successively along a reduced decomposition of $w_0$, gives $c_{w_0}(h)=w_0(h)=h^{\,r}$.
Hence,
\begin{equation}\label{starexp}
\pi_{w_0}k=\sum_{w\in S_m}(-1)^{\ell(w_0)+\ell(w)}\,\bigl(\pi^*_{w_0w}(k)\bigr)^{r}\,\pi_w .
\end{equation}
Taking $k=\widehat g_v$, we have that \eqref{demexpG} then follows from
\eqref{pathrule}, from $\widehat g_\tau^{\;r}=\bigl(f^\vee_\tau\,x^{-\delta}\bigr)^{r}=f_{\tau w_0}\,x^{-\delta^{\,r}}$ (by
Definition~\ref{deffvee}), and from Definition~\ref{defmatrixunits}.

We have left to prove that $c_w(\widehat g_v)\neq0$ implies $v\le_Lw$.  We will proceed by induction on $\ell(w)$ starting with the longest permutation.  There is nothing to prove if $w=w_0$.
Otherwise, let $i$ be such that $\ell(ws_i)>\ell(w)$. In this case, we get
$c_w(\widehat g_v)=-c_{ws_i}\bigl(\pi^*_i(\widehat g_v)\bigr)$ from \eqref{cwrec}.  If the coefficient is
nonzero, then \eqref{gstarrec} gives that $i$ is an ascent of $v$, and that either
$c_{ws_i}(\widehat g_v)\neq0$, or $i$ is a big ascent of $v$ and
$c_{ws_i}(\widehat g_{vs_i})\neq0$.  By induction, we thus have that $v\le_Lws_i$ or that
$vs_i\le_Lws_i$.  In the second case, $ws_i=x\,vs_i$ with $\ell(ws_i)=\ell(x)+\ell(vs_i)$, which
gives $w=xv$ with $\ell(w)=\ell(x)+\ell(v)$, as wanted.  In the first case, $ws_i=xv$ with
$\ell(ws_i)=\ell(x)+\ell(v)$.  Let $t=vs_iv^{-1}$ be the transposition exchanging $a=v(i)$ and
$b=v(i+1)$, where $a<b$.  Then $w=(xt)\,v$, and since
$x(a)=w(i+1)>w(i)=x(b)$ we have that $\ell(xt)\le\ell(x)-1$.  Therefore
$$
\ell(w)\;\le\;\ell(xt)+\ell(v)\;\le\;\ell(x)-1+\ell(v)=\ell(w),
$$
which implies that
both inequalities are equalities.  It is then immediate that $v\le_Lw$.
\end{proof}

\subsection*{The Cauchy identity}
The completeness relation $\sum_wG_w=1$ of Proposition~\ref{propmatrixunits} can be written as an
identity between Laurent polynomials in two sets of variables, which is the kernel form of the
perfectness of the pairing.  Let $y=(y_1,\dots,y_m)$ be a second set of variables, let $\Lambda$ act
on $\C[y^{\pm}]$ through the substitution $x\mapsto y$, and set
\begin{equation}\label{Phidef}
\Phi:\ \C[x^{\pm}]\otimes_\Lambda\C[y^{\pm}]\longrightarrow\H^{(m)},\qquad
a(x)\otimes b(y)\longmapsto a\,\pi_{w_0}\,b ,
\end{equation}
which is well defined since $\Lambda$ is central in $\H^{(m)}$.  As
$\Lambda=\C[e_1,\dots,e_{m-1},e_m^{\pm1}]$, the domain of $\Phi$ is the quotient
$\C[x^{\pm},y^{\pm}]/I$ by the ideal
$$
I=\bigl\langle e_\ell(x)-e_\ell(y)\ :\ 1\le \ell\le m\bigr\rangle ,
$$
and we write $\equiv$ for congruences modulo $I$.  We also let $\pi_i^{(x)}$ denote the Demazure
operator acting on the variables $x$ only.

\begin{lemma}\label{lemPhi}
The map $\Phi$ is an isomorphism of $\Lambda$-modules, and
$\Phi\bigl(f_u(x)\otimes f^\vee_v(y)\,y^{-\delta}\bigr)=(-1)^{\ell(w_0v)}\,G_{u,v}$ for all $u,v\in S_m$.  Moreover,
for every $h\in\H^{(m)}$ and every $1\le i\le m-1$, we have that
$$
\Phi^{-1}\bigl(\pi_i\,h\bigr)=\pi_i^{(x)}\,\Phi^{-1}(h).
$$
\end{lemma}

\begin{proof}
The identity $\Phi(f_u\otimes f^\vee_v\,y^{-\delta})=(-1)^{\ell(w_0v)}G_{u,v}$ is immediate from Definition~\ref{defmatrixunits} and $\pi_{w_0}\,x^{-\delta}=\partial_{w_0}$.
By Corollary~\ref{lembases}, the products $f_u(x)\otimes f^\vee_v(y)\,y^{-\delta}$ form a $\Lambda$-basis, and by Proposition~\ref{propmatrixunits} their images $\pm G_{u,v}$ form a $\Lambda$-basis of
$\H^{(m)}$.  Hence, $\Phi$ is an isomorphism.  For the second statement, it suffices to take
$h=a\,\pi_{w_0}\,b$.  The Leibniz rule $\pi_i\,a=\pi_i(a)-\sigma_i(a)\,\pi^*_i$ of the proof of
Lemma~\ref{lemslide}, together with $\pi^*_i\pi_{w_0}=0$, gives
$\pi_i\,a\,\pi_{w_0}\,b=\pi_i(a)\,\pi_{w_0}\,b$. We thus have that
$\Phi^{-1}\bigl(\pi_i\,h\bigr)=\pi_i^{(x)}\,\Phi^{-1}(h)$.
\end{proof}

\begin{theorem}[Cauchy identity]\label{thmcauchy}
We have that
\begin{equation}\label{cauchy}
\sum_{v\in S_m}(-1)^{\ell(w_0v)}\,f_v(x)\,f^\vee_v(y)\ \equiv\ y^{\delta}\prod_{1\le i<k\le m}
\Bigl(1-\frac{y_k}{x_i}\Bigr)\pmod I .
\end{equation}
Moreover, for every $\sigma\in S_m$, writing $\sigma\cdot x=(x_{\sigma(1)},\dots,x_{\sigma(m)})$, we
have the exact identity of Laurent polynomials:
\begin{equation}\label{cauchyexact}
\sum_{v\in S_m}(-1)^{\ell(w_0v)}\,f_v(x)\,f^\vee_v(\sigma\cdot x)
=\delta_{\sigma,\Id}\;a_\delta .
\end{equation}
\end{theorem}

\begin{proof}
Let $K(x,y)=\prod_{1\le i<k\le m}\bigl(1-y_k/x_i\bigr)$ and let $\Delta(x)=K(x,x)=x^{-\delta}a_\delta$.  By
Lemma~\ref{lemPhi} and Proposition~\ref{propmatrixunits}, we have that
$$
\Phi\Bigl(\sum_{v\in S_m}(-1)^{\ell(w_0v)}\,f_v(x)\,f^\vee_v(y)\,y^{-\delta}\Bigr)=\sum_{v\in S_m}G_v=1 .
$$
Since $\Phi$ is an isomorphism and $y^{\delta}$ is a unit, \eqref{cauchy} will thus follow if we show that $\Phi(K)=1$.  Since
$\sigma(a_\delta)=(-1)^{\ell(\sigma)}a_\delta$ for $\sigma\in S_m$, the closed form \eqref{piw0} can be
rewritten as
$$
\pi_{w_0}(k)=\sum_{\sigma\in S_m}\sigma\Bigl(\frac{k}{\Delta}\Bigr)\qquad(k\in\C[x^{\pm}]),
$$
where $\sigma(k)(x)=k(\sigma\cdot x)$.  Writing $K=\sum_ja_j(x)b_j(y)$, the operator $\Phi(K)$ therefore
sends $h\in\C[x^{\pm}]$ to
$$
\sum_ja_j(x)\,\pi_{w_0}\bigl(b_j\,h\bigr)=\sum_{\sigma\in S_m}K(x,\sigma\cdot x)\,
\frac{h(\sigma\cdot x)}{\Delta(\sigma\cdot x)} .
$$
If $\sigma\neq\Id$, let $\ell$ be the largest index with $\sigma(\ell)\ne \ell$.  Then $i=\sigma(\ell)<\ell$, and we obtain that the
factor $1-x_{\sigma(\ell)}/x_i$ of $K(x,\sigma\cdot x)$ vanishes.  Only $\sigma=\Id$ survives, and it
contributes $K(x,x)\,h(x)/\Delta(x)=h$.  Hence, $\Phi(K)$ acts as the identity, and $\Phi(K)=1$ by
faithfulness.

For \eqref{cauchyexact}, the substitution $y=\sigma\cdot x$ is a ring homomorphism
$\C[x^{\pm},y^{\pm}]\to\C[x^{\pm}]$ which kills $I$, the $e_\ell$'s being symmetric.  Applied to
\eqref{cauchy}, it shows that the left-hand side of \eqref{cauchyexact} equals $(\sigma\cdot x)^{\delta}\,K(x,\sigma\cdot x)$,
which by the argument just given is $x^{\delta}\Delta(x)=a_\delta$ if $\sigma=\Id$, and $0$ otherwise.
\end{proof}

\section*{Acknowledgments}
The author is deeply grateful to Stephen Griffeth, Nicol\'as Libedinsky, David Plaza and Susanna
Fishel.  The many discussions that we had on the subject of this article, as well as their
encouragement, were essential to its completion.

\appendix

\section{Butler's rules and $m$-symmetric Macdonald positivity}\label{app:butler}
We explain in this appendix how the complete family $\{L_w\}$ of Theorem~\ref{thmL} originates from an extension of Butler's rules \cite{Butler} to the $m$-symmetric Macdonald polynomials
\cite{LapM}.
We warn the reader that $\Lambda$
and $\Omega$ will denote $m$-partitions here, the former in particular not being the ring of
symmetric Laurent polynomials of Section~\ref{sec:twoparam}.

\subsection*{$m$-symmetric Macdonald polynomials and positivity}

An $m$-partition is a pair $\Lambda=(a_1,\dots,a_m;\lambda)$ with $a\in\Z_{\ge0}^m$ and $\lambda$ a
partition.  We call $a_1,\dots,a_m$ the non-symmetric entries of $\Lambda$, and we assume throughout
this appendix that they are pairwise distinct.  The $m$-symmetric Macdonald polynomials, which are
symmetric in $x_{m+1},x_{m+2},\dots$ only, are indexed by $m$-partitions, and they extend the usual
Macdonald polynomials (which correspond to the case $m=0$).  We let $\mathbf J_\Lambda=\mathbf J_\Lambda(x;q,t)$ denote
the integral form of the $m$-symmetric Macdonald polynomials, taken after a certain plethystic substitution, and we let
$\mathbf s_\Omega=\mathbf s_\Omega(x;t)$ be the $m$-symmetric Schur functions \cite{LapM}.  The
$m$-$(q,t)$-Kostka coefficients are then the coefficients of the expansion
\begin{equation}\label{Kdef}
\mathbf J_\Lambda=\sum_\Omega K_{\Omega\Lambda}(q,t)\,\mathbf s_\Omega .
\end{equation}
We conjecture that $K_{\Omega\Lambda}(q,t)\in\N[q,t]$ for all $m$-partitions $\Lambda,\Omega$ \cite{LapM}. For $m=0$ this is Macdonald's positivity conjecture, proved by Haiman \cite{Hai}.  No combinatorial
interpretation of the $K_{\Omega\Lambda}(q,t)$'s is known or conjectured, even in the $m=0$ case.  Everything below is an attempt to
break these coefficients into smaller and more transparent pieces.

\subsection*{The two-by-two case}

Take $m=2$, $a_1 > a_2$, $b_1 > b_2$, and let
$$
\Lambda=(a_1,a_2;\lambda),\qquad \widetilde\Lambda=(a_2,a_1;\lambda),
\qquad
\Omega=(b_1,b_2;\mu),\qquad \widetilde\Omega=(b_2,b_1;\mu).
$$
The four coefficients $K_{\Omega\Lambda}$, $K_{\widetilde\Omega\Lambda}$,
$K_{\Omega\widetilde\Lambda}$, $K_{\widetilde\Omega\widetilde\Lambda}$ thus form a $2\times2$ table.  Two
kinds of operators act on the two $\mathbf J$'s.  First the operator
\begin{equation}\label{nabladef}
\nabla_1=Y_1Y_{2}^{-1},\qquad \nabla_1\,\mathbf J_\Lambda=\varepsilon_\Lambda\,\mathbf J_\Lambda ,
\end{equation}
built from the Cherednik operators of Definition~\ref{defE}, the eigenvalue $\varepsilon_\Lambda$
being a single monomial in $q$ and $t$.  For $m=2$ we set
$\varepsilon=\varepsilon_\Lambda$, which implies that $\nabla_1\mathbf J_{\widetilde\Lambda}
=\varepsilon^{-1}\, \mathbf J_{\widetilde\Lambda}$.  The Hecke algebra generator $T_1$ also acts on $\mathbf J$. Its
action on the $m$-symmetric Schur basis exchanges the two members of each pair:
\begin{equation}\label{Tonschur}
T_1\,\mathbf s_\Omega=\mathbf s_{\widetilde\Omega},
\qquad
T_1\,\mathbf s_{\widetilde\Omega}=t\,\mathbf s_\Omega+(t-1)\,\mathbf s_{\widetilde\Omega}
\qquad\implies\qquad
\bigl\lfloor T_1f\bigr\rfloor_\Omega=t\,\bigl\lfloor f\bigr\rfloor_{\widetilde\Omega},
\end{equation}
where $\lfloor\,\cdot\,\rfloor_\Omega$ denotes the coefficient of $\mathbf s_\Omega$.

The operator
\begin{equation}\label{Bdef}
B_1=(T_1-\nabla_1)\,\frac{1}{t-\nabla_1},
\end{equation}
is well defined because $t-\varepsilon\ne0$ when $a_1  \neq a_2$. It is an idempotent, and along with its complementary idempotent $B_1^{\,*}=1-B_1$, it
splits $K_{\Omega\Lambda}(q,t)$ in two:
\begin{equation}\label{ksplit2}
k^{\,*}_{\Omega\Lambda}=\bigl\lfloor B_1^{\,*}\mathbf J_\Lambda\bigr\rfloor_\Omega,
\qquad
k_{\Omega\Lambda}=\bigl\lfloor B_1\mathbf J_\Lambda\bigr\rfloor_\Omega,
\qquad
K_{\Omega\Lambda}=k^{\,*}_{\Omega\Lambda}+k_{\Omega\Lambda},
\end{equation}
in such a way that the other three entries of the table are obtained from these two by multiplication
by monomials.  The operators $\widetilde \sigma_1$ and $T_1$ can be rewritten in terms of $B_1$ and $\nabla_1$ as
\begin{equation}\label{Bsigmatilde}
\widetilde\sigma_1=B_1+B_1^{\,*}\nabla_1,\qquad T_1=t\,B_1+B_1^{\,*}\nabla_1 ,
\end{equation}
and the interest of $\widetilde\sigma_1$ is that in this normalization it does nothing but permute
the entries (up to a power of $t$):
\begin{equation}\label{sigmatilde}
\widetilde\sigma_1\,\mathbf J_{(a_1,a_2;\lambda)}=\mathbf J_{(a_2,a_1;\lambda)}/t.
\end{equation}
In particular $\widetilde\sigma_1$ interchanges $Y_1$ and $Y_2$, so that $\nabla_1\,\widetilde\sigma_1=\widetilde\sigma_1\,\nabla_1^{-1}$.  Everything now follows from one
computation.
\begin{lemma}\label{lemabsorb2}
The two idempotents absorb the symmetric group and the Hecke algebra as follows:
$$
B_1\widetilde\sigma_1=B_1,\qquad B_1^{\,*}\widetilde\sigma_1=B_1^{\,*}\nabla_1,
\qquad\qquad
B_1T_1=t\,B_1,\qquad B_1^{\,*}T_1=B_1^{\,*}\nabla_1 .
$$
\end{lemma}

\begin{proof}
By \eqref{Bsigmatilde} and $B_1B_1^{\,*}=B_1^{\,*}B_1=0$,
$$
B_1\widetilde\sigma_1=B_1\bigl(B_1+B_1^{\,*}\nabla_1\bigr)=B_1,
\qquad
B_1^{\,*}\widetilde\sigma_1=B_1^{\,*}\bigl(B_1+B_1^{\,*}\nabla_1\bigr)=B_1^{\,*}\nabla_1 ,
$$
and the same two lines with $T_1=tB_1+B_1^{\,*}\nabla_1$ instead of $\widetilde\sigma_1$ give
$B_1T_1=tB_1$ and $B_1^{\,*}T_1=B_1^{\,*}\nabla_1$.
\end{proof}

The symmetric group moves us down a row in the table.  Using \eqref{sigmatilde} in the form
$\mathbf J_{\widetilde\Lambda}=t\,\widetilde\sigma_1\mathbf J_\Lambda$,
Lemma~\ref{lemabsorb2}, and \eqref{nabladef}, we get
$$
\bigl\lfloor B_1^{\,*}\mathbf J_{\widetilde\Lambda}\bigr\rfloor_\Omega
=t\,\bigl\lfloor B_1^{\,*}\widetilde\sigma_1\mathbf J_\Lambda\bigr\rfloor_\Omega
=t\,\bigl\lfloor B_1^{\,*}\nabla_1\mathbf J_\Lambda\bigr\rfloor_\Omega
=t\,\varepsilon\,k^{\,*}_{\Omega\Lambda},
\qquad
\bigl\lfloor B_1\mathbf J_{\widetilde\Lambda}\bigr\rfloor_\Omega
=t\,\bigl\lfloor B_1\widetilde\sigma_1\mathbf J_\Lambda\bigr\rfloor_\Omega
=t\,k_{\Omega\Lambda}.
$$
We thus see that the starred block is multiplied by $t\,\varepsilon$ while the unstarred one is multiplied by $t$.  The
Hecke algebra moves us across a column in the table.  Using \eqref{Tonschur}, $1=B_1^{\,*}+B_1$, and
Lemma~\ref{lemabsorb2}, we have similarly
$$
t\,\bigl\lfloor\mathbf J_\Lambda\bigr\rfloor_{\widetilde\Omega}
=\bigl\lfloor T_1\mathbf J_\Lambda\bigr\rfloor_\Omega
=\bigl\lfloor (B_1^{\,*}+B_1)T_1\mathbf J_\Lambda\bigr\rfloor_\Omega
=\bigl\lfloor (B_1^{\,*}\nabla_1+tB_1)\mathbf J_\Lambda\bigr\rfloor_\Omega
=\varepsilon\,k^{\,*}_{\Omega\Lambda}+t\,k_{\Omega\Lambda}.
$$
Since $B_1^{\,*}\nabla_1\widetilde\sigma_1=B_1^{\,*}\widetilde\sigma_1\nabla_1^{-1}=B_1^{\,*}$
and $B_1\widetilde\sigma_1=B_1$, we also get
$$
t\,\bigl\lfloor\mathbf J_{\widetilde \Lambda}\bigr\rfloor_{\widetilde \Omega}
=\bigl\lfloor T_1 \mathbf J_{\widetilde \Lambda}\bigr\rfloor_\Omega
=t\,\bigl\lfloor (B_1^{\,*}+B_1)T_1 \widetilde \sigma_1 \mathbf J_\Lambda\bigr\rfloor_\Omega
=t\,\bigl\lfloor (B_1^{\,*}\nabla_1+tB_1)\widetilde \sigma_1 \mathbf J_\Lambda\bigr\rfloor_\Omega
=t\,\bigl\lfloor (B_1^{\,*}+tB_1)\mathbf J_\Lambda\bigr\rfloor_\Omega
=t\,\bigl(k^{\,*}_{\Omega\Lambda}+t\,k_{\Omega\Lambda}\bigr).
$$
The four entries of the table are therefore
\begin{equation}\label{table2}
\begin{array}{c|cc}
 & \mathbf s_\Omega & \mathbf s_{\widetilde\Omega}\\[2pt]
\hline
\rule{0pt}{12pt}
\mathbf J_\Lambda
 & k^{\,*}_{\Omega\Lambda}+k_{\Omega\Lambda}
 & k^{\,*}_{\Omega\Lambda}\,\varepsilon/t+  \, k_{\Omega\Lambda}\\[3pt]
\mathbf J_{\widetilde\Lambda}
 & k^{\,*}_{\Omega\Lambda}\,t\,\varepsilon+t\,k_{\Omega\Lambda}
 & k^{\,*}_{\Omega\Lambda}+t\,k_{\Omega\Lambda}
\end{array}
\end{equation}
all four being governed by the same two blocks $k^{\,*}_{\Omega\Lambda}$ and $k_{\Omega\Lambda}$,
each multiplied by a monomial in $q$ and $t$.  This is Butler's rule for $m=2$, and
in this situation the two blocks are conjectured to be separately positive.

\subsection*{The operators $B_i$ in general}
For arbitrary $m$, one sets
\begin{equation}\label{Bdefgen}
B_i
=\bigl(\widetilde\sigma_i-\nabla_i\bigr)\frac{1}{1-\nabla_i},
\qquad B_i^{\,*}=1-B_i \qquad (1\le i\le m-1).
\end{equation}
We thus
have again  $\widetilde\sigma_i=B_i+B_i^{\,*}\nabla_i$ and $T_i=tB_i+B_i^{\,*}\nabla_i$, and
\begin{equation}\label{sigmatildegen}
\widetilde\sigma_i\,\mathbf J_{(\dots,\,a_i,\,a_{i+1},\dots;\,\lambda)}
=\mathbf J_{(\dots,\,a_{i+1},\,a_i,\dots;\,\lambda)}/t ,
\end{equation}
assuming that $a_i > a_{i+1}$ (otherwise $t^{-1}$ is replaced by $t$).

Formula \eqref{sigmatildegen} is really a statement about non-symmetric Macdonald polynomials. In that language, \eqref{sigmatildegen} says that for
the compositions $\eta$ with pairwise distinct entries, there are scalars $c_\eta$ for which the
renormalized polynomials $\widehat E_\eta=c_\eta E_\eta$ satisfy
\begin{equation}\label{intertwine}
\widetilde\sigma_i\,\widehat E_\eta= \widehat E_{s_i\eta}\qquad (1\le i\le m-1).
\end{equation}
The operator $\widetilde\sigma_i$ is thus a renormalized Knop-Sahi intertwiner \cite{Kn,Sa}, one that
permutes the entries of the index on the nose rather than up to a rational function of $q$ and $t$ depending on $\eta$.
Since the $\widetilde\sigma_i$'s satisfy the relations of the symmetric group, each orbit of such
compositions carries a copy of the regular representation of $S_m$, realized by simple permutations
of the basis $\{\widehat E_\eta\}$.

To generalize the previous construction to arbitrary $m$, one needs to find,
in the algebra generated by $B_1,\dots,B_{m-1}$ and $\widetilde \sigma_1,\dots,\widetilde \sigma_{m-1}$, a complete set of orthogonal idempotents
$\{\mathbf L_w\}_{w\in S_m}$,
\begin{equation}\label{Gfamily}
\sum_{w\in S_m}\mathbf L_w=1,\qquad \mathbf L_w^2=\mathbf L_w,
\qquad \mathbf L_w\mathbf L_\sigma=0\ \ (w\ne\sigma),
\end{equation}
subject to one further requirement, namely that multiplying $\mathbf L_w$ by an element of the
symmetric group must give back $\mathbf L_w$ times a single monomial in the $\nabla_i$'s,
\begin{equation}\label{Gmonomial}
\mathbf L_w\,\widetilde\sigma=\mathbf L_w\,\nabla_1^{c_1(w,\sigma)}\cdots\nabla_{m-1}^{c_{m-1}(w,\sigma)}
\qquad(\sigma\in S_m).
\end{equation}
Applied to $\mathbf J_\Lambda$, the right-hand side of \eqref{Gmonomial} multiplies by
$\varepsilon_\Lambda^{\,c(w,\sigma)}$, which is a power of $q$ and $t$.  With
$K_{\Omega\Lambda}=\lfloor\mathbf J_\Lambda\rfloor_\Omega$ as in \eqref{Kdef}, the two requirements
give, up to the power of $t$ relating $\mathbf J_{\sigma(\Lambda)}$ and $\widetilde\sigma\,\mathbf J_\Lambda$ by \eqref{sigmatildegen},
\begin{equation}\label{splitK}
K_{\Omega\Lambda}=\sum_{w\in S_m}k^{\,w}_{\Omega\Lambda},
\qquad
K_{\Omega\,\sigma(\Lambda)}=\sum_{w\in S_m}k^{\,w}_{\Omega\Lambda}\,
\varepsilon_\Lambda^{\,c(w,\sigma)},
\qquad
k^{\,w}_{\Omega\Lambda}=\bigl\lfloor \mathbf L_w\mathbf J_\Lambda\bigr\rfloor_\Omega .
\end{equation}
The positivity coefficients of a whole $S_m$-orbit are thus governed by $m!$ blocks, and passing from
one member of the orbit to another multiplies each block by a single monomial in $q$ and $t$.

\subsection*{The identification $Y_i\leftrightarrow x_i$}

Since $\widetilde\sigma_i$ interchanges $Y_i$ and $Y_{i+1}$, the denominators in \eqref{Bdefgen}
can be cleared.  Writing $\nabla_i=Y_iY_{i+1}^{-1}$ and moving the scalars to the right, we obtain
\begin{equation}\label{BisY}
B_i=\bigl(Y_i-\widetilde\sigma_i\,Y_{i+1}\bigr)\frac{1}{Y_i-Y_{i+1}} .
\end{equation}
This is exactly the Demazure operator \eqref{pidef} written in the $Y$'s, with the factors in the
reverse order, as an operator acting on the left.  Accordingly, let $\Theta$ be such that
$$
\Theta:
Y_i\longmapsto x_i,\qquad \widetilde\sigma_i\longmapsto\sigma_i,
$$
and such that
$\Theta(ab)=\Theta(b)\Theta(a)$.  Applying $\Theta$ to \eqref{BisY} gives
\begin{equation}\label{Bispi}
\Theta(B_i)=\frac{1}{x_i-x_{i+1}}\bigl(x_i-x_{i+1}\sigma_i\bigr)=\pi_i ,
\end{equation}
the Demazure operator itself.

The sought-after idempotents are then simply given by $\mathbf L_w=\Theta^{-1} ( L_w)$, where the $L_w$'s are the
idempotents of Theorem~\ref{thmL}.  Moreover, the fact that $L_w \in \A^{(m)}$ reflects the requirement
that the elements $\mathbf L_w$ belong to the algebra generated by $B_1,\dots,B_{m-1}$ and
$\widetilde \sigma_1,\dots,\widetilde \sigma_{m-1}$.

The hope that motivated the construction was that the blocks $k^{\,w}_{\Omega\Lambda}$ would be
positive, which would refine the conjecturally positive coefficients in \eqref{Kdef}
into $m!$ smaller pieces with a transparent
behaviour along the orbit.  This turns out to be true for $m\le3$ in all the cases we computed, when
the non-symmetric entries of $\Lambda$ are decreasing and those of $\Omega$ are ordered in the same
way, but not in general: for $m=4$ and $\Lambda=\Omega=(3,2,1,0;\emptyset)$, the block of
$\mathbf L_{2413}$ is $q^4t^2(1-t)$.  Such failures are rare and always come with a factor $1-t$,
and certain sums of blocks still appear to be positive, but finding the correct positivity
statement is a question that we leave for future work.

\section{The Haglund--Haiman--Loehr formula and the Catalan-type permutations}\label{app:hhl}

This appendix contains the combinatorial input to Proposition~\ref{propdom}.  It is used nowhere
else in the article.

\subsection*{The Haglund--Haiman--Loehr formula}

Let $\nu\in\Z_{\ge0}^m$.  Its column diagram is
$dg'(\nu)=\{(i,j):1\le i\le m,\ 1\le j\le\nu_i\}$, a stack of $\nu_i$ boxes over the $i$-th slot, the
box $(i,j)$ sitting in row $j$, and the augmented diagram $\widehat{dg}(\nu)$ adds the basement row
$\{(i,0):1\le i\le m\}$.  A filling $\sigma:dg'(\nu)\to\{1,\dots,m\}$ is extended to
$\hat\sigma:\widehat{dg}(\nu)\to\{1,\dots,m\}$ by $\hat\sigma(i,0)=i$.  We say that two boxes attack
each other if they lie in the same row, or in consecutive rows with the lower box strictly to the
right of the upper box, and that $\sigma$ is non-attacking if $\hat\sigma$ takes distinct values on
attacking boxes.  For $u=(i,j)\in dg'(\nu)$ we write $d(u)=(i,j-1)$ and
$\operatorname{leg}(u)=\nu_i-j$, and we let $\operatorname{arm}(u)$ be the set of boxes
$$
\{(i',j)\in dg'(\nu):\,i'<i,\ \nu_{i'}\le\nu_i\}\ \cup\
\{(i',j-1)\in \widehat{dg}(\nu):\,i'>i,\ \nu_{i'}<\nu_i\},
$$
of cardinality $a(u)$.  We also set
$\operatorname{diff}(\hat\sigma)=\{u\in dg'(\nu):\hat\sigma(u)\ne\hat\sigma(d(u))\}$ and
$$
\operatorname{maj}'(\hat\sigma)=\sum_{\substack{u\in \operatorname{diff}(\hat\sigma)\\ \hat\sigma(u)<\hat\sigma(d(u))}}
\bigl(\operatorname{leg}(u)+1\bigr).
$$
A triple of $\hat\sigma$ is a pair $(u,v)$ with $u\in dg'(\nu)$ and $v\in\operatorname{arm}(u)$,
regarded together with $w=d(u)$.  We call it increasing if
$\hat\sigma(u)<\hat\sigma(v)<\hat\sigma(w)$ or $\hat\sigma(v)<\hat\sigma(w)<\hat\sigma(u)$ or
$\hat\sigma(w)<\hat\sigma(u)<\hat\sigma(v)$, that is, if the three entries increase cyclically, and we
let $\operatorname{coinv}'(\hat\sigma)$ be the number of triples with three pairwise distinct entries
that are not increasing.  In this notation the combinatorial formula of Haglund, Haiman and Loehr
\cite[Theorem 3.5.1 and \S3.6]{HHL}, transported to the conventions of the present paper, reads as
follows: for every $\mu\in\Z_{\ge0}^m$, with all statistics computed in the reversed diagram
$dg'(\mu^r)$, $\mu^r=(\mu_m,\dots,\mu_1)$, we have that
\begin{equation}\label{hhlformula}
E_\mu(x_1,\dots,x_m;q,t)=\sum_{\substack{\sigma:dg'(\mu^r)\to\{1,\dots,m\}\\ \text{non-attacking}}}
q^{\operatorname{maj}'(\hat\sigma)}\;t^{\operatorname{coinv}'(\hat\sigma)}
\prod_{u\in\operatorname{diff}(\hat\sigma)}\frac{1-t}{1-q^{\operatorname{leg}(u)+1}\,t^{\,a(u)+1}}
\ \prod_{u\in dg'(\mu^r)}x_{m+1-\hat\sigma(u)}\,.
\end{equation}

\begin{remark}
Our conventions differ from those of \cite{HHL} by the inversion of $t$, together with the
reversal of the variables and of the composition.
\end{remark}

Since $\operatorname{maj}'$ and $\operatorname{coinv}'$ are non-negative integers, every exponent of $t$ in
\eqref{hhlformula} is non-negative, which proves Lemma~\ref{regular} again and gives, at $t=0$,
\begin{equation}\label{hhlzero}
E_\mu(x_1,\dots,x_m;q,0)=\sum_{\substack{\sigma\ \text{non-attacking}\\ \operatorname{coinv}'(\hat\sigma)=0}}
q^{\operatorname{maj}'(\hat\sigma)}\prod_{u\in dg'(\mu^r)}x_{m+1-\hat\sigma(u)}\,.
\end{equation}

\subsection*{The monomial evaluation}

The forward half of Proposition~\ref{propdom} is the following statement about the polynomials
$E_\mu$ themselves, in which $\mu$ is not required to be a charge vector.

\begin{proposition}\label{appdom}
Let $\mu\in\Z_{\ge0}^m$ be of Catalan-type, that is, $\mu_1\le\mu_m$ and $\mu_{i+1}\le\mu_i+1$ for all
$1\le i\le m-1$. Then
\begin{equation}\label{domstrong}
E_\mu(x_1,\dots,x_m;q,0)=x^\mu .
\end{equation}
\end{proposition}

\begin{proof}
We argue by induction on $|\mu|$, the specialization being well defined by Lemma~\ref{regular}.

We first show that we can assume that $\mu_1=0$. Suppose that $\mu_1\ge1$.  Then $\mu_m\ge\mu_1\ge1$, which implies that
$\mu'=\Phi^{-1}\mu=(\mu_m-1,\mu_1,\dots,\mu_{m-1})$ lies in $\Z_{\ge0}^m$, and it is again of
Catalan-type.  Indeed, we have $\mu_2'-\mu_1'=\mu_1-\mu_m+1\le1$, $\mu_i'-\mu_{i-1}'=\mu_{i-1}-\mu_{i-2} \leq 1$ for $i=3,\dots,m$, together with
$\mu_1'=\mu_m-1\le\mu_{m-1}=\mu_m'$.  Since
$|\mu'|=|\mu|-1$, the induction hypothesis gives $E_{\mu'}(x;q,0)=x^{\mu'}$.
Applying \eqref{P4} at $t=0$, and noting that $\omega_q$ sends a monomial to a power of $q$ times a
monomial, we get $E_\mu(x;q,0)=x^\mu$ since $E_\mu$ is monic.
We may thus assume that $\mu_1=0$, which holds vacuously for $\mu=0$, the base of the induction.

We now show that there is a unique filling when $\mu$ is of Catalan-type.
Assume that $\mu_1=0$ and set $\nu=\mu^r$. We thus have that in $dg'(\nu)$
the columns satisfy
$$
\nu_i-\nu_{i+1}\le1\quad(1\le i\le m-1),\qquad \nu_m=0 .
$$
The column-constant filling $\sigma^\circ(i,j)=i$ is non-attacking, since distinct boxes of a row lie
in distinct columns, and since for an attacking pair in consecutive rows the columns differ as well.
Moreover, it has $\operatorname{diff}(\hat\sigma^\circ)=\emptyset$. Hence,
$\operatorname{maj}'=\operatorname{coinv}'=0$ and, in \eqref{hhlzero}, the contribution
$\prod_i x_{m+1-i}^{\nu_i}=x^\mu$.  We claim that it is the only non-attacking filling of $dg'(\nu)$
with $\operatorname{coinv}'(\hat\sigma)=0$, which by \eqref{hhlzero} proves \eqref{domstrong}.

Let $\sigma$ be non-attacking with $\operatorname{coinv}'(\hat\sigma)=0$.  We show by induction on
$j\ge1$ that every box of row $j$ carries its column index, the basement playing the role of row $0$.
Let $u=(i,j)\in dg'(\nu)$ and $a=\hat\sigma(u)$, and observe that $i<m$ since $\nu_m=0$.  Let
$$
i^*=\min\{\,i'>i:\ \nu_{i'}<\nu_i\,\},
$$
which exists because $\nu_m=0<j\le\nu_i$.  The box $v=(i^*,j-1)$ belongs to $\widehat{dg}(\nu)$.
Indeed, for $j=1$ it is a basement box, and for $j\ge2$ minimality gives $\nu_{i'}\ge\nu_i$ for
$i<i'<i^*$, whence $\nu_{i^*}\ge\nu_{i^*-1}-1\ge\nu_i-1\ge j-1$ by the step condition (directly
$\nu_{i+1}\ge\nu_i-1$ when $i^*=i+1$).  Moreover, $\nu_{i^*}<\nu_i$ places $v$ in
$\operatorname{arm}(u)$, and $\hat\sigma(v)=i^*$ by the induction hypothesis.  The boxes $u$ and $v$
attack each other, which implies that $a\ne i^*$.

Suppose that $a\ne i$.  Then the triple $(u,v)$, with $w=d(u)$ and $\hat\sigma(w)=i$ by the induction
hypothesis, has three pairwise distinct entries $(a,i^*,i)$. It must thus be increasing.  As
$i<i^*$, the only possibility is $i<a<i^*$.  But for every $i'$ with $i<i'<i^*$ we have
$\nu_{i'}\ge\nu_i\ge j$, which gives  that the box $(i',j-1)$ lies in $\widehat{dg}(\nu)$, carries the entry
$i'$, and is attacked by $u$.  Hence $a\ne i'$, a contradiction.  Therefore $a=i$, which completes the
induction and the proof of \eqref{domstrong}.
\end{proof}

\end{document}